\documentclass[12pt]{article}
\usepackage{graphicx} 
\usepackage{amsmath}
\usepackage{amssymb}
\usepackage[english]{babel}
\usepackage{amsthm}
\usepackage{mathtools}
\usepackage{xcolor}
\usepackage{geometry}
\usepackage{setspace}
\usepackage[colorlinks=true, linkcolor=blue, citecolor=blue, urlcolor=blue]{hyperref}
\usepackage{comment}
\usepackage{enumitem}
\usepackage{subcaption}
\usepackage{caption}
\usepackage{authblk}
\usepackage{csquotes}
\usepackage{academicons}
\usepackage{xcolor}
\usepackage{soul}
\usepackage[
style=alphabetic,
]{biblatex}
\bibliography{biblio.bib}

\newcommand{\orcid}[1]{\href{https://orcid.org/#1}{\textcolor[HTML]{A6CE39}{\aiOrcid}}}

\title{ 
Reducible Zero Lyapunov Invariant Curves in Strongly Dissipative Quasiperiodically Forced 2D Maps 
}

\author{ Rafael Martinez-Vergara and Joan Carles Tatjer\\
{\small Departament de Matem\`atiques i Inform\`atica\\
Universitat de Barcelona\\
Gran Via 585, 08007 Barcelona, Spain}
}

\date{\small Date: \today.}

\newcommand{\N}{\mathbb{N}}
\newcommand{\Z}{\mathbb{Z}}
\newcommand{\T}{\mathbb{T}}
\newcommand{\R}{\mathbb{R}}

\newcommand{\Q}{\mathbb{Q}}
\newcommand{\C}{\mathbb{C}}

\newcommand{\tr}{\mathrm{tr}}

\renewcommand{\Re}{\mathrm{Re}}
\renewcommand{\Im}{\mathrm{Im}}

\newcommand{\itemref}[1]{(\ref{#1}.)}

\theoremstyle{plain}
\newtheorem{definition}{Definition}[section]
\newtheorem{proposition}[definition]{Proposition}
\newtheorem{theorem}[definition]{Theorem}
\newtheorem{lemma}[definition]{Lemma}
\newtheorem{corollary}[definition]{Corollary}

\theoremstyle{remark}
\newtheorem{remark}[definition]{Remark}
\newtheorem{assumption}[definition]{Assumption}

\newtheorem{claim}{Claim}

\DeclarePairedDelimiter\abs{\lvert}{\rvert}
\DeclarePairedDelimiter\norm{\lVert}{\rVert}

\DeclareMathOperator*{\lyap}{Lyap}

\begin{document}
\maketitle

\begin{abstract}
In this work we introduce a family of strongly dissipative quasiperiodically forced nonlinear two-dimensional discrete dynamical systems given by 
$F(x,y,\theta)=(h(x)+b_0g(\theta)+y,b_1x,\theta+\omega)$ 
where $(x,y,\theta)\in\R^2\times\T$, $\omega\not\in2\pi\Q$, $(b_0,b_1)\in\R^2$, $h\colon\R\to\R$ and $g\colon\T\to\R$ are smooth functions. This family is a natural extension of the quasiperiodically forced one-dimensional family of nonlinear discrete dynamical systems given by $(x,\theta)\to(h(x)+b_0g(\theta),\theta+\omega)$. 

Assuming $\abs{b_0}$ and $\abs{b_1}$ are sufficiently small, we establish the following results. If the map $h$ is constrained in suitable sense by a linear map, then there exists a compact and connected invariant set that attracts every orbit. Under weaker assumptions on $h$, any $\pi$-antisymmetric analytic reducible invariant curve of the one-dimensional system persists in the two-dimensional system. If $h$ depends on a parameter $a\in\R$, we prove that there is a smooth surface $a=a(b_0,b_1)$ in the parameter space on which there exists a $\pi$-antisymmetric analytic reducible invariant curve with a zero normal Lyapunov exponent. Finally, if two smooth invariant curves are sufficiently close, then there exists a normally attracting invariant surface connecting them.

\vspace{0.3cm}
\end{abstract}

\newpage
\tableofcontents

\newpage
\section{Introduction}\label{section_intro}
Bifurcation theory describes how the qualitative behaviour of a dynamical system changes as its parameters vary. For smooth discrete dynamical systems, the generic routes of bifurcation of fixed points are well understood. If we consider smooth quasiperiodically forced (qpf) dynamical systems, the analogue to the fixed point is the invariant curve. Due to the ergodic rotation, one of the Lyapunov exponents is zero. We will call it the tangent Lyapunov exponent. The rest of the Lyapunov exponents will be called normal Lyapunov exponents. Similarly to the bifurcation of fixed points or periodic points, one would expect that two smooth invariant curve bifurcate when one of their normal Lyapunov exponents become zero. Surprisingly, this is not the general case. 

We will call a bifurcation of invariant curves smooth when all the invariant curves involved are smooth. Related to that, we will call a bifurcation of invariant curves nonsmooth when, at the bifurcation parameters, at least one of the invariant curves is nonsmooth. 

In the area of nonautonomous dynamical systems there is interest in the study of both types of bifurcations.
Indeed, there are several papers where it is shown (usually numerically) the emergence of attracting sets with non-chaotic behaviour (in the Lyapunov sense) and with apparent non-regular boundaries (nonsmooth or even noncontinuous), for example see \cite{Brebogi1984Str}. These sets are particularly interesting because they show that not all non-regular attracting sets must exhibit chaotic behaviour.
In certain types of smooth one-dimensional qpf discrete dynamical systems, there is a known nonsmooth bifurcating mechanism that produce this non-regular attracting sets. 
The existence of non-regular sets through a bifurcation mechanism is not exclusive of nonautonomous discrete dynamical systems. The paper \cite{Jorba2007Old} gives a brief overview on this aspect and,  in \cite{Due2023Biff, Due2024General, Due2025Sadd}, the authors provide rigorous results showing that similar mechanisms arise in nonautonomous scalar differential equations.  

Returning to the qpf discrete case, there are systems where it can be rigorously proven that these non-regular attracting sets exist, see \cite{Keller1996ANote, Bjer2009SNA, Fuh2016Non, Jorba2024Nonsmooth,MVT2026Non}. In these papers, the authors prove the existence of non-continuous invariant curves whose closure forms a non-regular attracting set usually called Strange Non-chaotic Attractor (SNA). For us, the word Strange indicate that the boundary is neither a finite set of points nor the union of piecewise differentiable curves, the word Non-chaotic refers to the existence of a negative Lyapunov exponent (in the normal direction) and the word Attractor describe that this set is the limit of almost every orbit in a neighbourhood of the set
(for a discussion about several possible definitions of SNA see \cite{Alseda2009OnDef}).
In these works the bifurcating mechanism that generates the SNA consists in the merge of two invariant curves with different non-zero normal Lyapunov exponent that wrinkle increasingly until they intersect. 
The crucial feature of this mechanism is that the SNA is created when two invariant curves with different non-zero normal Lyapunov exponent intersect. 
Therefore, we can fix a qpf discrete dynamical system with a dependence on some parameters and study regions of the parameter space where a smooth invariant curve with a zero normal Lyapunov exponent exists and persists. One would expect the zero-Lyapunov curve to be preserved in an open region. But it is not known if this parameter curve where the zero-Lyapunov curve exists ends at some parameter value or if not.

In the paper \cite{Jorba2018OnNon}, the authors study the continuation of a zero Lyapunov invariant curve for a particular class of qpf continuous one-dimensional maps with a pitchfork bifurcation.
One of our goals with this work is to generalise \cite{Jorba2018OnNon}. We consider a suitable class of continuous two-dimensional qpf discrete dynamical systems. One of the peculiarities of such systems is that for some parameter values we recover a one dimensional qpf discrete system which has the form of the one considered in \cite{Jorba2018OnNon}. A difficulty that arises with this class of systems is that for the same parameter values we recover the one dimensional system we also have non-invertibility of the map of the two dimensional system. 

For two dimensional qpf system, a smooth invariant curve has two normal Lyapunov exponents. We will see that one of these directions is strongly contracting with a negative Lyapunov exponent and the other is the one that can have a zero Lyapunov exponent. One of our main contributions with this work is that we can find a parameter region where there exist persistent smooth invariant curves, including the case when one normal Lyapunov exponent is equal to zero.  

In order to study the persistence of smooth invariant curves, one considers the normal behaviour of the system in a some neighbourhood of the curve. The Taylor formula shows that when the system is smooth enough the normal Jacobian (the Jacobian of the map without the angle component) of the map restricted to the smooth invariant curve determines the behaviour of the system in a neighbourhood of the invariant curve. The linear skew product given by the normal Jacobian of the map restricted to the smooth invariant curve is called the linearized system.

A relevant notion when dealing with the linearized system is the reducibility of the invariant curve. We will say that a smooth invariant curve is reducible when there exists a smooth change of coordinates that conjugates the cocycle generated by the linearized system to a linear skew product with by a constant coefficient matrix, for a precise definition see Definition \ref{def_reducibility}. When the invariant curve is reducible, its Lyapunov exponent is easy to compute and the behaviour of the system locally around the curve is conjugate to the linear system given by the constant coefficient matrix. This fact is derived from seeing the Jacobian of the system restricted to the invariant curve as a cocycle, see Appendix \ref{append_MET}. In the reducible case, the Jacobian cocycle and the constant coefficient matrix have the same Lyapunov exponents. 

The remainder of the introduction presents the two-dimensional qpf system in Section \ref{intro_sd} and outlines the structure of the paper in Section \ref{intro_scheme}.

\subsection{The two-dimensional quasiperiodically forced discrete dynamical system}\label{intro_sd}
In \cite{Jorba2018OnNon} the authors study the reducibility and persistence of $\pi$-antisymmetric analytic invariant curves of a one-dimensional qpf smooth dynamical system.
Extending this study, we introduce a related two-dimensional invertible dynamical system which has good structural properties, some of them inherited from the one-dimensional system. Trough the work we assume that $\T=\R/(2\pi\Z)$.
The dynamical system we study is given by the map $F\colon\R^2\times\T\to\R^2\times\T$ defined by $(\bar{x},\bar{y},\bar{\theta})=F(x,y,\theta)$ as follows
\begin{align}\label{ds_system}
    \begin{cases}
        \bar{x} = h(x) + b_0 g(\theta) + y,\\
        \bar{y} = b_1 x,\\
        \bar{\theta} = \theta + \omega\mod 2\pi,
    \end{cases}
\end{align}
where $\omega\not\in2\pi\mathbb{Q}$,  $(b_0,b_1)\in \R^2$, $h\colon\R\to\R$ and $g\colon\T\to\R$ are smooth functions. In some sections we will require that $h$ is analytic and antisymmetric, and that $g$ is analytic and $\pi$-antisymmetric function. We will comment the hypothesis needed for $h$ and $g$ on each result.

Furthermore, we will use the vectorial notation $\mathbf{x}=(x,y)$ and $F_{1,2}=(F_1,F_2)$. Hence, the map with this notation is given by $(\bar{\mathbf{x}},\bar{\theta})=F(\mathbf{x},\theta)=(F_{1,2}(\mathbf{x},\theta),\theta+\omega)$ where
\begin{align*}
    F_{1,2}(x,y,\theta)=(F_1(x,y,\theta),F_2(x,y,\theta))=(\bar{x},\bar{y}).
\end{align*}
Let $GL(2,\R)$ be the set of all real valued $2\times2$ matrices. Assuming $h\in C^1(\R)$, we can consider the Jacobian of the map $F$ with respect to $x$ and $y$, denoted by $J\colon\R^2\to GL(2,\R)$ and defined by 
\begin{align*}
    J(\mathbf{x}) &=
    \begin{pmatrix}
        Dh(x) & 1\\
        b_1 & 0
    \end{pmatrix}.
\end{align*}
Note that $J$ does not depend on the variable $y$, i.e., $J(\mathbf{x})=J(x)$. The system \eqref{ds_system} have the property that its Jacobian has a constant determinant, $\det J(x) = -b_1$. Moreover, assuming $b_1\neq0$, the system \eqref{ds_system} is invertible, and its inverse is given explicitly by
\begin{align*}
    \begin{cases}
        x = \bar{y} b_1^{-1},\\
        y = \bar{x} - h(\bar{y} b_1^{-1}) - b_0 g(\bar{\theta} - \omega),\\
        \theta = \bar{\theta} - \omega\mod 2\pi.
    \end{cases}
\end{align*}
Hence, if $h\in C^1(\R)$ the system \eqref{ds_system} belongs to the class of diffeomorphisms of $\R^2\times\T$. Hence, It is interesting to study the properties of system \eqref{ds_system} (with $b_1\neq0$) in relation to systems of ordinary differential equations whose Poincaré map is close to system \eqref{ds_system}. 

The system \eqref{ds_system} serves as a particular two-dimensional extension of the one-dimensional quasiperiodically skew-product given by
\begin{align}\label{one_d_ds_system}
    \begin{cases}
        \bar{x} = h(x) + b_0 g(\theta),\\
        \bar{\theta} = \theta + \omega\mod 2\pi.
    \end{cases}
\end{align}
We aim to study the bifurcations of the system \eqref{ds_system} close to the parameters where system \eqref{one_d_ds_system} undergoes a (not necessarily smooth) bifurcation at, say, the parameter value $b_0=b_0^*$. It is well known that, in a sufficiently smooth qpf discrete dynamical system, if we have a normally hyperbolic smooth invariant curve then the curve persists for small changes of the parameter, see \cite{Haro2006RR}. Therefore, one expects that the bifurcation of a smooth invariant curve happens when one of the normal Lyapunov exponent is zero. As noted in the introduction, this need not always be the case.
We say that a bifurcation in the system \eqref{one_d_ds_system} is non-smooth when we have an SNA at the bifurcation parameters, see \cite{Jorba2024Nonsmooth, MVT2026Non} for examples. 
In general, study non-continuous invariant curves is not an easy task. Hence, we can start this study searching and delimiting where a non-smooth bifurcation can arise. Therefore, we study the existence and persistence of smooth invariant curves with a normal zero Lyapunov exponent. In this direction, observe that the system \eqref{one_d_ds_system} can be viewed as a (singular) limit, when $b_1\to0$, of the system \eqref{ds_system}. Indeed, when $b_1=0$, the dynamics of the system \eqref{ds_system} reduce to the super attracting plane $\bar{y}=0$. We expect that, for $\lvert b_1\rvert>0$ sufficiently small, close to $\bar{y}=0$ there exists a reminiscent strongly attracting invariant manifold $M_\infty$ which will play a central role in the dynamics of \eqref{ds_system}. Note that the standard theory of Normally Hyperbolic Invariant Manifolds (\cite{HPS1977IM}) cannot be directly used because the map is not a diffeomorphism at $b_1=0$.
We seek to understand the role of this manifold (if it exists) close to the bifurcation assumed to occur at $b_0=b_0^*$ for the lower dimensional system \eqref{one_d_ds_system}. We note that the properties we obtain require that $\abs{b_0}$ and $\abs{b_1}$ to be sufficiently small, so we establish properties of the system \eqref{ds_system} in a perturbative setting. 

In Section \ref{section_compact_invariant_set}, due to some technicalities, we only state the results for $b_1>0$. These technical issues arise from the need to preserve certain inequalities. Without these properties, a different argument is required. However, the case $b_1<0$ seems to have a similar proof if we consider the two iteration map, but it is more involved.

\subsection{Scheme of the paper}\label{intro_scheme}
To finish with the introduction we give a guide of the results on each section of the paper. 
\begin{itemize}
    \item In Section \ref{section_invcurv} we introduce the fixed point operator related to the invariant curves. We state Assumption \ref{Assumption_h_1} that serves for controlling the iterates of our nonlinear system \eqref{ds_system} with the linear systems \eqref{ds_linear_system} and \eqref{ds_linear_system_below}. Concretely, in Proposition \ref{proposition_sol_constanteq} we prove the existence of an invariant curve for the systems \eqref{ds_linear_system} and \eqref{ds_linear_system_below}. In Corollary \ref{corollary_inv_curv_reg} we relate the regularity of the curve with the regularity of the forcing function $g$. In Lemma \ref{lemma_adpated_norm} we give an adapted norm and we show its equivalence with the standard Lipschitz norm. In Proposition \ref{Proposition_unique_Lip_curv} we prove that the linear systems \eqref{ds_linear_system} and \eqref{ds_linear_system_below} have a unique Lipschitz invariant curve. Finally, in Proposition \ref{prop_antisymmetry} we show how a symmetry of the forcing function $g$ gives a relation between the invariant curves of systems \eqref{ds_linear_system} and \eqref{ds_linear_system_below}.
    
    \item In Section \ref{section_compact_invariant_set} we show that under the Assumption \ref{Assumption_h_1} the system \eqref{ds_system} has a connected compact invariant set that attracts all the orbits (Theorem \ref{Theorem_compact_invariant_set}). Concretely, in Proposition \ref{prop_foward_inv_set} we show the existence of a forward invariant set. In Theorem \ref{Theorem_compact_invariant_set} we prove the existence of compact invariant and connected set. Finally, in Proposition \ref{proposition_attracting_set_b_1_0} we shows that even in the non-invertible case ($b_1=0$) we can identify the part of the stable invariant set, outside $\{y=0\}$, of an invariant curve of the system \eqref{ds_system} contained in the attracting plane $\{y=0\}$ .
    
    \item In Section \ref{section_reducibility_analytic} we introduce the Banach Space of analytic functions on a strip. In Lemma \ref{lemma_eq_cont} we show some continuity result of solutions of the one-dimensional reducibility equation \eqref{eq_ondimreducibility} in the norm of the Banach Space of analytic functions on a strip. In Theorem \ref{Theorem_sequence_chaofvar} and Theorem \ref{theorem_convergenceCheofv} we show that if $\abs{b_0}$ and $\abs{b_1}$ are sufficiently small then any real analytic curve in the system \eqref{ds_system} is reducible. In Corollary \ref{corollary_analytic_param} we prove that the change of coordinates that reduce a real analytic curve is analytic with respect to the parameters $b_0$ and $b_1$ in an complex neighbourhood of the origin.

    \item In Section \ref{section_KAM_continuation} we prove that if $\abs{b_0}$ and $\abs{b_1}$ are sufficiently small then any reducible real analytic invariant curve of the system \eqref{one_d_ds_system} can be continued to a reducible real analytic invariant curve of the system \eqref{ds_system}. In Corollary \ref{corollary_zeroLyap} we prove the existence of a smooth function $a(b_0,b_1)$ such that the system \eqref{ds_system} has a reducible analytic invariant curve with a normal zero Lyapunov exponent, when we take the function $h=h_a$ depending on a parameter $a\in\R$. In Theorem \ref{theorem_manifolds_hps} we show that under suitable conditions this reducible analytic invariant curve has well defined stable and unstable manifolds.
    
    \item In Section \ref{section_nhim} we introduce the Graph Transform operator. Under different suitable hypotheses we prove a number of subsequent results.
    In Lemma \ref{Lemma_bounded_graph_transform} we show that the Graph Transform send bounded functions to bounded functions. In Lemma \ref{lemma_changeofcoordinates_graphtransform} we prove that the Graph Transform is well defined in some subset of the space of Lipschitz functions. In Theorem \ref{theorem_contracting_parametrization} we prove that the Graph Transform is a contraction on the same subset of the space of Lipschitz functions. In Corollary \ref{corollary_smooth_manifold} we prove that the Graph Transform is a contraction on a suitable subset of the space of smooth functions. In Theorem \ref{theorem_gt_arctan} we extend the results from Theorem \ref{theorem_contracting_parametrization} but with different hypotheses on $h$. In Lemma \ref{lemma_parametrization} we show that given two invariant curves there exists a smooth graph parametrization of a manifold with boundary that contains both curves as boundaries. In Lemma \ref{lemma_parametrization_inv} we show that there exists a smooth graph parametrization of an invariant manifold with boundary that contains both curves as boundaries. Finally, in Theorem \ref{theroem_inv_man_curv_connect} we show that if we have an analytic saddle invariant curve and an analytic attracting invariant curve close enough then the unstable manifold of the saddle invariant curve has as boundary the attracting invariant curve. 
\end{itemize}

\section{The invariant curves}\label{section_invcurv}
In this section we prove some results that give some control on the orbits of system \eqref{ds_system}. We use a linear system that allows us to find a bounded region where the invariant objects should be.

Let $\mathcal{M}=\mathcal{M}(\T)$ be the set of all measurable functions $\varphi=(\varphi_x,\varphi_y)\colon\T\to\R^2$. We define the operator $\mathcal{F}\colon\mathcal{M}\to\mathcal{M}$ given by 
\begin{align*}
    \mathcal{F}(\varphi)(\theta)
    =
    \begin{pmatrix}
        h(\varphi_x(\theta-\omega))+b_0g(\theta-\omega)+\varphi_y(\theta-\omega)\\
        b_1\varphi_x(\theta-\omega)
    \end{pmatrix}.
\end{align*}
\begin{definition}
    A measurable curve $\varphi\in\mathcal{M}$ is said to be an \textbf{invariant curve} (under the action of the map $F$) of the system \eqref{ds_system} if and only if $\varphi$ is a fixed point of $\mathcal{F}$, meaning that $\mathcal{F}(\varphi)=\varphi$.
\end{definition}
We say that $\mathcal{F}$ is \textbf{the fixed point operator} of the system \eqref{ds_system}.
If the curve $\varphi$ is invariant then
\begin{align}\label{eq_invFirst}
    \begin{cases}
        \varphi_x(\theta)=h(\varphi_x(\theta-\omega))+b_0g(\theta-\omega)+\varphi_y(\theta-\omega),\\
        \varphi_y(\theta)=b_1\varphi_x(\theta-\omega).
    \end{cases}
\end{align}
The equations \eqref{eq_invFirst} can be equivalently rewritten in the following form
\begin{align}\label{equation_invariantextended}
    \begin{cases}
        \varphi_x(\theta)=h(\varphi_x(\theta-\omega))+b_0g(\theta-\omega)+b_1\varphi_x(\theta-2\omega),\\
        \varphi_y(\theta)=b_1\varphi_x(\theta-\omega).
    \end{cases}
\end{align}
Therefore, if $\xi\colon\T\to\R$ is a solution to the equation
\begin{align}\label{short_eq}
    \xi(\theta)=h(\xi(\theta-\omega))+b_0g(\theta-\omega)+b_1\xi(\theta-2\omega),
\end{align}
then
\begin{align*}
    \varphi(\theta)
    =
    \begin{pmatrix}
        \xi(\theta)\\
        b_1\xi(\theta-\omega)
    \end{pmatrix}
\end{align*}
solves equation \eqref{equation_invariantextended} and $\varphi$ is an invariant curve of the system \eqref{ds_system}. This argument shows that solutions to the equation \eqref{eq_invFirst} exists if and only if solutions to the equation \eqref{short_eq} exists. Now we introduce a crucial assumption for the map $h$ that will grant us a way to control the orbits of the system \eqref{ds_system}.
\begin{assumption}\label{Assumption_h_1}
    There exists constants $c>0$ and $d\in[0,1)$ such that $\abs{h(x)-dx}\leq c$.
\end{assumption}
Note that it is easy to see that there exist nonlinear smooth maps that satisfy this condition.

For the constants $c$ and $d$ in Assumption \ref{Assumption_h_1}, we can define an upper bounding linear system $(\bar{x},\bar{y},\bar{\theta})=L(x,y,\theta)$ as follows
\begin{align}\label{ds_linear_system}
    \begin{cases}
        \bar{x} = dx + c + b_0 g(\theta) + y,\\
        \bar{y} = b_1 x,\\
        \bar{\theta} = \theta + \omega.
    \end{cases}
\end{align}
Additionally, we can also consider the lower bounding linear system
\begin{align}\label{ds_linear_system_below}
    \begin{cases}
        \bar{x} = dx - c + b_0 g(\theta) + y,\\
        \bar{y} = b_1 x,\\
        \bar{\theta} = \theta + \omega.
    \end{cases}
\end{align}
Since Assumption \ref{Assumption_h_1} allows us to control the (possible nonlinear) map $h$, we will use systems \eqref{ds_linear_system} and \eqref{ds_linear_system_below} to control the orbits of system \eqref{ds_system}.

The following proposition shows that system \eqref{ds_linear_system}, and equivalently system \eqref{ds_linear_system_below}, has a unique invariant curve.
\begin{proposition}\label{proposition_sol_constanteq}
    Let $c\in\R$, $0<\abs{b_1}<1-d$ and $d\in[0,1)$.
    We define the function $\rho\colon\T\to\R$ by 
    \begin{align*}
        \rho(\theta)=\frac{c}{1-d-b_1} + b_0\sum_{k\in\Z} \frac{\exp(ik\omega)\hat g[k]}{\exp(2ik\omega)-d\exp(ik\omega)-b_1}\exp(ik\theta)
    \end{align*}
    for all $\theta\in\T$. If $\abs{b_1}$ is small enough then $\rho\in L^2(\T)$ and
    satisfies $$\rho(\theta)=d\rho(\theta-\omega) + c+b_0g(\theta-\omega)+b_1\rho(\theta-2\omega).$$
\end{proposition}
\begin{proof}
    The equation 
    \begin{align*}
        \rho(\theta)=d\rho(\theta-\omega) + c+b_0g(\theta-\omega)+b_1\rho(\theta-2\omega)
    \end{align*}
    can be solved by standard Fourier methods. Since $g\in L^2(\T)$, 
    the Fourier coefficients of a formal solution $\rho$ satisfy
    \begin{align*}
        (e^{2ik\omega}-de^{ik\omega}-b_1)\hat\rho[k] = b_0e^{ik\omega}\hat{g}[k],
    \end{align*}
    for $k\neq0$. Consider the polynomial $p(x)=x^2-dx-b_1$. We can take $\abs{b_1}$ small enough such that $d^2+4 b_1>0$. In this case, the zeros of $p$ have the asymptotic expression
    \begin{align*}
        x_{\pm} = \frac{d\pm d}{2} \pm \frac{b_1}{d} + O(b_1^2).
    \end{align*}
    Since $d<1$, we can take small enough $\abs{b_1}$ such that $x_{\pm}$ have modulus different from 1.
    Let $r_0=\min\{\abs{\abs{x_+}-1},\abs{\abs{x_-}-1}\}$. By the Parseval's identity we have that 
    \begin{align*}
        \norm{\rho}_2^2 \leq \left(\frac{c}{r_0^2} + \frac{b_0\hat g[0]}{r_0^2}\right)^2 + \left(\frac{b_0}{r_0^2}\right)^2 \sum_{k\in\Z\smallsetminus\{0\}}\abs{\hat g[k]}^2 < \infty.
    \end{align*}
\end{proof}
If we assume more regularity on the function $g$ then the invariant curve $\rho$ of system \eqref{ds_linear_system} is more regular.
\begin{corollary}\label{corollary_inv_curv_reg}
    If $g\in C^{1+k+\tau}(\T)$ for $k\in\N$ and $\tau\in(0,1)$, then $\rho\in C^{k}(\T)$.
\end{corollary}
\begin{proof}
    Follows from the decay estimates of the Fourier coefficients of $g$.
\end{proof}
The most important property of the curve $\rho$ is that if $\abs{b_1}$ is small enough then this curve is a global attractor of the affine qpf system $L\colon\R^2\times\T\to\R^2\times\T$.
Note that for the system \eqref{ds_linear_system} the Jacobian with respect the variables $x$ and $y$ is a constant matrix given by
\begin{align*}
    A := 
    \begin{pmatrix}
        d & 1\\
        b_1 & 0
    \end{pmatrix}.
\end{align*}
The Lyapunov multipliers $\lambda^{\pm}_\rho$ of the curve $\rho$ solve the following equation:
\begin{align*}
    (\lambda^{\pm}_\rho)^2 - d \lambda^{\pm}_\rho - b_1.
\end{align*}
Hence, $\lambda^{\pm}_\rho$ have the following asymptotic expression:
\begin{align*}
    \lambda^{\pm}_\rho = \frac{d\pm \sqrt{d^2+4b_1}}{2} = \frac{d\pm d}{2} \pm \frac{b_1}{d} + O(b_1^2).
\end{align*}
Therefore, if $g$ is smooth then the curve $\rho$ is a smooth attracting curve of the system \eqref{ds_linear_system}. Moreover, if we consider the affine operator $\mathcal{L}\colon\mathcal{M}^2\to\mathcal{M}^2$ given by 
\begin{align*}
    \mathcal{L}(\varphi_x,\varphi_y)(\theta)
    =
    \begin{pmatrix}
        d\varphi_x(\theta-\omega)+c+b_0g(\theta-\omega)+\varphi_y(\theta-\omega)\\
        b_1\varphi_x(\theta-\omega)
    \end{pmatrix},
\end{align*}
then any curve $\varphi=(\varphi_x,\varphi_y)$ in the system \eqref{ds_linear_system} is invariant if and only if it is a fixed point of the operator $\mathcal{L}$. We consider the Banach Space of Lipschitz functions endowed with the norm $\norm{\cdot}_L=\norm{\cdot}_\infty+\text{Lip}(\cdot)$, see \cite{Lip2019} for more details. Now we consider some suitable norm on the Banach Space of Lipschitz functions that will be helpful later.
\begin{lemma}\label{lemma_adpated_norm}
    Let $P_A$ be the change of coordinates that diagonalises $A$. Then the norm given $\norm{\varphi}_*=\norm{P^{-1}_A\varphi}_L$ is equivalent to the norm $\norm{\cdot}_L$.
\end{lemma}
\begin{proof}
    We have the following two estimates
    \begin{align*}
        \norm{\varphi}_*=\norm{P^{-1}_A\varphi}_L\leq \norm{P^{-1}_A}_L\norm{\varphi}_L,\\
        \norm{\varphi}_L = \norm{P_A P^{-1}_A\varphi}_L \leq \norm{P_A}_L\norm{\varphi}_*.
    \end{align*}
    Note that, for $P_A$ and $P_A^{-1}$ we have used the linear operator norm induced by $\|\cdot\|_L$. 
    Hence,
    \begin{align*}
        \frac{1}{\norm{P_A}_L}\norm{\varphi}_L\leq\norm{\varphi}_*\leq \norm{P^{-1}_A}_L\norm{\varphi}_L.
    \end{align*}
\end{proof}
With this equivalent norm $\norm{\cdot}_*$ we are able to prove that the linear systems \eqref{ds_linear_system} and \eqref{ds_linear_system_below} have a unique attracting invariant curve.
\begin{proposition}\label{Proposition_unique_Lip_curv}
    If $\abs{b_1}$ is sufficiently small then both systems \eqref{ds_linear_system} and \eqref{ds_linear_system_below} have a unique Lipschitz global attracting invariant curve.
\end{proposition}
\begin{proof}
Assuming $b_1$ is sufficiently small, $A$ has two eigenvalues in $(0,1)$. We can show that
\begin{align*}
    \norm{\mathcal{L}(\varphi_1)-\mathcal{L}(\varphi_2)}_* \leq \norm{P^{-1}_A A P_A}_L\norm{\varphi_1-\varphi_2}_* \leq \max\{\abs{\lambda_\rho^+},\abs{\lambda_\rho^-}\}\norm{\varphi_1-\varphi_2}_*.
\end{align*}
Therefore, the operator $\mathcal{L}$ is a contraction in the Banach Space of Lipschitz functions. This implies that $\rho$ is the unique global attractor for the system \eqref{ds_linear_system}. Similarly for system \eqref{ds_linear_system_below}.
\end{proof}
The results we have proved until now are a prelude to show that under the Assumption \ref{Assumption_h_1} we are able to prove the existence of a set where all the orbits tend to.

Let $\varsigma$ be the unique Lipschitz invariant curve globally attracting of system \eqref{ds_linear_system_below}, see Proposition \ref{Proposition_unique_Lip_curv} and compare system \eqref{ds_linear_system} with system \eqref{ds_linear_system_below}. Note that $\varsigma$ verifies that
\begin{align*}
    \varsigma(\theta)=d\varsigma(\theta-\omega) - c + b_0g(\theta-\omega)+b_1\varsigma(\theta-2\omega).
\end{align*}
The following proposition shows that if $g$ has some symmetry then the invariant curves $\rho$ and $\varsigma$ of \eqref{ds_linear_system} and \eqref{ds_linear_system_below} are, respectively, related through this symmetry.
\begin{proposition}\label{prop_antisymmetry}
    If $g\colon\T\to\R$ is $\pi$-antisymmetric then $\varsigma\colon\T\to\R$ satisfies that $\varsigma(\theta)=-\rho(\theta+\pi)$.
\end{proposition}
\begin{proof}
    Define $\varsigma(\theta):=-\rho(\theta+\pi)$. Then we can compute that
    \begin{align*}
        \varsigma(\theta) &= -\rho(\theta+\pi) = -d\rho(\theta-\omega+\pi) - c - b_0g(\theta-\omega+\pi)-b_1\rho(\theta-2\omega+\pi)\\
        &= d\varsigma(\theta-\omega) - c + b_0g(\theta-\omega) + b_1\varsigma(\theta-2\omega).
    \end{align*}
\end{proof}

To end with this section we want to mention some particular examples of maps $h$ that satisfy Assumption \ref{Assumption_h_1} which induce some interesting behaviour on system \eqref{one_d_ds_system}. If the map is $h$ given by $h(x)=h_a(x)=\arctan(ax)$ with $a>1$ fixed, then the system \eqref{one_d_ds_system} with $h=h_a$ seem to exhibit an SNA, see \cite{Jorba2018OnNon}. Moreover, for suitable smooth parameter-dependent maps $h$, one can rigorously prove the existence of parameter values for which strange nonchaotic attractors occur, see \cite{Bjer2009SNA,Fuh2016Non} and the references therein. Finally, if $h$ is a suitable piecewise-linear map that depends on two real parameters $a$ and $b$, then one can prove the existence of Strange Non-chaotic Attractors for a bifurcation parameter $b=b^*(a)$ with an explicit formula, see \cite{Jorba2024Nonsmooth,MVT2026Non}.

\section{The global attractor}\label{section_compact_invariant_set}
In this section we will show that we can construct a compact invariant sets and that for $b_1>0$ small enough we are able to prove that this set attracts all the orbits in the phase space.

Consider the compact set $K\subset\R^2\times\T$ defined by
\begin{align*}
    K:=\{(x,y,\theta)\in\R^2\times\T\mid 0\leq\theta<2\pi, \varsigma(\theta)\leq x\leq\rho(\theta)\text{ and }b_1\varsigma(\theta-\omega)\leq y\leq b_1\rho(\theta-\omega)\}.
\end{align*}
If $g$ is sufficiently smooth then $\rho$ and $\varsigma$ are continuous. Note that, in this case, $K$ is a connected compact set.
\begin{proposition}\label{prop_foward_inv_set}
    The set $K$ is forward invariant by the map $(\bar{x},\bar{y},\bar{\theta})=F(x,y,\theta)$.
\end{proposition}
\begin{proof}
    Let $(x,y,\theta)\in K$. Since $b_1\varsigma(\theta-\omega)\leq y\leq b_1\rho(\theta-\omega)$, we have that
    \begin{align*}
        \bar{x} &= h(x) + b_0g(\theta) + y\leq c + d\rho(\theta)+b_0g(\theta)+b_1\rho(\theta-\omega)=\rho(\theta+\omega),\\
        \bar{x} &= h(x) + b_0g(\theta) + y\geq -c +d\varsigma(\theta)+b_0g(\theta)+b_1\varsigma(\theta-\omega)=\varsigma(\theta+\omega).
    \end{align*}
    Moreover, since $\varsigma(\theta)\leq x\leq\rho(\theta)$ and $\bar{y} = b_1 x$, we have that
    \begin{align*}
        b_1\varsigma(\theta)\leq \bar{y}\leq b_1\rho(\theta).
    \end{align*}
    Therefore, we obtain that
    \begin{align*}
        &\varsigma(\bar{\theta})\leq \bar{x}\leq\rho(\bar{\theta}),\\
        &b_1\varsigma(\bar{\theta}-\omega)\leq \bar{y}\leq b_1\rho(\bar{\theta}-\omega).
    \end{align*}
    Hence, $F(x,y,\theta)=(\bar{x},\bar{y},\bar{\theta})\in K$.
\end{proof}
Using this forward invariant set $K$, we can prove the existence of a compact and connected invariant set $\Lambda$ which, for $b_1>0$ sufficiently small, attracts all the points $(x,y,\theta)\in\R^2\times\T$. Before that we have to introduce the distance to a set. Given a norm $\norm{\cdot}$ in $\R^n$, the distance between a point $p\in\R^n$ and a set $Z\subset\R^n$ is defined by
\begin{align*}
    \mathbf{d}(p,Z)=\inf_{z\in Z}\norm{p-z}.
\end{align*}
Now we are ready to state the result about the existence of a compact connected invariant set $\Lambda$.
\begin{theorem}\label{Theorem_compact_invariant_set}
    The set $\Lambda\subset\R\times\R\times\T$ defined by
    \begin{align*}
        \Lambda=\bigcap_{n\geq0} F^n(K),
    \end{align*}
    is compact, invariant and connected. Moreover, if $b_1>0$ is sufficiently small then for all $(\mathbf{x},\theta)\in \R^2\times\T$ we have that
    \begin{align}\label{eq_limit}
        \lim_{n\to\infty} \mathbf{d}(F^n(\mathbf{x},\theta),K) = 0.
    \end{align}
\end{theorem}
\begin{proof}
    Let $K_n=F^n(K)$ and $(\mathbf{x},\theta)=(x,y,\theta)\in \R^2\times\T$. Since $F(K)\subset K$, we have that $K_n$ is a connected compact set and $K_{n+1}\subset K_n$ for all $n\geq0$. Then $\Lambda$ is 
    a non-empty compact connected set because it is the intersection of nested non-empty compact and connected sets.
    We have the estimate
    \begin{align*}
        &F_1(x,y,\theta) = h(x) + b_0 g(\theta) + y \leq dx + c + b_0 g(\theta) + y = L_1(x,y,\theta),\\
        &F_2(x,y,\theta) = b_1x = L_2(x,y,\theta),\\
        &F_3(x,y,\theta) = \theta+\omega = L_3(x,y,\theta),
    \end{align*}
    where $F=(F_1,F_2,F_3)$ and $L=(L_1,L_2,L_3).$
    The third component of each system is decoupled and $F_3^n(x,y,\theta) = L_3^n(x,y,\theta)$ for all $n\geq0$. If we assume by induction that $F_1^n(x,y,\theta) \leq L_1^n(x,y,\theta)$ and $F_2^n(x,y,\theta) \leq L_2^n(x,y,\theta)$ then
    \begin{align}
        F_1^{n+1}(x,y,\theta) &= h(F_1^{n}(x,y,\theta)) + b_0 g(F_3^{n}(x,y,\theta)) + F_2^{n}(x,y,\theta)\notag\\ 
        &\leq dF_1^{n}(x,y,\theta) + c + b_0 g(F_3^{n}(x,y,\theta)) + F_2^{n}(x,y,\theta)\notag\\
        &\leq dL_1^{n}(x,y,\theta) + c + b_0 g(L_3^{n}(x,y,\theta)) + L_2^{n}(x,y,\theta)\notag\\
        &= L_1^{n+1}(x,y,\theta). \label{ineq_linear}
    \end{align}
    Also, we obtain that
    \begin{align*}
        F_2^{n+1}(x,y,\theta) = b_1F_1^{n}(x,y,\theta) \leq b_1L_1^{n}(x,y,\theta) = L_2^{n+1}(x,y,\theta).
    \end{align*}
    If $\mathcal{\tilde{L}}$ is the corresponding operator of the system \eqref{ds_linear_system_below}, given by the map $\tilde{L}$, then we can get that $F_1^n(x,y,\theta) \geq \tilde{L}_1^n(x,y,\theta)$ and $F_2^n(x,y,\theta) \geq \tilde{L}_2^n(x,y,\theta)$ for all $n\geq0$.
    This implies that
    \begin{align*}
        \mathcal{\tilde{L}}_i^{n}(\eta)(\theta)\leq\mathcal{F}_i^{n}(\eta)(\theta) \leq \mathcal{L}_i^{n}(\eta)(\theta),
    \end{align*}
    for any $\eta$ curve, any $\theta\in\T$ and any $n\geq0$ where $\mathcal{F}_i$ denotes the $i$-component of $\mathcal{F}$.
    Assume $(x,y,\theta)\not\in K$. Looking at the definition of $K$, there are two options: 
    \begin{enumerate}
        \item $x>\rho(\theta)$ or $x<\varsigma(\theta)$. \label{option_1}
        \item $y>b_1\rho(\theta-\omega)$ or $y<b_1\varsigma(\theta-\omega)$. \label{option_2}
    \end{enumerate}
    We can divide these cases in several steps. We start by considering when condition  \itemref{option_1} is true and condition \itemref{option_2} is false.
    \begin{itemize}
        \item If $b_1\varsigma(\theta-\omega)\leq y\leq b_1\rho(\theta-\omega)$ then considering preimages we have that $\varsigma(\theta-\omega)\leq F_1^{-1}(x,y,\theta)\leq\rho(\theta-\omega)$. Hence, repeating the argument in \eqref{ineq_linear} we obtain $\varsigma(\theta)\leq x\leq\rho(\theta)$. Hence, we have $F(x,y,\theta)\in K$.
    \end{itemize}
    Now we consider when condition \itemref{option_1} is false and condition \itemref{option_2} is true.
    \begin{itemize}
        \item If $\varsigma(\theta)\leq x\leq\rho(\theta)$ then $b_1\varsigma(\theta)\leq \bar{y}\leq b_1\rho(\theta)$. Hence, we have $F(x,y,\theta)\in K$. 
    \end{itemize}
    The last case is both conditions \itemref{option_1} and \itemref{option_2} are true. 
    \begin{itemize}   
        \item Let $\varphi_0(\theta):=(x,y)$ for all $\theta\in\T$. In order to follow the orbit of the point, we can compute the iterates of the graph of $\varphi_0$. Let $\varphi_\rho\colon\T\to\R^2$ be the invariant function of system \eqref{ds_linear_system}. Note that
        \begin{align*}
            L^n(\varphi_0(\theta-n\omega),\theta-n\omega) =
            \begin{pmatrix}
                \mathcal{L}^n(\varphi_0)(\theta)\\
                \theta
            \end{pmatrix}
            \xrightarrow[]{n\to\infty}
            \begin{pmatrix}
                \varphi_\rho(\theta)\\
                \theta
            \end{pmatrix}
            =
            \begin{pmatrix}
                \rho(\theta)\\
                b_1\rho(\theta-\omega)\\
                \theta
            \end{pmatrix}
        \end{align*}
        Hence, for the first component we have that
        \begin{align*}
            &\mathcal{F}^n_1(\varphi_0)(\theta)\leq \mathcal{L}^n_1(\varphi_0)(\theta)\xrightarrow[]{n\to\infty}\rho(\theta).
        \end{align*}
        For the second component we have that
        \begin{align*}
            &\mathcal{F}^n_2(\varphi_0)(\theta)\leq \mathcal{L}^n_2(\varphi_0)(\theta)\xrightarrow[]{n\to\infty}b_1\rho(\theta-\omega).
        \end{align*}
        Moreover, similarly we have that
        \begin{align*}
            &\mathcal{F}^n_1(\varphi_0)(\theta)\geq \mathcal{\tilde{L}}^n_1(\varphi_0)(\theta)\xrightarrow[]{n\to\infty}\varsigma(\theta),
        \end{align*}
        and
        \begin{align*}
            &\mathcal{F}^n_2(\varphi_0)(\theta)\geq \mathcal{\tilde{L}}^n_2(\varphi_0)(\theta)\xrightarrow[]{n\to\infty}b_1\varsigma(\theta-\omega).
        \end{align*}
        Then, we have that
        \begin{align}
            &\varsigma(\theta)\leq\liminf_{n\to\infty}\mathcal{F}^n_1(\varphi_0)(\theta)\leq\limsup_{n\to\infty}\mathcal{F}^n_1(\varphi_0)(\theta)\leq \rho(\theta),\label{ineq_first_com}\\
            &b_1\varsigma(\theta-\omega)\leq\liminf_{n\to\infty}\mathcal{F}^n_2(\varphi_0)(\theta)\leq\limsup_{n\to\infty}\mathcal{F}^n_2(\varphi_0)(\theta)\leq b_1\rho(\theta-\omega),\label{ineq_second_com}
        \end{align}
        for all $\theta\in\T$.
        Assume by contradiction that 
        \begin{align*}
            \limsup_{n\to\infty}\mathbf{d}(F^{n}(x,y,\theta),K) > 0.
        \end{align*}
        Replacing $\{F^n(x,y,\theta)\}_n$ by a suitable subsequence, we have that there exists some $\delta>0$ such that $\mathbf{d}(F^{n_k}(x,y,\theta),K)>\delta$ for all $k\geq0$. In particular,
        \begin{align*}
            \mathbf{d}(F^{n_k}(x,y,\theta),\text{Graph}(\varphi_\rho))>\delta,\\
            \mathbf{d}(F^{n_k}(x,y,\theta),\text{Graph}(\varphi_\varsigma))>\delta,
        \end{align*}
        for all $k\geq0$. Note that $\mathcal{F}^n(\varphi_0)$ contains $F^n(x,y,\theta)$, and similarly for $\mathcal{L}$ and $\mathcal{\tilde{L}}$. Explicitly, we have that $F_1^n(x,y,\theta)=\mathcal{F}_1^n(\varphi_0)(\theta+n\omega)$ and $F_2^n(x,y,\theta)=\mathcal{F}_2^n(\varphi_0)(\theta+n\omega)$. Let $\{\theta_n\}_n\subset\T$ be defined by $\theta_n=\theta+n\omega$ for all $n\geq0$. Note that this sequence $\{\theta_n\}_n$ is dense in $\T$. Assume that
        \begin{align}
            &\mathcal{F}_1^n(\varphi_0)(\theta_n)>\rho(\theta_n),\notag\\
            &\mathcal{F}_2^n(\varphi_0)(\theta_n)<b_1\varsigma(\theta_n-\omega),\label{hip_2}
        \end{align}
        the other cases can be done similarly. In this case,
        \begin{align*}
            &\mathcal{F}_1^{n_k}(\varphi_0)(\theta_{n_k})\geq\rho(\theta_{n_k})+\delta.
        \end{align*}
        Therefore,
        \begin{align}
            \liminf_{k\to\infty}\mathcal{F}_1^{n_k}(\varphi_0)(\theta_{n_k})&\geq\liminf_{k\to\infty}\rho(\theta_{n_k})+\delta \notag\\
            &> \liminf_{k\to\infty}\rho(\theta_{n_k}) \label{ineq_contradict}
        \end{align}
        The inequality \eqref{ineq_contradict} is a contradiction with the inequality \eqref{ineq_first_com}.
        \begin{claim}
            The inequality \eqref{ineq_first_com} implies that
            \begin{align*}
                \liminf_{n\to\infty}\mathcal{F}^n_1(\varphi_0)(\theta_n)\leq \liminf_{n}\rho(\theta_n).
            \end{align*}
        \end{claim}
        \textit{Proof.}
        Taking a suitable convergent subsequence $\{\theta_{n_l}\}_l$ we have that
        \begin{align*}
            \lim_{l\to\infty}\mathcal{F}^{n_l}_1(\varphi_0)(\theta_{n_l})\leq \lim_{l\to\infty}\mathcal{L}^{n_l}_1(\varphi_0)(\theta_{n_l}) = \lim_{l\to\infty}\rho(\theta_{n_l}).
        \end{align*}
        The last equality is true because, assuming $\theta_{n_l}\xrightarrow[]{l\to\infty}\tilde{\theta}$, we have the following estimates
        \begin{align*}
            \abs{\mathcal{L}^{n_l}_1(\varphi_0)(\theta_{n_l})-\rho(\tilde\theta)}&\leq \abs{\mathcal{L}^{n_l}_1(\varphi_0)(\theta_{n_l})-\mathcal{L}^{n_l}_1(\varphi_0)(\tilde\theta)} + \abs{\mathcal{L}^{n_l}_1(\varphi_0)(\tilde\theta)-\rho(\tilde\theta)}\\
            &\leq \text{Lip}(\mathcal{L}^{n_l}_1(\varphi_0))\abs{\theta_{n_l}-\tilde\theta} + \norm{\mathcal{L}^{n_l}_1(\varphi_0)-\rho}_L\\
            &\leq \text{Lip}(\rho)\abs{\theta_{n_l}-\tilde\theta} + \norm{\mathcal{L}^{n_l}_1(\varphi_0)-\rho}_L\xrightarrow[]{l\to\infty}0.
        \end{align*}
        \hfill\ensuremath{\Diamond}

        We finish the proof of the Theorem \ref{Theorem_compact_invariant_set}. From the inequality \eqref{hip_2}, we can use a similar argument with the limit superior to get a contradiction with the inequality \eqref{ineq_second_com}. Finally, it follows that
        \begin{align*}
            \limsup_{n\to\infty}\mathbf{d}(F^{n}(x,y,\theta),K) = 0.
        \end{align*}
        Therefore, we conclude that the limit \eqref{eq_limit} exists and
        \begin{align*}
            \lim_{n\to\infty}\mathbf{d}(F^{n}(x,y,\theta),K) = 0.
        \end{align*}
    \end{itemize}    
\end{proof}
\begin{remark}
    The prove of Theorem \ref{Theorem_compact_invariant_set} is done for positive $b_1$. The case where $b_1$ is negative requires to consider second iterates and is a bit more involved but is similar.
\end{remark}
We have seen that all the meaningful dynamics happen on the invariant set $\Lambda$.
Additionally, if $b_1=0$ we can find an expression for the points that go to an invariant curve of the system \eqref{ds_system} contained in the plane $y=0$.
\begin{proposition}\label{proposition_attracting_set_b_1_0}
    Let $b_1=0$ and $\varphi\colon\T\to\R$ be an invariant curve of the system \eqref{one_d_ds_system}.
    \begin{enumerate}
        \item For all $(x,y,\theta)\in \R^2\times\T$ we have that $F(x,y,\theta)\in\{y=0\}$.
        \item There exists a function $\Gamma\colon\R\times\T\to\R$ such that if $(x,y,\theta)\in \R^2\times\T\smallsetminus\{y=0\}$ then $F(x,\Gamma(x,\theta),\theta) = (\varphi(\theta+\omega),0,\theta+\omega)$.
    \end{enumerate}
\end{proposition}
\begin{proof}
    Since $b_1=0$ for every $(x,y,\theta)\in \R^2\times\T$ we have that $ F_2(x,y,\theta) = b_1 x = 0$. We define $\Gamma$ by
    \begin{align*}
        \Gamma(x,\theta) := \varphi(\theta+\omega) - h(x) - b_0 g(\theta).
    \end{align*}
    Hence, if we consider the graph $(x,\Gamma(x,\theta),\theta)$ we have that
    \begin{align*}
        F_1(x,\Gamma(x,\theta),\theta) = h(x) + b_0 g(\theta) + \varphi(\theta+\omega) - h(x) - b_0 g(\theta) = \varphi(\theta+\omega).
    \end{align*}
\end{proof}
\begin{remark}
    Let $b_1=0$. When $\varphi$ is an invariant curve of the system \eqref{one_d_ds_system}, the graph of $\Gamma$ is the set of points in the system \eqref{ds_system} that converge in one iterate to the graph of $\varphi$. Note that this is independent of the regularity of $\varphi$. 
\end{remark}

\section{Reducibility of an analytic curve}\label{section_reducibility_analytic}
In this section we aim to show that the reducibility property is preserved if $\abs{b_1}$ is sufficiently small and the invariant curve is analytic.
Given a curve $\varphi=(\varphi_x,\varphi_y)\colon\mathbb{T}\to\mathbb{R}^2$, we aim to understand the local dynamics of the system \eqref{ds_system} near the curve $\varphi$. If we consider a perturbation of the curve $\varphi$ by $\delta$, we can compute the approximate behaviour near $\varphi$ using the Taylor expansion:
\begin{align*}
    F_{1,2}(\varphi(\theta)+\delta,\theta) = F_{1,2}(\varphi(\theta),\theta) + D_{\mathbf{x}}F_{1,2}(\varphi(\theta),\theta)\delta + o(\norm{\delta}).
\end{align*}
When the curve $\varphi$ is invariant, its linear normal behaviour  is described by the following linear quasiperiodic skew-product
\begin{align}\label{system_linear}
    \begin{cases}
        \bar{\mathbf{x}} = J(\theta)\mathbf{x},\\
        \bar{\theta} = \theta+\omega,
    \end{cases}
\end{align}
where $J(\theta)=DF_{1,2}(\varphi(\theta))$ is the Jacobian in the normal direction $\mathbf{x}$,
\begin{align*}
    J(\theta) &=
    \begin{pmatrix}
        Dh(\varphi_x(\theta)) & 1\\
        b_1 & 0
    \end{pmatrix}.
\end{align*}
The dynamics of the linear quasiperiodic skew-product \eqref{system_linear} can be studied by means of its Lyapunov exponents, see Appendix \ref{append_MET} for an introduction to the Lyapunov exponent of a cocycle. If we assume that there exists $P\colon\T\to GL(2,\R)$ and a constant matrix $B\in GL(2,\R)$ such that
\begin{enumerate}
    \item $\log^+\norm{P(\cdot)},\log^+\norm{P(\cdot)^{-1}}\in L^1(\T)$.\label{chof_prop_1}
    \item $J(\theta)P(\theta)=P(\theta+\omega)B$ for all $\theta\in\T$.\label{chof_prop_2}
\end{enumerate}
Then, from \cite[Proposition 4.1.7]{Arnold1998RDS} we know that the Lyapunov exponents of the cocycle $M$ and the constant matrix $B$ coincide. 
The aim now is to construct a change of coordinates $P$ satisfying the properties \ref{chof_prop_1} and \ref{chof_prop_2} which preserves the Lyapunov exponents and simplify the study of the system \eqref{ds_linear_system}. In this direction, we define the concept of reducibility.
\begin{definition}\label{def_reducibility}
    We say that a curve $\varphi\colon\T\to\R^2$ is \textbf{reducible} if and only if there exists a change of variables $\mathbf{x}=P(\theta)\mathbf{z}$ such that $P(\theta+\omega)^{-1}A(\theta)P(\theta)=B$ where $A$ is the matrix in system \eqref{system_linear} and $B$ is a constant matrix that does not depend on $\theta$. We will say that an analytic curve $\varphi\colon\T\to\R^2$ is \textbf{analytically reducible} when is reducible with $P$ analytic.
\end{definition}
\begin{remark}
    Note that if we find an analytic change of coordinates $P\colon\T\to GL(2,\R)$ then property \ref{chof_prop_1} is satisfied. Hence, an analytic curve is analytically reducible if and only if there exists an analytic change of coordinates $P$ satisfying the properties \ref{chof_prop_1} and \ref{chof_prop_2}.
\end{remark}
Assume that $\varphi(\theta)=(\varphi_x(\theta),\varphi_y(\theta))$ where we allow $\varphi$ having some dependence on $b_0$. In particular, $\varphi(\theta)$ is not assumed to be an invariant curve of the system \eqref{ds_system}. Additionally, assume that the equation
\begin{align}\label{eq_ondimreducibility}
    Dh(\varphi_x(\theta))\rho(\theta) = \lambda\rho(\theta+\omega)
\end{align}
has a positive solution $\rho$. 
The existence of a solution of equation \eqref{eq_ondimreducibility} is related to the zeros of $Dh\circ\varphi_x$. Indeed, if $h$ and $\varphi_x$ are analytic, $\omega$ is Diophantine and $Dh(\varphi_x(\theta))$ has no zeros for all $\theta\in\T$ then there exists a positive solution of equation \eqref{eq_ondimreducibility}, see \cite[Lemma 3.7]{Jorba2018OnNon}.
Note that, since $\varphi(\theta)=\varphi(\theta,b_0)$, the function $\rho=\rho(\theta,b_0)$ may depend on $b_0$ also. From equation \eqref{eq_ondimreducibility} we observe that
\begin{align*}
    \lambda=\lambda(b_0)=\exp\left(\frac{1}{2\pi}\int_\T\log Dh(\varphi_x(\theta,b_0))d\theta\right).
\end{align*}

Since $\rho$ is positive and analytic, we have that $\log\rho(\theta)-\log\rho(\theta+2\omega)$ is well defined and integrable. Hence, by the Jensen's inequality, we have that
\begin{align*}
    \mu=\mu(b_0):=\frac{1}{2\pi}\int_\T \frac{\rho(\theta,b_0)}{\rho(\theta+2\omega,b_0)}d\theta\geq \exp\left(\frac{1}{2\pi}\int_\T \log\frac{\rho(\theta,b_0)}{\rho(\theta+2\omega,b_0)}d\theta\right) = 1.
\end{align*}

Now we start the procedure to construct the change that analytically reduce system \eqref{system_linear}. Let $s\colon\T\to\R$ be some function. Now consider the change of variables
\begin{align*}
    P_0(\theta) &=
    \begin{pmatrix}
        \rho(\theta) & 0\\
        0 & s(\theta)
    \end{pmatrix}.
\end{align*}
Hence, we have that
\begin{align*}
    P_0(\theta+\omega)^{-1}J(\theta)P_0(\theta) &=
    \begin{pmatrix}
        \rho(\theta+\omega)^{-1} & 0\\
        0 & s(\theta+\omega)^{-1}
    \end{pmatrix}
    \begin{pmatrix}
        Dh(\varphi_x(\theta)) & 1\\
        b_1 & 0
    \end{pmatrix}
    \begin{pmatrix}
        \rho(\theta) & 0\\
        0 & s(\theta)
    \end{pmatrix}\\
    &=
    \begin{pmatrix}
        \lambda & \rho(\theta+\omega)^{-1}s(\theta)\\
        b_1\rho(\theta)s(\theta+\omega)^{-1} & 0
    \end{pmatrix}.
\end{align*}
If we chose $s(\theta)=\rho(\theta+\omega)$ then we obtain that
\begin{align*}
    P(\theta+\omega)^{-1}J(\theta)P(\theta) &=
    \begin{pmatrix}
        \lambda & 1\\
        b_1\rho(\theta)\rho(\theta+2\omega)^{-1} & 0
    \end{pmatrix}=:M(\theta).
\end{align*}
Then we can consider the linear quasiperiodic skew-product $\bar{\mathbf{x}}=M(\theta)\mathbf{x}$. Notice that $M$ can be decomposed as the following sum
\begin{align}\label{eq_first_dec}
    M(\theta) &=
    \begin{pmatrix}
        \lambda & 1\\
        b_1\mu & 0
    \end{pmatrix}
    +b_1
    \begin{pmatrix}
        0 & 0\\
        \rho(\theta)\rho(\theta+2\omega)^{-1}-\mu & 0
    \end{pmatrix}
    =: A + b_1 Q(\theta).
\end{align}

The matrix $A$ has eigenvalues $\lambda_{\pm}$ of the form
\begin{align}\label{eq_form_eigenvalues}
    \lambda_{\pm}(b_1,\mu,\lambda) &= \frac{\lambda\pm\sqrt{\lambda^2+4b_1\mu}}{2}.
\end{align}
Now we define  a matrix $P=P(b_1,\mu,\lambda)$ of the form
\begin{align*}
    P(b_1,\mu,\lambda) &=
    \begin{pmatrix}
        1 & 1\\
        \frac{\sqrt{\lambda^2+4b_1\mu}-\lambda}{2} & \frac{-\sqrt{\lambda^2+4b_1\mu}-\lambda}{2}
    \end{pmatrix},
\end{align*}
such that 
\begin{align*}
    P(b_1,\mu,\lambda)^{-1} &= \frac{-1}{\sqrt{\lambda^2+4b_1\mu}}
    \begin{pmatrix}
        \frac{\sqrt{\lambda^2+4b_1\mu}+\lambda}{2} & -1\\
        -\frac{\sqrt{\lambda^2+4b_1\mu}-\lambda}{2} & 1
    \end{pmatrix}.
\end{align*}
Note that this change of coordinates diagonalise the constant matrix A, i.e.,
\begin{align}\label{eq_diag_0}
    P(b_1,\mu,\lambda)^{-1}AP(b_1,\mu,\lambda)=D,    
\end{align}
where $D=\text{diag}(\lambda_+,\lambda_-)$.
If we perform the change of coordinates $\mathbf{x}=P\mathbf{y}_0$ then
\begin{align}
    \bar{\mathbf{y}}_0 &= [P(b_1,\mu,\lambda)^{-1}(A + b_1 Q(\theta))P(b_1,\mu,\lambda)]\mathbf{y}_0 = \bar{M}(\theta)\mathbf{y}_0, \label{choc_noangle}
\end{align}
    with $\bar{M}(\theta)= D + b_1 P(b_1,\mu,\lambda)^{-1}Q(\theta)P(b_1,\mu,\lambda)$.
Since $Q(\theta)$ has zero average, the matrix
\begin{align}\label{eq_def_q_0}
    \tilde{Q}(\theta)=\tilde{Q}(\theta,b_1,\mu,b_0)=P(b_1,\mu,\lambda)^{-1}Q(\theta)P(b_1,\mu,\lambda),
\end{align}
has also zero average and has bounded norm.
Consider the near identity change of variables $\mathbf{y}_0=(Id+b_1S(\theta))\mathbf{y}_1$ that depends on the angle $\theta$. Then \eqref{choc_noangle} is transformed into
\begin{align}\label{chaofc_second}
    \bar{\mathbf{y}}_1=(Id+b_1S(\theta+\omega))^{-1}(D + b_1 Q_0(\theta))(Id+b_1S(\theta))\mathbf{y}_1.
\end{align}
We want to conjugate the matrix $\bar{M}(\theta)$ with another one which is closer to $D$. Hence, we impose that the terms of first order in \eqref{chaofc_second} are equal to $D$ and we maintain the term of higher order that depends on the angle. We want to find a matrix $S(\theta)$ such that
\begin{align*}
    (Id+b_1S(\theta+\omega))D-[(D + b_1 Q_0(\theta))(Id+b_1S(\theta))] = O(b_1^2),
\end{align*}
where $O(b_1^2)$ is uniform with respect to $\theta$.
If we perform the computations we see that
\begin{align*}
    &(Id+b_1S(\theta+\omega))D-(D + b_1 Q_0(\theta))(Id+b_1S(\theta)) \\
    &= (Id+b_1S(\theta+\omega))D-D - b_1 Q_0(\theta)-b_1DS(\theta) - b_1^2 Q_0(\theta)S(\theta)\\
    &= b_1S(\theta+\omega)D - b_1 Q_0(\theta) - b_1DS(\theta) + O(b_1^2).
\end{align*}
Hence, we want to impose that
\begin{align}\label{eq_coeff_S}
    S(\theta+\omega)D=DS(\theta)+Q_0(\theta).
\end{align}
Assume $S(\theta) = (s_{kj}(\theta))_{kj}$. Then we have that
\begin{align*}
    \begin{pmatrix}
        \lambda_+s_{00}(\theta+\omega) & \lambda_-s_{01}(\theta+\omega)\\
        \lambda_+s_{10}(\theta+\omega) & \lambda_-s_{11}(\theta+\omega)
    \end{pmatrix}
    =
    \begin{pmatrix}
        \lambda_+s_{00}(\theta) & \lambda_+s_{01}(\theta)\\
        \lambda_-s_{10}(\theta) & \lambda_-s_{11}(\theta)
    \end{pmatrix}
    + Q_0(\theta).
\end{align*}

In order to find a solution $S$ of equation \eqref{eq_coeff_S} we need to introduce the Diophantine numbers and the space of real analytic functions on some complex strip containing the real line.
\begin{definition}
    Let $\gamma$ and $\tau$ be positive numbers. We will say that $\omega\in\R$ satisfies a \textbf{$(\gamma,\tau)$-Diophantine condition} if
    \begin{align}\label{eq_Diophantine_Cond}
        \abs{k\omega-2\pi m}\geq\frac{\gamma}{\abs{k}^\tau},
    \end{align}
    for all $(m,k)\in\Z\times(\Z\smallsetminus\{0\})$. We will say that $\omega\in\R$ is \textbf{Diophantine} if there exists a pair of positive numbers $(\gamma,\tau)$ such that $\omega$ satisfies a $(\gamma,\tau)$-Diophantine condition.
\end{definition}
\begin{remark}\label{remark_diophantine}
    The $(\gamma,\tau)$-Diophantine condition \eqref{eq_Diophantine_Cond} can be equivalently expressed as
    \begin{align*}
        \abs*{\omega-2\pi \frac{m}{k}}\geq\frac{\gamma}{\abs{k}^{\tau+1}},
    \end{align*}
\end{remark}
Now we introduce the notation we will use for \textbf{Banach spaces of analytic functions} defined on a complex strip.
\begin{itemize}
    \item We will denote by $\mathbf{H}_\varrho$ the set of real analytic and $2\pi$-periodic functions which are analytic on the complex strip $\mathbf{K}_\varrho := \{z\in\C\mid\abs{\Im(z)}\leq\varrho\}$, endowed with the sup norm $\norm{f}_\varrho=\sup_{z\in\mathbf{K}_\varrho}\abs{f(z)}$.
    \item We will denote by $\mathbf{H}_\varrho^2$ the space of real analytic functions which are analytic on the complex strip $\mathbf{K}_\varrho^2 := \{z=(z_0,z_1)\in\C^2\mid\abs{\Im(z_j)}\leq\varrho, j\in\{0,1\}\}$, endowed with the norm $\norm{f}_\varrho=\sup_{z\in\mathbf{K}_\varrho^2}\norm{f(z)}_\infty$.
    \item If there is no special mention all the matrices we consider here are in $GL(2,\R)$ and all the matrix functions $A(\cdot)\colon\C\to GL(2,\C)$ are extensions of real analytic matrix functions $A(\cdot)\colon\T\to GL(2,\R)$. In the same spirit as in the scalar case, if $A=A(z)=(a_{jl}(z))_{j,l}$ then we define $\norm{A}_\varrho=\sup_{z\in\mathbf{K}_\varrho}\norm{A(z)}_{\infty}$. 
\end{itemize} 
Given a real analytic matrix $A(\cdot)=(a_{jl}(\cdot))_{jl}\colon\T\to GL(2,\R)$, then $\bar{A}=(\bar{a}_{jl})_{jl}$ where $\bar{a}_{jl}=\hat{a}_{jl}[0]$ and $\hat{a}_{jl}[0]$ is the normalized zero Fourier coefficient of $a_{jl}$.

We state some results involving these spaces that will be useful, see \cite{Jorba2018OnNon}. The Lemma \ref{Lemma_Diophantine_estimate} allows having some control over the small divisors problem.
\begin{lemma}\label{Lemma_Diophantine_estimate}
    If $\omega$ satisfy a $(\gamma,\tau)$-Diophantine condition and $r\in\R$ then
    \begin{align*}
        \frac{1}{\abs{e^{ik\omega}-r}} \leq
        \begin{cases}
            \frac{\pi 2^\tau}{\gamma}\abs{k}^\tau &\text{ for }\abs{r}=1,\\
            \frac{1}{\abs{1-\abs{r}}} &\text{ for }\abs{r}\neq1.
        \end{cases}
    \end{align*}
    for all $k\in\Z\smallsetminus\{0\}$.
\end{lemma}
\begin{proof}
    Let $\abs{r}\neq1$. Then we can use the estimate
    \begin{align*}
        \abs{e^{ik\omega}-r}\geq\abs{1-\abs{r}},
    \end{align*}
    to show that
    \begin{align*}
        \frac{1}{\abs{e^{ik\omega}-r}} \leq \frac{1}{\abs{1-\abs{r}}}.
    \end{align*}
    Let $r=1$.
    If $\abs{x}\leq\frac{\pi}{2}$ then $\abs{\sin(x)}\geq\frac{2}{\pi}\abs{x}$. Hence, we have that
    \begin{align*}
        \abs{e^{ik\omega}-1} &= 2\abs*{\sin\left(\frac{k\omega}{2}\right)}\geq \frac{2}{\pi} \min_{k,m\in\Z\smallsetminus\{0\}\times\Z}\abs{k\omega-2\pi m}\\
        &\geq \frac{2\gamma}{\pi}\abs{k}^{-\tau}.
    \end{align*}
    Let $r=-1$. Since $(z+1)(z-1)=(z^2-1)$ we have that
    \begin{align*}
        \frac{1}{\abs{e^{ik\omega}+1}} = \frac{\abs{e^{ik\omega}-1}}{\abs{e^{2ik\omega}-1}}\leq \frac{2}{\abs{e^{2ik\omega}-1}} \leq \frac{\pi 2^\tau}{\gamma}\abs{k}^\tau.
    \end{align*}
    
\end{proof}
The Lemma~\ref{lemma_cf_estimate} establishes bounds on the Fourier coefficients of a real-analytic function on $\mathbf{H}_\varrho$.
\begin{lemma}\label{lemma_cf_estimate}
    If $f\in\mathbf{H}_\varrho$ then $\abs*{\hat{f}[k]}\leq \norm{f}_{\varrho}e^{-\abs{k}\varrho}$.
\end{lemma}
The Lemmas \ref{Lemma_existenceRealAnalytic} and~\ref{Lemma_SummableSeries} are well-known results concerning uniform convergence on compact sets and the convergence of exponential series.
\begin{lemma}\label{Lemma_existenceRealAnalytic}
    Let $\delta\in(0,\varrho)$ and $\{f_k\}_k\subset\mathbf{H}_\varrho$. If for all $\delta$ there exists a sequence $\{M_k(\delta)\}_{k\in\Z}$ of positive numbers such that $\norm{f_k}_{\varrho-\delta}\leq M_k(\delta)$ and $\sum_{k\in\Z}M_k(\delta)$ is convergent, then $f(z)=\sum_{k\in\Z}f_k(z)$ converges to an analytic function on the interior of $\mathbf{K}_\varrho$ and $\norm{f}_{\varrho-\delta}\leq\sum_{k\in\Z}M_k(\delta)$ for all $\delta\in(0,\varrho)$. 
\end{lemma}
\begin{lemma}\label{Lemma_SummableSeries}
    Let $\delta$ and $\tau$ be positive numbers. Then the series
    \begin{align*}
        \sum_{k\in\Z\smallsetminus\{0\}}\abs{k}^\tau e^{-\abs{k}\delta}
    \end{align*}
    is convergent and there exists a positive constant $C(\tau)$ such that
    \begin{align*}
        \sum_{k\in\Z\smallsetminus\{0\}}\abs{k}^\tau e^{-\abs{k}\delta} \leq C(\tau)\delta^{-(\tau+1)}.
    \end{align*}
\end{lemma}
The following Lemma shows that an analytic solution of equation \eqref{eq_ondimreducibility} is continuous with respect to the given function $\varphi_x$.
\begin{lemma}\label{lemma_eq_cont}
    Let $\omega$ satisfy a $(\gamma,\tau)$-Diophantine condition.
    Assume $\mathbf{f}_0,\mathbf{f}_1\in\mathbf{H}_\varrho$ for some $\varrho>0$. Let $\rho_0,\rho_1$ be the solutions of the following equation
    \begin{align*}
        Dh(\mathbf{f}_j(z))\rho_j(z) = \lambda_j\rho_j(z+\omega),
    \end{align*}
    for $j=0,1$. Then, for all $\delta\in(0,\varrho)$ there exists a constant $c=c(\gamma,\tau)$ such that $$\norm{\rho_0-\rho_1}_{\varrho-\delta}\leq c\delta^{-(\tau+1)}\norm{\mathbf{f}_0-\mathbf{f}_1}_{\varrho}.$$
\end{lemma}
\begin{proof}
    Let $\xi_j=\log\rho_j$ and $\tilde{\xi}=\xi_0-\xi_1$. Then, the function $\tilde{\xi}$ satisfies the equation
    \begin{align}\label{eq_fourier_simple}
        \log Dh(\mathbf{f}_0(z))-\log Dh(\mathbf{f}_1(z))+\tilde{\xi}(z) = \log\lambda_0-\log\lambda_1+\tilde{\xi}(z+\omega).
    \end{align}
    Let $\mathbf{\tilde{f}}(z)=\log Dh(\mathbf{f}_0(z))-\log Dh(\mathbf{f}_1(z))$.
    Note that, since $f_0$ and $f_1$ are $2\pi$-periodic, there exists a positive $L>0$ such that
    \begin{align*}
        \norm{\mathbf{\tilde{f}}}_{\varrho}\leq L\norm{\mathbf{f}_0-\mathbf{f}_1}_{\varrho}.
    \end{align*}
    From \eqref{eq_fourier_simple}, we can obtain the following relation for the Fourier coefficients of $\tilde{\xi}$,
    \begin{align*}
        \mathbf{\hat{\tilde{f}}}[k]+\hat{\tilde{\xi}}[k] = e^{ik\omega}\hat{\tilde{\xi}}[k],
    \end{align*}
    for $k\neq0$. 
    Hence, using Lemma \ref{lemma_cf_estimate}, Lemma \ref{Lemma_existenceRealAnalytic} and Lemma \ref{Lemma_SummableSeries} we obtain that there exists some constants $c_0(\gamma,\tau)$ and $c_1(\tau)$ such that
    \begin{align*}
        \norm{\tilde{\xi}}_{\varrho-\delta} &\leq \sum_{k\in\Z\smallsetminus\{0\}} \abs{\hat{\tilde{\xi}}[k]}e^{\abs{k}(\varrho-\delta)} \leq c_0(\gamma,\tau)\sum_{k\in\Z\smallsetminus\{0\}} \abs{k}^{\tau}\abs*{\mathbf{\hat{\tilde{f}}}[k]}e^{\abs{k}(\varrho-\delta)}\leq c_0(\gamma,\tau)\norm{\mathbf{\tilde{f}}}_{\varrho}\sum_{k\in\Z\smallsetminus\{0\}} \abs{k}^{\tau}e^{-\abs{k}\delta}\\
        &\leq c_0(\gamma,\tau)c_1(\tau)\delta^{-(\tau+1)}\norm{\mathbf{\tilde{f}}}_{\varrho}\leq c_0(\gamma,\tau)c_1(\tau)L\delta^{-(\tau+1)}\norm{\mathbf{f}_0-\mathbf{f}_1}_{\varrho}.
    \end{align*}
\end{proof}
With the preceding results, we can now establish the existence of a solution to equation \eqref{eq_coeff_S}.
\begin{lemma}\label{Lemma_difference_eq}
    Let $\omega$ satisfy a $(\gamma,\tau)$-Diophantine condition. Consider the matrix system
    \begin{align}\label{eq_differenceeq}
        S(\theta+\omega)D = DS(\theta) + Q(\theta)
    \end{align}
    where $D=(d_{jl})_{jl}\in GL(2,\R)$ is an invertible fixed diagonal matrix and $Q(\theta)=(q_{jl}(\theta))_{jl}\colon\T\to GL(2,\R)$ is an analytic matrix with $q_{jl}\in\mathbf{H}_\varrho$ and zero average. For every $\delta\in(0,\varrho)$ there exists a unique analytic matrix $S(\theta)=(s_{jl}(\theta))_{jl}$ with entries in ${H}_{\varrho-\delta}$ and zero average that solves \eqref{eq_differenceeq}. Moreover, there exists a positive constant $\kappa=\kappa(\gamma,\tau)$ such that
    \begin{align*}
        \norm{S}_{\varrho-\delta} \leq \kappa d^*\delta^{-(\tau+1)}\norm{Q}_{\varrho},
    \end{align*}
    where $d^*=\norm{D^{-1}}_\infty$.
\end{lemma}
\begin{proof}
    If we consider Fourier coefficients we obtain the following equations
    \begin{align}\label{eq_fourier_coeff_0}
        (e^{ik\omega}d_j - d_l)\hat{s}_{jl}[k] = \hat{q}_{jl}[k],
    \end{align}
    for $k\in\Z$ and $j,l=1,2$. Note that, since $\hat{s}_{jl}[0]=0$, equation \eqref{eq_fourier_coeff_0} is valid for $k=0$. Moreover, for $k\in\Z\smallsetminus\{0\}$ we have that
    \begin{align*}
        \hat{s}_{jl}[k] = \frac{1}{d_je^{ik\omega} - d_l}\hat{q}_{jl}[k].
    \end{align*}
    Since $d_l,d_j\in\R$, we have that
    \begin{align*}
        \frac{1}{\abs*{d_je^{ik\omega} - d_l}}\leq 
        \frac{1}{\abs{d_j}}\abs*{e^{ik\omega} - \frac{d_l}{d_j}}^{-1}.
    \end{align*}
    Hence, if we use Lemma \ref{Lemma_Diophantine_estimate}, there exists a constant $c_0=c_0(\gamma,\tau)>0$ such that
    \begin{align*}
        \abs*{\hat{s}_{jl}[k]} \leq \pi c_0(\gamma,\tau)d^*\abs{k}^{\tau}\abs*{\hat{q}_{jl}[k]}.
    \end{align*}
    Consider the series $s_{jl}(z)=\sum_{k} \hat{s}_{jl}[k]\exp(ikz)$ where $z\in \mathbf{K}_{\varrho-\delta}$. Hence, by Lemma \ref{Lemma_SummableSeries}, for any $\delta\in(0,\varrho)$ there exists a positive $c_1=c_1(\tau)$ such that
    \begin{align*}
        \norm{s_{jl}}_{\varrho-\delta} &\leq \sum_{k\in\Z\smallsetminus\{0\}} \abs{\hat{s}_{jl}[k]}e^{\abs{k}(\varrho-\delta)} \leq \pi c_0(\gamma,\tau)d^*\sum_{k\in\Z\smallsetminus\{0\}} \abs{k}^{\tau}\abs{\hat{q}_{jl}[k]}e^{\abs{k}(\varrho-\delta)}\\
        &\leq \pi c_0(\gamma,\tau)d^*\norm{b_{jl}}_{\varrho}\sum_{k\in\Z\smallsetminus\{0\}} \abs{k}^{\tau}e^{-\abs{k}\delta} \leq \pi c_0(\gamma,\tau)c_1(\tau)d^*\delta^{-(\tau+1)}\norm{b_{jl}}_{\varrho}.
    \end{align*}
    Hence, by Lemma \ref{Lemma_existenceRealAnalytic} the series $s_{jl}(\theta)$ defines an analytic function in ${H}_{\varrho-\delta}$. Therefore, $S(\theta)=(s_{jl}(\theta))_{jl}$ is an analytic matrix with entries in ${H}_{\varrho-\delta}$ that solves \eqref{eq_differenceeq}. Moreover, if $\kappa=\pi c_0(\gamma,\tau)c_1(\tau)$ then
    \begin{align*}
        \norm{S}_{\varrho-\delta} \leq \kappa d^*\delta^{-(\tau+1)}\norm{Q}_{\varrho}.
    \end{align*}
\end{proof}
Under smallness conditions on the parameters, we can prove that the change of coordinates in \eqref{chaofc_second} is close to the identity.
\begin{lemma}\label{lemma_q}
    Assume the hypotheses of Lemma \ref{Lemma_difference_eq} where we take $D$ as the invertible diagonal matrix with different eigenvalues from \eqref{eq_diag_0}. For all $\delta\in(0,\varrho)$, if $\abs{b_0}$ and $\abs{b_1}$ are sufficiently small then the solution $S$ of equation \eqref{eq_coeff_S} belong to $\mathbf{H}_{\varrho-\delta}$ and $\abs{b_1}\norm{S(\theta)}_{\varrho-\delta}<\frac{1}{2}$.
\end{lemma}
\begin{proof}
    We can compute the expansions with respect to $b_1$ of the eigenvalues of $D$,
    \begin{align*}
        \lambda_+ = \lambda + \frac{\mu}{\lambda}b_1 + O(b_1^2),\\
        \lambda_- = -\frac{\mu}{\lambda}b_1 + O(b_1^2).
    \end{align*}
    Hence, using Lemma \ref{Lemma_difference_eq}, for small enough $\abs{b_1}$ we have that
    \begin{align*}
        \abs{b_1}\norm{S(\theta)}_{\varrho-\delta} &\leq \abs{b_1}\kappa \abs{d^*}\delta^{-(\tau+1)}\norm{Q}_\varrho 
        = \frac{\abs{b_1}\kappa}{\abs*{\frac{\mu}{\lambda}b_1 + O(b_1^2)}\delta^{\tau+1}}\norm{Q}_\varrho
        = \frac{\kappa}{\abs*{\frac{\mu}{\lambda} + O(b_1)}\delta^{\tau+1}}\norm{Q}_\varrho.
    \end{align*}
    If $(b_0,b_1)=(0,0)$ then system \eqref{ds_system} is uncoupled. Hence, the invariant curves are the fixed points of $h$ in the $x$-component and 0 in the $y$-component. Hence, if  $\abs{b_0}$ and $\abs{b_1}$ are small then $\rho$ in equation \eqref{eq_ondimreducibility} is close to constant and $\norm{Q}_\varrho$ in equation \eqref{eq_first_dec} is small.
    Therefore, if  $\abs{b_0}$ and $\abs{b_1}$ are sufficiently small then $\abs{b_1}\norm{S(\theta)}_{\varrho-\delta}<\frac{1}{2}$.
\end{proof}
\begin{remark} 
    We can extend the Lemma \ref{Lemma_difference_eq} to the following case:
    Let $\omega$ satisfy a $(\gamma,\tau)$-Diophantine condition. Consider the matrix system  \eqref{eq_differenceeq} with
    fixed matrix
    \begin{align*}
        D = 
        \begin{pmatrix}
            d & 1\\
            0 & d
        \end{pmatrix}
    \end{align*}
    where $d>0$ and analytic matrix $B(\theta)=(b_{jl}(\theta))_{jl}\colon\T\to GL(2,\R)$ with $b_{jl}\in\mathbf{H}_\varrho$ and zero average. For every $\delta\in(0,\varrho)$ there exists an analytic matrix $S(\theta)=(s_{jl}(\theta))_{jl}$ with entries in ${H}_{\varrho-\delta}$ that solves \eqref{eq_differenceeq}. Moreover, there exists a positive constant $\kappa=\kappa(D,\gamma,\tau)$ such that
    \begin{align*}
        \norm{S}_{\varrho-\delta} \leq \kappa\delta^{-(5\tau+1)}\norm{B}_{\varrho}.
    \end{align*}
    Indeed, if we consider Fourier coefficients we obtain the following equations
    \begin{align*}
        \begin{cases}
            de^{ik\omega}\hat{s}_{00}[k] = d\hat{s}_{00}[k] + \hat{s}_{10}[k] + \hat{b}_{00}[k]\\
            e^{ik\omega}(\hat{s}_{00}[k] + d\hat{s}_{01}[k]) = d\hat{s}_{01}[k] +\hat{s}_{11}[k] + \hat{b}_{01}[k]\\
            de^{ik\omega}\hat{s}_{10}[k] = d\hat{s}_{10}[k] + \hat{b}_{10}[k]\\
            e^{ik\omega}(\hat{s}_{10}[k] + d\hat{s}_{11}[k]) = d\hat{s}_{11}[k] + \hat{b}_{11}[k]
        \end{cases}
    \end{align*}
    for $k\in\Z$. Then
    \begin{align*}
        \begin{cases}
            \hat{s}_{10}[k] = \frac{1}{d(e^{ik\omega}-1)}\hat{b}_{10}[k]\\
            \hat{s}_{00}[k] = \frac{1}{d(e^{ik\omega}-1)}(\hat{s}_{10}[k]+\hat{b}_{00}[k])\\
            \hat{s}_{11}[k] = \frac{1}{d(e^{ik\omega}-1)}(\hat{b}_{11}[k]-e^{ik\omega}\hat{s}_{10}[k])\\
            \hat{s}_{01}[k] = \frac{1}{d(e^{ik\omega}-1)}(\hat{s}_{11}[k]+\hat{b}_{01}[k]-e^{ik\omega}\hat{s}_{00}[k])
        \end{cases}
    \end{align*}
    Since $d_l,d_j\in\R$, from Lemma \ref{Lemma_Diophantine_estimate} we have the estimate
    \begin{align*}
        \abs*{\hat{s}_{jl}[k]} \leq \max\left\{\left(\frac{\pi}{\gamma d}\right)^5,\frac{\pi}{\gamma d}\right\}\abs{k}^{5\tau}\sum_{\iota,\upsilon}\abs*{\hat{b}_{\iota\upsilon}[k]}.
    \end{align*}
    Consider the series $s_{jl}(z)=\sum_{k} \hat{s}_{jl}[k]\exp(ikz)$ where $z\in \mathbf{K}_{\varrho-\delta}$. Hence, similarly to the proof of Lemma \ref{Lemma_difference_eq}, for any $\delta\in(0,\varrho)$ there exists a positive $c_0(\gamma,\tau)$ and a positive $c_1(5\tau)$ such that
    \begin{align*}
        \norm{s_{jl}}_{\varrho-\delta} &\leq \sum_{k\in\Z\smallsetminus\{0\}} \abs{\hat{s}_{jl}[k]}e^{\abs{k}(\varrho-\delta)} \leq \max\left\{\left(\frac{\pi}{\gamma d}\right)^5,\frac{\pi}{\gamma d}\right\} c_0(\gamma,\tau) \sum_{k\in\Z\smallsetminus\{0\}} \abs{k}^{5\tau}\left(\sum_{\iota,\upsilon}\abs*{\hat{b}_{\iota\upsilon}[k]}\right)e^{\abs{k}(\varrho-\delta)}\\
        &\leq \max\left\{\left(\frac{\pi}{\gamma d}\right)^5,\frac{\pi}{\gamma d}\right\}\norm{\hat{B}[k]}_*c_0(\gamma,\tau)\sum_{k\in\Z\smallsetminus\{0\}} \abs{k}^{5\tau}e^{-\abs{k}\delta}\\
        &\leq \max\left\{\left(\frac{\pi}{\gamma d}\right)^5,\frac{\pi}{\gamma d}\right\} c_0(\gamma,\tau)c_1(5\tau)\delta^{-(5\tau+1)}c_3\norm{B}_{\varrho},
    \end{align*}
    where $\| \cdot \|_*$ is the sub-1 norm in $\mathbb{R}^4$, $\hat{B}[k]=(\hat{q}_{jl}[k])_{jl}$ where $\hat{q}_{jl}[k]$ is the $k$-th Fourier coefficient of $b_{jl}$ and $c_3$ is some constant such that $\norm{\hat{B}[k]}_*\leq c_3 \norm{B}_{\varrho}$.
    Hence, by Lemma \ref{Lemma_existenceRealAnalytic} the series $s_{jl}(\theta)$ defines an analytic function in ${H}_{\varrho-\delta}$. Therefore, $S(\theta)=(s_{jl}(\theta))_{jl}$ is an analytic matrix with entries in ${H}_{\varrho-\delta}$ that solves \eqref{eq_differenceeq}. Moreover, if we 
    take $$\kappa=\max\left\{\left(\frac{\pi}{\gamma d}\right)^5,\frac{\pi}{\gamma d}\right\} c_0(\gamma,\tau)c_1(5\tau)c_3,$$ then
    \begin{align*}
        \norm{S}_{\varrho-\delta} \leq \kappa\delta^{-(5\tau+1)}\norm{B}_{\varrho}.
    \end{align*}
\end{remark}
Therefore, if we impose that $\omega$ is Diophantine, then \eqref{eq_coeff_S} has analytic solutions $s_{kj}(\theta)$ with zero average. For the solution $S$, the equation \eqref{chaofc_second} can be written in the form
\begin{align}\label{eq_origsys}
    \bar{\mathbf{y}}=(D + b_1^2Q_1(\theta))\mathbf{y},
\end{align}
with $Q_1(\theta)=(Id+b_1S_0(\theta+\omega))^{-1}Q_0(\theta)S_0(\theta))$ and $S_0(\theta)=S(\theta)$. 
\begin{remark}\label{remark_kappa}
    In order to inductively apply Lemma \ref{Lemma_difference_eq}, we need to be able to diagonalise the constant matrix that we obtain at each step. One way is to be sure that the eigenvalues of the constant matrix remain real and distinct.
\end{remark}
To proceed, we state several results from \cite{JorbaSimo1992} that will be used to derive some estimates for the sequence of near identity change of coordinates. 
\begin{lemma}\label{Lemma_sequence_1}
    Let $\{K_n\}_n\subset\R$ be a sequence of positive real numbers such that $K_{n+1}\leq C(n+1)^{\beta} K_n^2$. Then
    \begin{align*}
        K_{n}\leq C^{-1}\left(\left(\frac{5}{3}\right)^\beta C K_0\right)^{2^{n}}.
    \end{align*}
\end{lemma}
\begin{lemma}\label{Lemma_sequence_2}
    Let $\{K_n\}_n\subset\R$ be a sequence of positive real numbers such that $K_{n+1}= \left(\frac{(n+1)^{C}}{2}\right)^{2^{-n}}$. If $C\geq3$ the maximum is at $n=1$ and
    \begin{align*}
        K_{n+1}\leq 2^{\frac{C-1}{2}}.
    \end{align*}
\end{lemma}
Let $M$ be a diagonal matrix with non-zero different eigenvalues and $N$ be a matrix. In order to use Lemma \ref{Lemma_difference_eq}, we need to diagonalize some matrix of the form $M+N$. Following Remark \ref{remark_kappa} we will require that the eigenvalues of $M$ are real and different. It is known that if $\norm{N}_\infty$ is small enough then the eigenvalues of $M+N$ will be real and different. For a two dimensional matrix $M$ the eigenvalues are real if $\Delta(M)=\tr(M)^2-4\det(M)>0$. If $\norm{N}_\infty$ is small enough then $\Delta(M+N)=\tr(M+N)^2-4\det(M+N)>0$ by continuity of $\tr(M)$ and $\det(M)$. We state Lemma \ref{Lemma_cont_JS} including part of the proof in \cite{JorbaSimo1992} in order to give context that will be useful later.
\begin{lemma}\label{Lemma_cont_JS}
    Let $M$ be a diagonal matrix with different eigenvalues $m_j$ and $\alpha:=\min_{j\neq k}\abs{m_j-m_k}$. Let $N$ be a matrix such that $3\norm{N}_\infty<\alpha$. Let $\nu_j$ be the eigenvalues of $M+N$, $B$ a suitable matrix such that $B^{-1}(M+N)B=D$ with condition number 
    $C(B)=\norm{B^{-1}}_{\infty}\norm{B}_{\infty}$ and where $D$ is a diagonal matrix. Then
    \begin{enumerate}
        \item\label{st_1} $\min_{j\neq k}\abs{\nu_j-\nu_k}\geq \alpha - 2 \norm{N}_\infty$.
        \item $C(B)\leq \frac{\alpha-\norm{N}_\infty}{\alpha-3\norm{N}_\infty}$. In particular, if $\norm{N}<\frac{\alpha}{5}$ then $C(B)<2$.
    \end{enumerate}
\end{lemma}
\begin{proof}\cite[Lemma 7]{JorbaSimo1992}.
    Let $N=(n_{ij})_{ij}$ and $B=(b_{ij})_{ij}$ with $i,j\in\{1,\dots,d\}$. From Gerschgorin Lemma we have that $\abs{\mu_j-\nu_j}<\norm{N}_\infty$ and hence \ref{st_1}. If we chose $B$ with $b_{jj}=1$ for $j=1,\dots,d$. To determine $b_{ij}$, with $i\neq j$, we have to solve a $(d-1)$-dimensional system where the diagonal entries of the matrix are $\mu_i-\nu_j+n_{ii}$, for $i\neq j$, and the outer diagonal entries are $n_{il}$, for $i\neq l$. The independent term has entries $-n_{ij}$, for $i\neq j$. Let $b_{lj}$ such that $\abs{b_{lj}}=\max_{i\neq j}b_{ij}$. From
    \begin{align*}
        n_{l1}b_{1j}+\dots+n_{l(j-1)}b_{(j-1)j}+\dots+n_{l(j+1)}b_{(j+1)j}+\dots+n_{ld}b_{dj}+(\mu_l-\nu_j)b_{lj}=-n_{nj},
    \end{align*}
    one has that
    \begin{align*}
        \abs{b_{lj}}\leq \frac{\norm{N}_\infty}{\alpha-2\norm{N}_\infty}.
    \end{align*}
    If $B=Id+B'$ then
    \begin{align}\label{est_p}
        \norm{B'}_\infty\leq \frac{(d-1)\norm{N}_\infty}{\alpha-2\norm{N}_\infty}<1.
    \end{align}
\end{proof}

Now, we proceed to show the existence of a sequence of real analytic changes of coordinates of the form $\{(Id+b_1^{2^k}S_k(\cdot))P_k\}_{k=0}^\infty$ where for all $k\geq0$ we have that $S_k\colon\T\to GL(2,\R)$ is real analytic, $P_k\in GL(2,\R)$. Moreover, we can prove that the sequence has the following property: if we apply sequentially the change of coordinates, from $k=0$ to $k=n$, to the system \eqref{system_linear} we obtain a linear system that, as we increase $n$, is closer to some constant coefficient linear system. 
\begin{theorem}\label{Theorem_sequence_chaofvar}
Let $\varphi=(\varphi_x,\varphi_y)\colon\T\to\R^2$ be a curve such that there exists a positive real number $\varrho_0$ with $h\circ\varphi_x\in\mathbf{H}_{\varrho_0}$ and let $\omega$ be $(\gamma,\tau)$-Diophantine. Define $S_0(\theta)=S(\theta),$ $ Q_0(\theta)=\tilde{Q}(\theta),$ $D_0=D,$ where \(S\) is the solution of \eqref{eq_coeff_S}, $\tilde{Q}$ is defined in \eqref{eq_def_q_0}, $D$ are given in \eqref{eq_diag_0}, and $P_0=Id$.
If $|b_0|$ and $\abs{b_1}$ are small enough then for all $\varrho^*\in(0,\varrho_0)$ there exist two sequences of real analytic matrices $\{S_{n}(\theta)\}_{n=0}^\infty$ and $\{Q_{n}(\theta)\}_{n=0}^\infty$ whose elements are in $\mathbf{H}_{\varrho_0-\varrho^*}$, a sequence of invertible 
diagonal matrices $\{D_n\}_{n=0}^\infty$ (with different eigenvalues) and a sequence of matrices of change of coordinates $\{P_n\}_{n=0}^\infty$ such that:
\begin{enumerate}
    \item The sequence of invertible diagonal matrices $D_n$ satisfies
    \begin{align*}
        \sup_{n\geq0}\norm{D_n^{-1}}_\infty<+\infty.
    \end{align*}
    \item \label{theorem_seq_item_2} For all $n\geq0$ we have:
    \begin{enumerate}
        \item $P_{n+1}$ is a near identity change of coordinates that diagonalises the matrix $D_{n} + b_1^{2^{n+1}}\bar{Q}_{n+1}$.
        \item\label{item_b} $D_{n+1}=P_{n+1}^{-1}(D_{n} + b_1^{2^{n+1}}\bar{Q}_{n+1})P_{n+1}$.
        \item $S_n$ is the real analytic matrix solution of the equation
        \begin{align}\label{eq_S_n}
            S_{n}(\theta+\omega)D_{n}=D_{n}S_{n}(\theta)+Q_{n}^*(\theta),
        \end{align}
        where $Q^*_{n}(\theta)=P_{n}^{-1}(Q_{n}(\theta)-\bar{Q}_{n})P_{n}$.
        \item $Q_{n+1}(\theta)=(Id+b_1^{2^{n}}S_{n}(\theta+\omega))^{-1}Q^*_{n}(\theta)S_{n}(\theta))$.
        \item The change of coordinates $\mathbf{y}_0=\left(\prod_{k=0}^n(Id+b_1^{2^{k}}S_{k}(\theta))P_k\right)\mathbf{y}_{n+1}$ transforms the system        (\ref{choc_noangle}) into
        \begin{align*}
            \bar{\mathbf{y}}_{n+1}=(D_n + b_1^{2^{n+1}}Q_{n+1}(\theta))\mathbf{y}_{n+1}.
        \end{align*}
    \end{enumerate}
\end{enumerate}
\end{theorem}
\begin{proof} 
    We define the sequence of real numbers $\{\varrho_n\}_{n\in\N}$ by $\varrho_n=\varrho_{n-1}-\delta_n$ with $\delta_n = \frac{6\varrho^*}{\pi^2 n^2}$. We will denote by $\norm{\cdot}_n=\norm{\cdot}_{\varrho_n}$. Note that $\varrho_n\xrightarrow[]{n\to\infty}(\varrho_0-\varrho^*)$.
    From Lemma \ref{lemma_q}, we know that if $|b_0|$ and $b_1$ are small then $\norm{Q_0}_0$ is small.
    We will prove by induction that there exists the sequence $\{S_n(\theta)\}_n$ and that the change of coordinates $\mathbf{y}_{n}=(Id+b_1^{2^{n}}S_{n}(\theta))P_n\mathbf{y}_{n+1}$ transforms the 
    \begin{align}
        \bar{\mathbf{y}}_{n}=(D_{n-1} + b_1^{2^{n}}Q_{n}(\theta))\mathbf{y}_{n}.
    \end{align}
    into
    \begin{align}\label{eq_system_n}
        \bar{\mathbf{y}}_{n+1}=(D_n + b_1^{2^{n+1}}Q_{n+1}(\theta))\mathbf{y}_{n+1}.
    \end{align}
    This will prove item \ref{theorem_seq_item_2}. At the start the system has the form
    \begin{align*}
        \bar{\mathbf{y}}_{0}=(D_0 + b_1Q_{0}(\theta))\mathbf{y}_{0},
    \end{align*}
    From Lemma \ref{Lemma_difference_eq}, the change $\mathbf{y}_{0}=(Id+b_1S_{0}(\theta))P_0\mathbf{y}_{1}=(Id+b_1S_{0}(\theta))\mathbf{y}_{1}$ puts \eqref{choc_noangle} in the form
    \begin{align*}
        \bar{\mathbf{y}}_{1} = (D_0 + b_1^2Q_{1}(\theta))\mathbf{y}_{0}.
    \end{align*}
    Let $d^*_n=d_n^*(b_1):=\max_{0\leq l\leq n}\norm{D_{l}^{-1}}_\infty$. Note that, for small enough $\abs{b_1}$ we have that
    \begin{align}\label{estimation_d_0}
        d^*_0 = \frac{1}{\abs{\lambda_-}} = \frac{1}{\abs{\frac{\mu}{\lambda}b_1+O(b_1^2)}} = \frac{1}{\abs{b_1}}\frac{1}{\abs{\frac{\mu}{\lambda}+O(b_1)}}.
    \end{align}
    For an invertible matrix $P$, we denote by $C(P)=\norm{P}_{\infty}\norm{P^{-1}}_{\infty}$ the condition number of $P$.  We will assume the following complete induction hypothesis: For all $0\leq k< n$ there exists $S_{k}(\theta)$ and the change of coordinates $\mathbf{y}_{k}=(Id+b_1^{2^{k}}S_{k}(\theta))P_k\mathbf{y}_{k+1}$ such that 
    \begin{align}
        &S_{k}(\theta+\omega)D_{k}=D_{k}S_{k}(\theta)+Q_{k}^*(\theta)\tag{H1},\label{eq_H_2}\\
        &\left(b_1^{2^{k}}\norm{S_{k}}_{k}\right)\leq \frac{1}{2}\tag{H2},\label{eq_H_3}\\
        &d^*_k\leq 2d^*_0\tag{H3},\label{eq_H_4}\\
        &C(P_{k})\leq 2\tag{H4}.\label{eq_H_5}
    \end{align}
    and the coordinates $y_0 = \left(\prod_{l=0}^{k+1}(Id+b_1^{2^{l}}S_{l}(\theta))P_l\right)y_{k+1}$ puts the system \eqref{choc_noangle} into the form
    \begin{align*}
        &\bar{\mathbf{y}}_{k+1}=(D_{k} + b_1^{2^{k+1}}Q_{k+1}(\theta))\mathbf{y}_{k+1},\tag{H5}\label{eq_H_6}
    \end{align*}
    where
    \begin{align*}
        &Q_{k+1}(\theta)=(Id+b_1^{2^{k}}S_{k}(\theta+\omega))^{-1}Q^*_{k}(\theta)S_{k}(\theta).
    \end{align*}
    We want to show \eqref{eq_H_3} and \eqref{eq_H_5} for $k=0$. We know that $C(P_0)=C(Id)=1<2$, and Corollary \ref{lemma_q} shows that for $b_0$ and $b_1$ sufficiently small \eqref{eq_H_3} is satisfied.
    
    Now, we proceed by computing some estimates for the norms of $Q_n$. First, note that
    \begin{align*}
        \norm{Q^*_{n-1}}_{n-1}\leq 2C(P_{n-1})\norm{Q_{n-1}}_{n-1}.
    \end{align*}
    From \eqref{eq_H_6} we have that
    \begin{align*}
        \norm{Q_{n}}_{n} &\leq \norm*{(Id+b_1^{2^{n-1}}S_{n-1})^{-1}}_{n-1}\norm{Q_{n-1}^*}_{n-1}\norm{S_{n-1}}_{n-1}\\
        &\leq 2C(P_{n-1})\norm*{(Id+b_1^{2^{n-1}}S_{n-1})^{-1}}_{n-1}\norm{Q_{n-1}}_{n-1}\norm{S_{n-1}}_{n-1}.
    \end{align*}
    Then from \eqref{eq_H_2}, \eqref{eq_H_4} and Lemma \ref{Lemma_difference_eq} we have that there exists $c_0=c_0(\tau,\gamma,\varrho^*)$ such that
    \begin{align*}
        \norm{S_{n-1}}_{n} &\leq d^*_{n-1}n^{2(\tau+1)}c_0\norm{Q_{n-1}^*}_{n-1}\\
        &\leq 2d^*_{n-1}n^{2(\tau+1)}c_0C(P_{n-1})\norm{Q_{n-1}}_{n-1}\\
        &\leq 4d^*_0n^{2(\tau+1)}c_0C(P_{n-1})\norm{Q_{n-1}}_{n-1}.
    \end{align*}
    From \eqref{eq_H_3} we have that
    \begin{align*}
        \norm*{(Id+b_1^{2^{n-1}}S_{n-1})^{-1}}_{n} \leq \frac{1}{1-b_1^{2^{n-1}}\norm{S_{n-1}}_{n}}\leq 2.
    \end{align*}
    From \eqref{eq_H_5}, combining all the inequalities we obtain that
    \begin{align*}
        \norm{Q_n}_{n} &\leq 4C(P_{n-1})\norm{Q_{n-1}}_{n-1}\norm{S_{n-1}}_{n}\leq 32d^*_0n^{2(\tau+1)}c_0\norm{Q_{n-1}}_{n-1}^2.
    \end{align*}
    Hence, for $n>0$, by Lemma \ref{Lemma_sequence_1} we have that
    \begin{align}\label{recurrence_q}
        b_1^{2^n}\norm{Q_n}_{n} &\leq \frac{1}{32d^*_0c_0}\left(\left(\frac{5}{3}\right)^{2(\tau+1)}32d^*_0c_0b_1\norm{Q_{0}}_0\right)^{2^{n}}.
    \end{align}
    Consider $\mathbf{K}=\mathbf{K}(b_1)$ defined by
    \begin{align}\label{definition_K}
        \mathbf{K}=32\left(\frac{5}{3}\right)^{2(\tau+1)}d^*_0c_0\norm{Q_{0}}_0.
    \end{align}
    The equation \eqref{recurrence_q} can be expressed as
    \begin{align}
        b_1^{2^n}\norm{Q_n}_{n} &\leq \frac{1}{32d^*_0c_0}\left(b_1\mathbf{K}\right)^{2^{n}}.\label{eq_estimates_2}
    \end{align}
    In the definition of $\mathbf{K}$ in \eqref{definition_K}, the only element that depends on $b_1$ is $d_0^*$. If we perform an asymptotic expansion of $d_0^*$, with respect to $b_1$, we have that
    \begin{align}
        \abs{b_1\mathbf{K}} &= 32\left(\frac{5}{3}\right)^{2(\tau+1)}b_1d^*_0c_0\norm{Q_{0}}_0\notag\\
        &= \frac{32\left(\frac{5}{3}\right)^{2(\tau+1)}b_1c_0}{\frac{\mu b_1}{\lambda} + O(b_1^2)}\norm{Q_{0}}_0\notag\\
        &= \frac{32\left(\frac{5}{3}\right)^{2(\tau+1)}c_0}{\frac{\mu}{\lambda} + O(b_1)}\norm{Q_{0}}_0.\label{term_ord}
    \end{align}
    Since $Q_{0}=O(b_0)$ and $\frac{\mu}{\lambda}\geq\frac{1}{\lambda(b_0)}>0$ is bounded away from zero, $\abs{b_1\mathbf{K}}=O(b_0)$.
    Therefore, if $b_1$ and $b_0$ are sufficiently small then $\abs{b_1\mathbf{K}}<1$. Hence, we have that 
    \begin{align*}
        \sum_{k>0}^n b_1^{2^{k}}\norm{Q_k}_{k} \leq \frac{1}{32d^*_0c_0} \sum_{k>0}^n(b_1\mathbf{K})^{2^{k}} \leq \frac{1}{32d^*_0c_0} \sum_{k>0}^\infty(b_1\mathbf{K})^{2^{k}} < \infty.
    \end{align*}
    We need to add some conditions to force that the eigenvalues are uniformly bounded away from zero and different. Note that the eigenvalues of the matrix $D_0$ satisfy $\lambda_+>0>\lambda_-$. Define $\alpha=\lambda_+-\lambda_->0$. By Lemma \ref{Lemma_cont_JS} and Gerschgorin Lemma, if
    \begin{align}
        \lambda_- + 2\sum_{k>0} b_1^{2^{k}}\norm{Q_k}_{k} =& \frac{\lambda-\sqrt{\lambda^2+4b_1\mu}}{2}+2\sum_{k>0} b_1^{2^{k}}\norm{Q_k}_{k}<0,\label{eq_first_eigen_cond}\\
        \lambda_+ - 2\sum_{k>0} b_1^{2^{k}}\norm{Q_k}_{k} =& \frac{\lambda+\sqrt{\lambda^2+4b_1\mu}}{2}-2\sum_{k>0} b_1^{2^{k}}\norm{Q_k}_{k}>0,\label{eq_second_eigen_cond}\\
        \frac{\alpha}{5}=\frac{\lambda_+-\lambda_-}{5} &= \frac{\sqrt{\lambda^2+4b_1\mu}}{5} > 2\sum_{k>0} b_1^{2^{k}}\norm{Q_k}_{k},\label{eq_different_eigenvalues}
    \end{align}
    then $D_n$ is invertible with different eigenvalues and \eqref{eq_H_5} is fulfilled for $k=n$. By Lemma \ref{Lemma_cont_JS}, the inequality \eqref{eq_different_eigenvalues} implies that
    \begin{align}\label{ineq_dist_eigen}
        \alpha_n:=\abs*{\lambda_+^{(n)}-\lambda_-^{(n)}}\geq \alpha - \frac{\alpha}{5} = \frac{4}{5}\alpha,
    \end{align}
    for $n>0$, where $\lambda_{\pm}^{(n)}$ are the eigenvalues of $D_n$. 
    We have to show that $d^*_{n}\leq 2d^*_{0}$. It is equivalent to show that
    \begin{align}\label{ineq_min}
        \min_{0\leq l\leq n} \{\abs{\lambda_{+}^{(l)}},\abs{\lambda_{-}^{(l)}}\}\geq\frac{1}{2} \min\{\abs{\lambda_{+}},\abs{\lambda_{-}}\}.
    \end{align}
    The inequalities \eqref{eq_first_eigen_cond}, \eqref{eq_second_eigen_cond} and \eqref{ineq_min} hold if
    \begin{align*}
        \lambda_+^{(n)}\geq\lambda_+-2\sum_{k>0} b_1^{2^{k}}\norm{Q_k}_{k} \geq \frac{\lambda_+}{2}>0,\\
        \lambda_+^{(n)}\leq\lambda_-+2\sum_{k>0} b_1^{2^{k}}\norm{Q_k}_{k} \leq \frac{\lambda_-}{2}<0.
    \end{align*}
    Hence, to show \eqref{eq_H_4} is enough that
    \begin{align}
        \frac{\lambda_+}{2}-2\sum_{k>0} b_1^{2^{k}}\norm{Q_k}_{k}=&\frac{1}{4}\left(\lambda+\sqrt{\lambda^2+4b_1\mu}\right)-2\sum_{k>0} b_1^{2^{k}}\norm{Q_k}_{k}\geq0,\label{eq_ord1}\\
        \frac{\lambda_-}{2}+2\sum_{k>0} b_1^{2^{k}}\norm{Q_k}_{k} = &\frac{1}{4}\left(\lambda-\sqrt{\lambda^2+4b_1\mu}\right)+2\sum_{k>0} b_1^{2^{k}}\norm{Q_k}_{k}\leq0.\label{eq_ord2}
    \end{align}
    In order to show the inequalities \eqref{eq_ord1}, \eqref{eq_ord2} and \eqref{eq_different_eigenvalues}, we perform the following Taylor expansions for small $\abs{b_1}$: 
    \begin{align*}
        &\frac{\lambda-\lambda\sqrt{1+4\frac{b_1\mu}{\lambda^2}}}{4} = \frac{\lambda-\lambda(1+2\frac{b_1\mu}{\lambda^2}+O(b_1^2))}{4} = -\frac{\mu }{2\lambda}b_1 + O(b_1^2),\\
        &\frac{\lambda+\lambda\sqrt{1+4\frac{b_1\mu}{\lambda^2}}}{4} = \frac{\lambda+\lambda(1+2\frac{b_1\mu}{\lambda^2}+O(b_1^2))}{4} = \frac{1}{2}\lambda + \frac{\mu}{2\lambda}b_1 + O(b_1^2),\\
        &\frac{\lambda\sqrt{1+4\frac{b_1\mu}{\lambda^2}}}{5} = \frac{\lambda(1+2\frac{b_1\mu}{\lambda^2}+O(b_1^2))}{5} = \frac{\lambda}{5} + \frac{2\mu}{5\lambda}b_1 + O(b_1^2).
    \end{align*}
    If $\abs{b_1}$ is small enough, the series can be estimated as
    \begin{align*}
        \frac{1}{32d^*_0c_0} \sum_{k>0}^\infty(b_1\mathbf{K})^{2^{k}} &\leq \frac{(b_1\mathbf{K})^2}{32d^*_0c_0}\sum_{k>0}^\infty(b_1\mathbf{K})^{2^{k-1}} \leq \frac{(b_1\mathbf{K})^2}{32d^*_0c_0}\sum_{k>0}^\infty(b_1\mathbf{K})^{k}= \frac{(b_1\mathbf{K})^2}{32d^*_0c_0}\frac{1}{1-b_1\mathbf{K}}\\
        &= b_1\frac{(b_1\mathbf{K})^2}{32c_0\left(\frac{\mu}{\lambda}+O(b_1^2)\right)}\frac{1}{1-b_1\mathbf{K}}.
    \end{align*}
    It is clear that \eqref{eq_second_eigen_cond}, \eqref{eq_different_eigenvalues} and \eqref{eq_ord2} are satisfied for $b_1$ small enough. In order to get \eqref{eq_ord1}, we can see that
    \begin{align*}
        \frac{\lambda_-}{2}+2\sum_{k>0} b_1^{2^{k}}\norm{Q_k}_{k}=&\frac{1}{4}\left(\lambda-\sqrt{\lambda^2+4b_1\mu}\right)+2\sum_{k>0} b_1^{2^{k}}\norm{Q_k}_{k} = b_1\left(-\frac{\mu}{2\lambda}+O(1)\right),
    \end{align*}
    where $O(1)$ means terms of order $1$ in $b_0$ and $b_1$.
    
    It remains to prove that $S_n$ exists. First, since $D_{n-1} + b_1^{2^{n}}\bar{Q}_{n}$ has different eigenvalues, there exists the change of variables $P_{n}$ independent of $\theta$ and close to the identity that transforms $D_{n-1} + b_1^{2^{n}}\bar{Q}_{n}$ into a diagonal matrix. Recall that $Q^*_{n}(\theta)=P_{n}^{-1}(Q_{n}(\theta)-\bar{Q}_{n})P_{n}$ and $D_{n}=P_{n}^{-1}(D_{n-1} + b_1^{2^n}\bar{Q}_n)P_{n}$. Note that the change of coordinates $\mathbf{y}_n^*=P_{n} \mathbf{y}_n$ transforms \eqref{eq_H_6}, with $k=n-1$, into the system
    \begin{align}\label{eq_system_diagonalized}
        \bar{\mathbf{y}}^*_n=(D_{n} + b_1^{2^n}Q_n^*(\theta))\mathbf{y}_n^*.
    \end{align}
    Since $Q^*_n(\theta)$ has zero average and $D_{n}$ is a diagonal matrix with different non-zero eigenvalues, we use Lemma \ref{Lemma_difference_eq} to ensure the existence of $S_{n}(\theta)$ such that
    \begin{align}\label{eq_defSn}
        S_{n}(\theta+\omega)D_{n}=D_{n}S_{n}(\theta)+Q^*_{n}(\theta).
    \end{align}
    If we perform the change of variables $\mathbf{y}_{n}^* = (Id+b_1^{2^n}S_{n}(\theta)) \mathbf{y}_{n+1}$ then we obtain the system
    \begin{align*}
        \bar{\mathbf{y}}_{n+1} &= (Id+b_1^{2^n}S_n(\theta+\omega))^{-1}(D_{n} + b_1^{2^n}Q^*_n(\theta))(Id+b_1^{2^n}S_n(\theta))\mathbf{y}_{n+1}.
    \end{align*}
    Note that \eqref{eq_defSn} imply 
    \begin{align*}
        &(Id+b_1^{2^n}S_n(\theta+\omega))D_{n}-(D_{n} + b_1^{2^n} Q^*_n(\theta))(Id+b_1^{2^n}S_n(\theta)) \\
        &= b_1^{2^n}S_n(\theta+\omega)D_{n} - b_1^{2^n} Q^*_n(\theta) - b_1^{2^n}D_{n}S_n(\theta)) - b_1^{2^{n+1}} Q^*_n(\theta)S_n(\theta))\\
        &=b_1^{2^n}[S_n(\theta+\omega)D_{n} - Q^*_n(\theta) - D_{n}S_n(\theta))] - b_1^{2^{n+1}} Q^*_n(\theta)S_n(\theta))\\
        &= - b_1^{2^{n+1}} Q^*_n(\theta)S_n(\theta).
    \end{align*}
    If we rearrange the terms appropriately and multiply from the left by $(Id+b_1^{2^n}S_n(\theta+\omega))^{-1}$ we see that
    \begin{align*}
        &(Id+b_1^{2^n}S_n(\theta+\omega))^{-1}(D_{n} + b_1^{2^n} Q^*_n(\theta))(Id+b_1^{2^n}S_n(\theta))\\
        &= D_{n} + b_1^{2^{n+1}} (Id+b_1^{2^n}S_n(\theta+\omega))^{-1}Q^*_n(\theta)S_n(\theta)).
    \end{align*}
    Hence, the system \eqref{eq_system_diagonalized} is transformed into
    \begin{align*}
        \bar{\mathbf{y}}_{n+1} &= \left[D_{n} + b_1^{2^{n+1}} (Id+b_1^{2^n}S_n(\theta+\omega))^{-1}Q^*_n(\theta)S_n(\theta))\right]\mathbf{y}_{n+1} \\
        &= \left[D_{n} + b_1^{2^{n+1}} Q_{n+1}(\theta)\right]\mathbf{y}_{n+1}.
    \end{align*}
    Therefore, \eqref{eq_H_6} is fulfilled for $k=n$.
    Moreover, the matrix $S_n$ satisfies
    \begin{align}
        \left(b_1^{2^{n}}\norm{S_{n}}_{n+1}\right) &\leq 2d^*_0(n+1)^{2(\tau+1)}c_0C(P_{n-1})b_1^{2^{n}}\norm{Q_{n}}_{n}\leq \frac{(n+1)^{2(\tau+1)}}{4}(b_1\mathbf{K})^{2^{n}}.\label{equ_estimates}
    \end{align}
    Hence, we have that \eqref{eq_H_3} is true for $S_n$ provided that
    \begin{align*}
        \frac{(n+1)^{2(\tau+1)}}{4}(b_1\mathbf{K})^{2^{n}}\leq \frac{1}{2}.
    \end{align*}
    It is sufficient that
    \begin{align*}
        b_1 \mathbf{K}< \left(\max_{n>0}\left\{\left(\frac{(n+1)^{2(\tau+1)}}{2}\right)^{2^{-n}}\right\}\right)^{-1}.
    \end{align*}
    By Lemma \ref{Lemma_sequence_2} with $C=2(\tau+1)$, it is enough to take $b_1 \mathbf{K}<2^{-\frac{2\tau+1}{2}}$.
\end{proof}
\begin{remark}\label{remark_seqeunce_P_n}
    If we look at the inequality \eqref{ineq_dist_eigen}, we can use Lemma \ref{Lemma_cont_JS} to show that the invertible matrices $P_n$ are taken of the form $P_n=Id +\tilde{P}_n$ with $\norm{\tilde{P}_n}_n\leq \frac{2b_1^{2^n}\norm{\bar{Q}_n}_n}{\alpha_n-2b_1^{2^n}\norm{\bar{Q}_n}}\leq \frac{2b_1^{2^n}\norm{\bar{Q}_n}_n}{\frac{4}{5}\alpha-2b_1^{2^n}\norm{\bar{Q}_n}}$.
\end{remark}
\begin{remark}
    Note that $\mathbf{S}_n(\theta)=b_1^{2^n}S_n(\theta)$ is an analytic function for $\abs{b_0}$ and $\abs{b_1}$ small enough. Indeed, since $b_1^{2^{n}}d_0^*$ is uniformly bounded, the Fourier coefficients of $\mathbf{S}_n$ are well defined and have a limit when $b_1\to0$.
    By Lemma \ref{Lemma_existenceRealAnalytic}, the Fourier series of $\mathbf{S}_n$ converges compactly when $b_1\to0$ and
    \begin{align*}
        \norm{\mathbf{S}_n}_{n+1}&\leq\frac{(n+1)^{2(\tau+1)}}{4}(b_1\mathbf{K})^{2^{n}} = \frac{(n+1)^{2(\tau+1)}}{4}\left(\frac{32\left(\frac{5}{3}\right)^{2(\tau+1)}c_0}{\frac{\mu}{\lambda} + O(b_1)}\norm{Q_{0}}_0\right)^{2^{n}}\\
        &\xrightarrow[]{b_1\to0}\frac{(n+1)^{2(\tau+1)}}{4}\left(32\frac{\lambda}{\mu}\left(\frac{5}{3}\right)^{2(\tau+1)}c_0\norm{Q_{0}}_0\right)^{2^{n}}.
    \end{align*}
\end{remark}

The next result establishes that the sequence of real analytic changes of coordinates converges to a real analytic change of coordinates.
\begin{theorem}\label{theorem_convergenceCheofv}
    Assume the hypothesis of Theorem \ref{Theorem_sequence_chaofvar}. For all $\varrho^*\in(0,\varrho_0)$, the composition of all the elements of the sequence of real analytic changes of variables $\{\mathbf{y}_n\}_{n>0}$, where $\mathbf{y}_{n}=(Id+b_1^{2^n}S_n(\theta))P_n\mathbf{y}_{n+1}$, converges to a real analytic change of coordinates with matrix $\mathcal{B}(\theta,b_0,b_1)$ whose elements are in $\mathbf{H}_{\varrho_0-\varrho^*}$.
\end{theorem}
\begin{proof}
    We use the same notation as in the proof of Theorem \ref{Theorem_sequence_chaofvar}. From Remark \ref{remark_seqeunce_P_n} we have the following estimate for $\norm{P_{n}}_{n}$,
    \begin{align*}
        \norm{P_{n}}_{n} &\leq 1 + \frac{2b_1^{2^n}\norm{\bar{Q}_n}_n}{\frac{4}{5}\alpha-2b_1^{2^n}\norm{\bar{Q}_n}}.
    \end{align*}
    Let $B_n(\theta)=(Id+b_1^{2^n}S_n(\theta))P_n$.
    To prove the convergence, we bound $B_n(\theta)$ following the same estimates \eqref{eq_estimates_2} and \eqref{equ_estimates} of the proof of Theorem \ref{Theorem_sequence_chaofvar},
    \begin{align*}
        \norm{B_n(\theta)}_{n+1} &\leq \norm{P_{n}}_{n+1}\norm{Id+b_1^{2^n}S_n(\theta)}_{n+1}\\
        &\leq \left(1 + \frac{2b_1^{2^n}\norm{\bar{Q}_n}_n}{\frac{4}{5}\alpha-2b_1^{2^n}\norm{\bar{Q}_n}}\right)\left(1 + \frac{(n+1)^{(\tau+1)}}{4}(b_1\mathbf{K})^{2^{n}}\right)\\
        &\leq \left(1 + \frac{\frac{1}{4d^*_0c_0}(b_1\mathbf{K})^{2^{n}}}{\frac{4}{5}\alpha - \frac{1}{4d^*_0c_0}(b_1\mathbf{K})^{2^{n}}}\right)\left(1 + \frac{(n+1)^{(\tau+1)}}{4}(b_1\mathbf{K})^{2^{n}}\right).
    \end{align*}
    Note that $\mathbf{K}=\mathbf{K}(b_1,b_0,\gamma,\tau,\varrho^*)$.
    From this inequality we can derive that
    \begin{align*}
        \sum_{n=0}^\infty\log \norm{B_n(\theta)}_{n+1} &\leq \sum_{n=0}^\infty\left[\log\left(1 + \frac{\frac{1}{4d^*_0 c_0}(b_1\mathbf{K})^{2^{n}}}{\frac{4}{5}\alpha - \frac{1}{4d^*_0c_0}(b_1\mathbf{K})^{2^{n}}}\right) + \log\left(1 + \frac{(n+1)^{(\tau+1)}}{4}(b_1\mathbf{K})^{2^{n}}\right)\right]\\
        &\leq \sum_{n=0}^\infty\left[\frac{\frac{1}{4d^*_0c_0}(b_1\mathbf{K})^{2^{n}}}{\frac{4}{5}\alpha - \frac{1}{4d^*_0 c_0}(b_1\mathbf{K})^{2^{n}}} + \frac{(n+1)^{(\tau+1)}}{4}(b_1\mathbf{K})^{2^{n}}\right]
    \end{align*}
    It is clear that
    \begin{align*}
        &\frac{\frac{1}{4d^*_0c_0}(b_1\mathbf{K})^{2^{n}}}{\frac{4}{5}\alpha - \frac{1}{4d^*_0c_0}(b_1\mathbf{K})^{2^{n}}}\xrightarrow[]{n\to\infty}0,\\
        &\frac{(n+1)^{(\tau+1)}}{4}(b_1\mathbf{K})^{2^{n}}\xrightarrow[]{n\to\infty}0.
    \end{align*}
    The ratio test \cite[Theorem 3.34]{Rudin1976Principles} shows that
    \begin{align*}
        &\sum_{n\geq0}\frac{\frac{1}{4d^*_0c_0}(b_1\mathbf{K})^{2^{n}}}{\frac{4}{5}\alpha - \frac{1}{4d^*_0c_0}(b_1\mathbf{K})^{2^{n}}}<\infty,\\
        &\sum_{n>0}\frac{(n+1)^{(\tau+1)}}{4}(b_1\mathbf{K})^{2^{n}}<\infty.
    \end{align*}
    A small modification of \cite[Theorem 4]{Trench1999Inv} shows that, if $\abs{b_0}$ and $\abs{b_1}$ are small enough then the product $\prod_{k=0}^n B_k(\theta)$ is convergent to an invertible real analytic change of coordinates $\mathcal{B}(\theta,b_0,b_1)$. Moreover, we can compute the estimate
    \begin{align}\label{estimate_norm_B}
        \norm{\mathcal{B}}_{\varrho_0-\varrho^*}\leq \exp\sum_{n=0}^\infty\left[\frac{\frac{1}{4d^*_0c_0}(b_1\mathbf{K})^{2^{n}}}{\frac{4}{5}\alpha - \frac{1}{4d^*_0c_0}(b_1\mathbf{K})^{2^{n}}} + \frac{(n+1)^{(\tau+1)}}{4}(b_1\mathbf{K})^{2^{n}}\right].
    \end{align}
    Additionally, if we use the inequality $\log\left(\frac{1}{1-t}\right)\leq \frac{t}{1-t}$ for $0<t<1$, for $b_1$ and $b_0$ sufficiently small we obtain that
    \begin{align}\label{estimate_norm_B_inv}
        \norm{\mathcal{B}^{-1}}_{\varrho_0-\varrho^*} &\leq \prod_{n=0}^\infty \left[\frac{1}{1-\norm{\tilde{P}_n}_n} \frac{1}{1-b_1^{2^n}\norm{S_n}_{n+1}}\right]\notag\\
        &\leq \exp\sum_{n=0}^\infty\left[\frac{\frac{\frac{1}{4d^*_0c_0}(b_1\mathbf{K})^{2^{n}}}{\frac{4}{5}\alpha - \frac{1}{4d^*_0c_0}(b_1\mathbf{K})^{2^{n}}}}{1 - \frac{\frac{1}{4d^*_0c_0}(b_1\mathbf{K})^{2^{n}}}{\frac{4}{5}\alpha - \frac{1}{4d^*_0c_0}(b_1\mathbf{K})^{2^{n}}}} + \frac{\frac{(n+1)^{(\tau+1)}}{4}(b_1\mathbf{K})^{2^{n}}}{1-\frac{(n+1)^{(\tau+1)}}{4}(b_1\mathbf{K})^{2^{n}}}\right].
    \end{align}
\end{proof}

To end with this section, we prove the analyticity of the matrix $\mathcal{B}$ with respect to $b_0$ and $b_1$ in a complex neighbourhood of the origin.
\begin{corollary}\label{corollary_analytic_param}
    Under the hypothesis of Theorem \ref{Theorem_sequence_chaofvar}, the matrix $\mathcal{B}(\theta,b_0,b_1)$ is analytic with respect to $b_0$ and $b_1$ in a neighbourhood $U\subset\C^2$ of $(0,0)\in\C^2$.
\end{corollary}
\begin{proof}
    Recall $B_n(\theta)=(Id+b_1^{2^n}S_n(\theta))P_n$.
    Let $\varepsilon>0$ small enough and $(b_0,b_1)\in K_{U_\varepsilon}\subset U_\varepsilon$ with $0<\norm{(b_0,b_1)}<\varepsilon$ and $K_{U_\varepsilon}$ compact. From \eqref{term_ord}, we have that
    \begin{align*}
        \abs{b_1\mathbf{K}} &= \frac{32\left(\frac{5}{3}\right)^{2(\tau+1)}c_0}{\frac{\mu}{\lambda} + O(b_1)}\norm{Q_{0}}_0 = O(b_0).
    \end{align*}
    Hence, there is a $0<\tilde{\varepsilon}<1$ such that for all $(b_0,b_1)\in K_{U_{\tilde{\varepsilon}}}\subset U_{\tilde{\varepsilon}}$ we have that
    \begin{align*}
        &\abs{b_1\mathbf{K}} < \tilde{\varepsilon} < 1,\\
        &\sum_{n\geq0}\frac{\frac{1}{4d^*_0c_0}(\tilde{\varepsilon})^{2^{n}}}{\frac{4}{5}\alpha - \frac{1}{4d^*_0c_0}(\tilde{\varepsilon})^{2^{n}}}<\infty,\\
        &\sum_{n>0}\frac{(n+1)^{(\tau+1)}}{4}(\tilde{\varepsilon})^{2^{n}}<\infty.
    \end{align*}
    Therefore, $B_n$ converges compactly to $\mathcal{B}$ in $U_{\tilde{\varepsilon}}$.
\end{proof}

\section{KAM Theorem}\label{section_KAM_continuation}
In this section we prove a continuation theorem for a $\pi$-antisymmetric invariant curve of the system \eqref{ds_system} in a small neighbourhood of $(b_0,b_1)=(0,0)$. If we assume that $h$ is antisymmetric then the curve $\varphi_0(\theta)=(x(\theta),y(\theta))=(0,0)$ is an invariant curve of system \eqref{ds_system} for $(b_0,b_1)=(0,0)$. In Section \ref{section_reducibility_analytic} we have shown that, for a neighbourhood of $(b_0,b_1)=(0,0)$, any real analytic invariant curve $\varphi$, of the system \eqref{ds_system}, has a change of coordinates $\mathbf{x}=\mathcal{B}(\theta,b_0,b_1)\mathbf{z}$ that reduce the linearized dynamics around $\varphi$ into a constant coefficient linear system (Theorems \ref{Theorem_sequence_chaofvar} and \ref{theorem_convergenceCheofv}). Recall that the invariance of the curve $\varphi$ is equivalent to $\mathcal{F}(\varphi)=\varphi$, see Section \ref{section_invcurv}. Moreover, a curve $\varphi$ is fixed by $\mathcal{F}$ if and only if it is a zero of the operator $\mathcal{J}=\mathcal{F}T_\omega-T_\omega$, where $T_\omega(\varphi)(\theta)=\varphi(\theta+\omega)$. 

In order to find an invariant equation for small $\abs{b_0}$ and $\abs{b_1}$, we introduce a Newton scheme in the space of band-limited complex analytic functions $\mathbf{H}_\varrho^2$, for some $\varrho>0$. The Newton scheme is the following
\begin{align}\label{eq_Newton_Scheme}
    J(\varphi)(z)v(z) - v(z+\omega) = - \mathcal{J}(\varphi)(z),
\end{align}
for a fixed $\varphi\in\mathbf{H}_\varrho^2$.
Therefore, given a $\pi$-antisymmetric $\varphi\in\mathbf{H}_\varrho^2$, we have to prove the existence of an $\pi$-antisymmetric $v$ which is solution of equation \eqref{eq_Newton_Scheme}. First, we prove that if $h$ is antisymmetric and $g$ is $\pi$-antisymmetric then the operator $\mathcal{J}$ preserves the $\pi$-antisymmetry.
\begin{proposition}\label{Proposition_antysimmetry}
    Let $\varrho$ be a positive real number. Assume the following hypothesis:
    \begin{enumerate}
        \item $h\in \mathbf{H}_\varrho$ and $h(-z)=-h(z)$ for all $z\in \mathbf{K}_\varrho$.
        \item $\varphi\in \mathbf{H}_\varrho^2$ is $2\pi$-periodic and $\varphi(z+\pi)=-\varphi(z)$ for all $z\in \mathbf{K}_\varrho^2$.
        \item $g\in \mathbf{H}_\varrho$ is $2\pi$-periodic and $g(z+\pi)=-g(z)$ for all $z\in \mathbf{K}_\varrho$.
    \end{enumerate}
    Then we have $\mathcal{J}(\varphi)(z+\pi)=-\mathcal{J}(\varphi)(z)$.
\end{proposition}
\begin{proof}
    $\mathcal{J}(\varphi)(z+\pi)=\mathcal{F}(\varphi)(z+\pi)-T_\omega(\varphi)(z+\pi)=-[\mathcal{F}(\varphi)(z)-T_\omega(\varphi)(z)]=-\mathcal{J}(\varphi)(z)$.
\end{proof}

The following Proposition proves that we can solve the reduced constant coefficient system.
\begin{proposition}\label{Proposition_pi_anti_sol}
    Let $\varrho$ be a positive real number and $\omega$ satisfy a $(\gamma,\tau)$-Diophantine condition.
    Assume the following hypothesis:
    \begin{enumerate}
        \item $h\in \mathbf{H}_\varrho$ and $h(-z)=-h(z)$ for all $z\in \mathbf{K}_\varrho$.
        \item $g\in \mathbf{H}_\varrho$ is $2\pi$-periodic and $g(z+\pi)=-g(z)$ for all $z\in \mathbf{K}_\varrho$.
        \item $\varphi\in \mathbf{H}_\varrho^2$ is $2\pi$-periodic and $\varphi(z+\pi)=-\varphi(z)$ for all $z\in \mathbf{K}_\varrho^2$.
        \item $D$ is a two dimensional diagonal matrix with two real different eigenvalues.
        \item $q\in\mathbf{H}_\varrho^2$ is $2\pi$-periodic and $g(z+\pi)=-g(z)$ for all $z\in \mathbf{K}_\varrho^2$.    
    \end{enumerate}
    Then, for every $0<\delta<\varrho$, there exists a $\pi$-antisymmetric analytic function $w\in\mathbf{H}_{\varrho-\delta}^2$ that solves the equation
    \begin{align*}
        D w(z) - w(z+\omega) = q(z).
    \end{align*}
    Moreover, there exists some constant $C_\omega>0$ such that
    \begin{align*}
        \norm{w}_{\varrho-\delta}\leq C_\omega\delta^{-(\tau+1)}\norm{q}_{\varrho}.
    \end{align*}
\end{proposition}
\begin{proof}
    If we consider the Fourier coefficients of each component $w_j$, we have that
    \begin{align*}
        \hat{w}_j[k] = \frac{\hat{q}_j[k]}{(d_{jj}-e^{ik\omega})}.
    \end{align*}
    Hence, $w_j(z)=\sum_{k}\hat{w}_j[k] e^{ikz}$ defines an analytic function. If we use Lemma \ref{Lemma_Diophantine_estimate}, Lemma \ref{lemma_cf_estimate}, Lemma \ref{Lemma_existenceRealAnalytic} and Lemma \ref{Lemma_SummableSeries}, we can compute that
    \begin{align*}
        \norm{w_j}_{\varrho-\delta} \leq \frac{\pi}{\gamma}\norm{q}_{\varrho}\sum_{k\in \Z\smallsetminus\{0\}} \abs{k}^{\tau}\exp(-\abs{k}\delta) \leq \frac{\pi}{\gamma}\norm{q}_{\varrho} c_0\delta^{-(\tau+1)}.
    \end{align*}
    We take $C_\omega=\frac{\pi}{\gamma}c_0$.
\end{proof}
Now we can prove that equation \eqref{eq_Newton_Scheme} has a solution.
\begin{proposition}\label{proposition_norm_bound}
    Let $\varrho$ be a positive real number and $\omega$ satisfy a $(\gamma,\tau)$-Diophantine condition.
    Assume the following hypothesis:
    \begin{enumerate}
        \item $h\in \mathbf{H}_\varrho$ and $h(-z)=-h(z)$ for all $z\in \mathbf{K}_\varrho$.
        \item $g\in \mathbf{H}_\varrho$ is $2\pi$-periodic and $g(z+\pi)=-g(z)$ for all $z\in \mathbf{K}_\varrho$.
        \item $\varphi\in \mathbf{H}_\varrho^2$ is $2\pi$-periodic and $\varphi(z+\pi)=-\varphi(z)$ for all $z\in \mathbf{K}_\varrho^2$.  
    \end{enumerate}
    Then, for every $\delta\in(0,\varrho)$ there exists a $\pi$-antisymmetric solution $v\in\mathbf{H}_{\varrho-\delta}^2$ of equation \eqref{eq_Newton_Scheme}. Moreover, there exists some constant $C_\omega>0$ such that
    \begin{align}\label{eq_estimate_v_newt}
        \norm{v}_{\varrho-\delta}\leq C_\omega\delta^{-(\tau+1)}\norm{\mathcal{B}}_{\varrho-\delta/2}\norm{\mathcal{B}^{-1}}_{\varrho-\delta/2}\norm{\mathcal{J}(\varphi)}_{\varrho}.
    \end{align} 
\end{proposition}
\begin{proof}
    Define $q(z)=-\mathcal{B}(\varphi(2(z+\omega))^{-1}\mathcal{J}(\varphi)(z)$ where $\mathcal{B}$ is the real analytic change of coordinates, with entries in $\mathbf{H}_{\varrho-\delta/2}$, that reduce $J(\varphi(2z))$ to a non-singular constant diagonal matrix $D$ with different real eigenvalues, see Theorems \ref{Theorem_sequence_chaofvar} and \ref{theorem_convergenceCheofv}. Then $q\in\mathbf{H}_{\varrho-\delta/2}^2$, is $2\pi$-periodic and we have that
    \begin{align*}
        q(z+\pi) &= -\mathcal{B}(\varphi(2(z+\pi+\omega))^{-1}\mathcal{J}(\varphi)(z+\pi)\\
        &= \mathcal{B}(\varphi(2(z+\omega)+2\pi)^{-1}\mathcal{J}(\varphi)(z)\\
        &= -q(z),
    \end{align*}
    for all $z\in \mathbf{K}_{\varrho-\delta/2}^2$.
    By Proposition \ref{Proposition_pi_anti_sol} there exists a $\pi$-antisymmetric analytic function $w$ that solves the equation
    \begin{align}\label{eq_linearized}
        D w(z) - w(z+\omega) = q(z),
    \end{align}
    If we consider $v(z)=\mathcal{B}(\varphi(2z))w(z)$ then
    \begin{align*}
        J(\varphi)v(z) - T_\omega v(z) &= J(\varphi(z))\mathcal{B}(\varphi(2z))w(z) - \mathcal{B}(\varphi(2(z+\omega)))w(z+\omega)\\
        &= \mathcal{B}(\varphi(2(z+\omega)))(Dw(z) - w(z+\omega))\\
        &= - \mathcal{B}(\varphi(2(z+\omega)))\mathcal{B}(\varphi(2(z+\omega))^{-1}\mathcal{J}(\varphi)(z+\omega)\\
        &= -\mathcal{J}(\varphi)(z).
    \end{align*}
    Note that $v$ is $\pi$-antisymmetric.
    We can use the estimate on $\norm{w}_{\varrho-\delta}$ by Proposition \eqref{Proposition_pi_anti_sol} to obtain the estimate of \eqref{eq_estimate_v_newt} on $\norm{v}_{\varrho-\delta}$.
\end{proof}
We define a sequence $\varphi_{n+1}=\varphi_{n}+v_n$ of $\pi$-antisymmetric analytic functions for all $n\geq0$ where
\begin{align}\label{eq_Newton_Scheme_iter}
    J(\varphi_n(z))v_n(z) - v_n(z+\omega) = - \mathcal{J}(\varphi_n)(z).
\end{align}
By the Newton scheme if this sequence converges to some $\varphi_*$ then $\mathcal{J}(\varphi_*(z))=0$.
It remains to prove that this sequence converges. First we need the following two technical Lemmas.
\begin{lemma}\label{lemma_Taylor}
    Let $U\subset\C^2$ be an open set and $f_0\colon U\to\C^2$ analytic. If $\psi_0,\psi_1\in\mathbf{H}_\varrho^2$ such that $\psi_0(\mathbf{K}_\varrho^2)\subset U$ and $\psi_1(\mathbf{K}_\varrho^2)\subset U$, then
    \begin{align*}
        \norm{f_0\circ\psi_1-f_0\circ\psi_0-(Df_0\circ\psi_0)\cdot(\psi_1-\psi_0)}_\varrho\leq\frac{1}{2}\norm{D^2f_0}_\varrho\norm{\psi_1-\psi_0}_\varrho^2,
    \end{align*}
\end{lemma}
\begin{proof}
    From the Taylor formula \cite[(8.14.3)]{Found1969Dieu} we get that
    \begin{align*}
        f_0(\psi_1(z)) &= f_0(\psi_0(z))+Df_0[\psi_0(z)](\psi_1(z)-\psi_0(z))\\
        &+\left(\int_0^1 (1-t)D^2f_0[\psi_0(z) + t(\psi_1(z)-\psi_0(z))]dt\right)(\psi_1(z)-\psi_0(z),\psi_1(z)-\psi_0(z)).
    \end{align*}
    Hence, we obtain that
    \begin{align*}
        \norm{f_0\circ\psi_1-f_0\circ\psi_0-(Df_0\circ\psi_0)\cdot(\psi_1-\psi_0)}_\varrho\leq\norm{D^2f_0}_\varrho\norm{\psi_1-\psi_0}_\varrho^2 \int_0^1 (1-t)dt.
    \end{align*}
\end{proof}
\begin{lemma}\label{lemma_maximum_func}
    Let $\mathbf{f}\colon(-1,\infty)\to(0,\infty)$ be given by
    \begin{align*}
        \mathbf{f}(x) = a(x+1)^{b}c^{d p^x},
    \end{align*}
    for $a\geq 0$, $b>1$, $0<c,d<1$ and $p>1$. Then $\lim_{x\to+\infty}\mathbf{f}(x)=0$ and $\mathbf{f}$ has a unique maximum $x_{\text{max}}\in (-1,\infty)$ such that $\lim_{c\to0^+}x_{\text{max}}=-1$.
\end{lemma}
\begin{proof}
    Since $f(x)>0$, we have that $D\mathbf{f}(x)=0$ is equivalent to $\frac{D\mathbf{f}(x)}{\mathbf{f}(x)}=0$. Since the exponential grows faster than any polynomial, we have that $\lim_{x\to+\infty}\mathbf{f}(x)=0$.
    If we use logarithmic differentiation we obtain that
    \begin{align*}
        \frac{D\mathbf{f}(x)}{\mathbf{f}(x)} = \frac{b}{x+1} + d\log(c)\log(p) p^x.
    \end{align*}
    The equation for the maximum is the following
    \begin{align*}
        \frac{b}{x+1} + d\log(c)\log(p) p^x = 0.
    \end{align*}
    If we multiply both sides by $(x+1)p$ we get that
    \begin{align*}
        bp + d\log(c)\log(p) (x+1)p^{(x+1)} = 0.
    \end{align*}
    Hence, we can obtain the following fixed point equation
    \begin{align}\label{eq_final_fixed}
         x = -\frac{bp}{d\log(c)\log(p)}e^{-(x+1)\log(p)}-1.
    \end{align}
    Note that $-\frac{bp}{d\log(c)}$ is a positive real number. Let $\mathbf{g}(x)=-\frac{bp}{d\log(c)\log(p)}e^{-(x+1)\log(p)}-1$. If we assume that $0<c<c_0<1$ such that $\frac{bp}{d\abs{\log(c_0)}}<K<1$, then we can estimate absolute value of the derivative
    \begin{align*}
         \abs{D\mathbf{g}(x)} = \abs*{\frac{bp}{d\log(c)}e^{-(x+1)\log(p)}}\leq\abs*{\frac{bp}{d\log(c_0)}}<K<1.
    \end{align*}
    Hence, there exists a unique fixed point $x_{\text{max}}$ for $\mathbf{g}$ which is continuous with respect the parameters. Note that from \eqref{eq_final_fixed} we have that $x_{\text{max}}\to-1$ when $c\to0^+$.    
\end{proof}
At this moment, we can prove the main theorem of the paper. We can show that the $\pi$-antisymmetric real analytic invariant curves persist, independently of their Lyapunov exponents.
\begin{theorem}\label{theorem_continuation}
    Let $R$, $I$ be positive real numbers, $0<d<\min\{R,I\}$, $U_0=\{z\in\C\mid\abs{\Re(z)}<R, \abs{\Im(z)}<I\}$ and $U=U_0\times U_0$. Let $\omega$ satisfy a $(\gamma,\tau)$-Diophantine condition. Let $h\colon\overline{U}_0\to\C$ be an analytic function such that $Dh\left(\overline{U}_0\right)\subset\C\smallsetminus(-\infty,0]$ and $h(-z)=-h(z)$ for all $z\in\overline{U}_0$. Assume there exists a $\varrho_0>0$ such that the $2\pi$-periodic and $\pi$-antisymmetric function $g\in\mathbf{H}_{\varrho_0}$ and there exists $\varphi_0\in\mathbf{H}_{\varrho_0}^2$ a $\pi$-antisymmetric curve such that
    \begin{enumerate}
        \item $\varphi_0(\mathbf{K}_{\varrho_0}^2)\subseteq\{z\in\C^2\mid\norm{\Re(z)}_\infty<R-d, \norm{\Im(z)}_\infty<I-d\}$,
        \item $\norm{\mathcal{J}(\varphi_0)}_{\varrho_0}$ is small enough.
    \end{enumerate}
     Then, there exists $\varrho_*\in(0,\varrho_0)$ and an analytically reducible and $\pi$-antisymmetric curve $\varphi_\infty\in\mathbf{H}_{\varrho_*}$ such that $\mathcal{J}(\varphi)=0$. Moreover, if $\varphi_0$ is analytic with respect to the parameters $(b_0,b_1)$ then $\varphi_\infty$ is analytic with respect the parameters $(b_0,b_1)$ on some neighbourhood of $(0,0)\in\C^2$.
\end{theorem}
\begin{proof}
    The curve $\varphi_0$ is in $\mathbf{H}_{\varrho_0}^2$. Hence, from Theorem \ref{theorem_convergenceCheofv} there exists a matrix $\mathcal{B}_0$ with elements in $\mathbf{H}_{\tilde{\varrho}_0}$ where $\tilde{\varrho}_0=\varrho_0-\frac{\varrho_0}{2\pi^2}$ that reduces analytically $J(\varphi_0)$ to
    a constant matrix.
    Let $\delta_n = \frac{2\tilde{\varrho}_0}{2\pi^2n^2}$ for $n>0$ and $\varepsilon_n=\varepsilon_0^{(\frac{3}{2})^n}$ for $n\geq0$ and for some $\varepsilon_0>0$.     
    Note that $\sum_{n>0}\delta_n = \frac{\tilde{\varrho}_0}{6}$. 
    Let $\varrho_{1}=\tilde{\varrho}_0-\delta_{0}$ and $\varrho_{n+1}=\varrho_n-\delta_{n}$ for all $n>0$. At each step we will obtain  by the iteration scheme \eqref{eq_Newton_Scheme_iter} a curve $\varphi_n$ in $\mathbf{H}_{\varrho_n}$ and a matrix $\mathcal{B}_n$ (that reduces analytically $\varphi_n$) whose elements are in $\mathbf{H}_{\varrho_n}$.
    We define
    \begin{align*}
        \varrho_*=\lim_{n\to\infty}\varrho_{n}=\tilde{\varrho}_0-\sum_{k=0}^{\infty}\delta_{k}= \frac{5}{6}\tilde{\varrho}_0>0.
    \end{align*}
    For simplicity, we will denote $\mathbf{K}_{\varrho_n}$, $\mathbf{H}_{\varrho_n}$, $\mathbf{K}_{\varrho_n}^2$, $\mathbf{H}_{\varrho_n}^2$ and $\norm{\cdot}_{\varrho_n}$ by $\mathbf{K}_{n}$, $\mathbf{H}_{n}$, $\mathbf{K}_{n}^2$, $\mathbf{H}_{n}^2$ and $\norm{\cdot}_{n}$. With the exception that we will use $\norm{\mathcal{B}_n}_n=\norm{\mathcal{B}_n}_{\varrho_n-\varrho_n/2}$ and similarly with $\norm{\mathcal{B}_n^{-1}}_n$. This is a technical condition we need to use but does not afect to the argument since $\lim_{n\to\infty}(\varrho_{n}-\varrho_{n}/2)=\varrho_*/2$.
    We will prove by induction that there exists $\mathbf{M}>0$ such that for all $n\geq0$ we have that
    \begin{align*}
        &\varphi_n(\mathbf{K}_{n}^2)\subseteq U, \tag{H1}\label{induction_H_1}\\
        &\norm{\varphi_{n+1}-\varphi_{n}}_{n+1}\leq \varepsilon_{n+1}, \tag{H2}\label{induction_H_2}\\
        &\norm{\mathcal{B}_n}_n\leq \mathbf{M}\text{ and }\norm{\mathcal{B}_n^{-1}}_n\leq \mathbf{M}.\tag{H3}\label{induction_H_3}
    \end{align*}
    By hypothesis we have that \eqref{induction_H_1} is fulfilled for $n=0$. If $\mathbf{M}=\max\{\norm{\mathcal{B}_0}_0,\norm{\mathcal{B}^{-1}_0}_0\}$ then \eqref{induction_H_3} is fulfilled for $n=0$. From Theorem \ref{proposition_norm_bound} we have that
    \begin{align*}
        \norm{\varphi_{1}-\varphi_{0}}_{1} &= \norm{v_{0}}_{1}\leq C_\omega\delta_1^{-(\tau+1)}\norm{\mathcal{B}_0}_0\norm{\mathcal{B}_0^{-1}}_0\norm{\mathcal{J}(\varphi_0)}_{0}\\
        &= C_\omega \left(\frac{2\tilde{\varrho}_0}{2\pi^2}\right)^{-(\tau+1)}\norm{\mathcal{B}_0}_0\norm{\mathcal{B}_0^{-1}}_0\norm{\mathcal{J}(\varphi_0)}_{0}.
    \end{align*}
    Let $\varepsilon_0^2=\norm{\mathcal{J}(\varphi_0)}_{0}$. Hence, we have to impose
    \begin{align*}
        C_\omega\left(\frac{2\tilde{\varrho}_0}{2\pi^2}\right)^{-(\tau+1)}\norm{\mathcal{B}_0}_0\norm{\mathcal{B}_0^{-1}}_0\varepsilon_{0}^2\leq \varepsilon_1 = \varepsilon_0^{\frac{3}{2}}.
    \end{align*}
    If $\varepsilon_0$ is sufficiently small then \eqref{induction_H_2} is fulfilled for $n=0$.
    Let $n>0$ and assume the induction hypothesis for all $0\leq m\leq n-1$. From \eqref{eq_Newton_Scheme_iter}, for all $n\geq0$ we have that
    \begin{align*}
        \varphi_{n+1}(z+\omega) &= \varphi_{n}(z+\omega) + v_{n}(z+\omega) = \varphi_{n}(z+\omega) + J(\varphi_{n}(z))v_{n}(z) + \mathcal{J}(\varphi_{n})(z).
    \end{align*}
    Then,
    \begin{align*}
        \varphi_{n+1}(z+\omega) &= J(\varphi_{n}(z))v_{n}(z) + \mathcal{F}T_\omega(\varphi_{n})(z).
    \end{align*}
    Hence,
    \begin{align*}
        \mathcal{J}(\varphi_{n+1})(z) &= \mathcal{F}T_\omega(\varphi_{n+1})(z) - T_\omega\varphi_{n+1}(z) = \mathcal{F}T_\omega(\varphi_{n+1})(z) - \mathcal{F}T_\omega(\varphi_{n})(z) - J(\varphi_{n}(z))v_{n}(z).
    \end{align*}
    Recall that $v_{n}(z)=\varphi_{n+1}(z)-\varphi_{n}(z)$ and $D(\mathcal{F}T_\omega)(\varphi_n)(\theta)=J(\varphi_n(\theta))$. Then, by Lemma \ref{lemma_Taylor}, for all $\geq0$ we have that
    \begin{align*}
        \norm{\mathcal{J}(\varphi_{n+1})}_{n+1} &= \norm{\mathcal{F}T_\omega(\varphi_{n+1}) - \mathcal{F}T_\omega(\varphi_{n}) - J(\varphi_{n}(z))v_{n}(z)}_{n+1}\\
        &\leq\frac{1}{2} \norm{H}_0\norm{\varphi_{n}-\varphi_{n-1}}_{n}^2,
    \end{align*}
    where $H=D^2 \mathbf{F}_{1,2}$ and $\mathbf{F}_{1,2}$ is the expansion to the complex plane of the map $F_{1,2}$ in Section \ref{section_intro}.
    Therefore,
    \begin{align*}
        \norm{\varphi_{n+1}-\varphi_{n}}_{n+1} & = \norm{v_{n}}_{n+1} \leq C_\omega\delta_{n+1}^{-(\tau+1)}\norm{\mathcal{B}_n}_{n}\norm{\mathcal{B}_n^{-1}}_{n}\norm{\mathcal{J}(\varphi_n)}_{n}\\
        &\leq \frac{1}{2}C_\omega\delta_{n+1}^{-(\tau+1)}\norm{\mathcal{B}_n}_{n}\norm{\mathcal{B}_n^{-1}}_n\norm{H}_0\norm{\varphi_{n}-\varphi_{n-1}}_{n}^2.
    \end{align*}
    By \eqref{induction_H_2} and \eqref{induction_H_3} we have that
    \begin{align*}
        \norm{\varphi_{n+1}-\varphi_{n}}_{n+1} & = \norm{v_{n}}_{n+1} \leq \frac{1}{2}C_\omega\delta_{n+1}^{-(\tau+1)}\norm{\mathcal{B}_n}_n\norm{\mathcal{B}_n^{-1}}_n\norm{H}_0\norm{\varphi_{n}-\varphi_{n-1}}_{n}^2\\
        & \leq \frac{1}{2}C_\omega\delta_{n+1}^{-(\tau+1)}\norm{\mathcal{B}_n}_n\norm{\mathcal{B}_n^{-1}}_n\norm{H}_0\varepsilon_{n}^2\\
        &\leq C_\omega\delta_{n+1}^{-(\tau+1)}\mathbf{M}^2\norm{H}_0\varepsilon_{n}^2\\
        &\leq C_\omega\left(\frac{2\tilde{\varrho}_0}{2\pi^2}\right)^{-(\tau+1)}(n+1)^{2(\tau+1)}\mathbf{M}^2\norm{H}_0\varepsilon_{n}^2.
    \end{align*}
    To satisfy \eqref{induction_H_2}, we need that $\norm{\varphi_{n+1}-\varphi_{n}}_{n+1}\leq \varepsilon_{n+1}$. Then \eqref{induction_H_2} is granted if
    \begin{align}\label{condition_H_2}
        C_\omega\left(\frac{2\tilde{\varrho}_0}{2\pi^2}\right)^{-(\tau+1)}(n+1)^{2(\tau+1)}\mathbf{M}^2\norm{H}_0\varepsilon_0^{\frac{1}{2}(\frac{3}{2})^n}\leq1.
    \end{align}
    Consider the following function $\mathbf{f}\colon[0,\infty)\to(0,\infty)$ given by
    \begin{align*}
        \mathbf{f}(x) = C_\omega\left(\frac{2\tilde{\varrho}_0}{2\pi^2}\right)^{-(\tau+1)}\mathbf{M}^2\norm{H}_0(x+1)^{2(\tau+1)}\varepsilon_0^{\frac{1}{2}(\frac{3}{2})^x}.
    \end{align*}
    The Lemma \ref{lemma_maximum_func} applied to $\mathbf{f}$ give us that for $\varepsilon_0>0$ small enough equation \eqref{condition_H_2} is fulfilled.
    Now we address the fulfilment of the induction hypothesis \eqref{induction_H_1}. For the real part of $\varphi_{n+1}\in \mathbf{H}^2_{n+1}$ we have the following estimate
    \begin{align*}
        \norm{\Re(\varphi_{n+1}(z))}_\infty &\leq \sum_{j=1}^{n+1} \norm{\Re(\varphi_{j}(z))-\Re(\varphi_{j-1}(z))}_\infty + \norm{\Re(\varphi_{0}(z))}_\infty\\
        &\leq \sum_{j=1}^{n+1} \norm{\varphi_{j}-\varphi_{j-1}}_{\varrho_j} + R - d \leq \sum_{j=1}^{n+1} \varepsilon_{j-1} + R - d\\
        &\leq \sum_{j=1}^{\infty} \varepsilon_{j-1} + R - d \leq \sum_{j=0}^{\infty} \varepsilon_0^{(\frac{3}{2})^{j}} + R - d.
    \end{align*}
    We can obtain the same estimate for the imaginary part of $\varphi_{n+1}\in \mathbf{H}^2_{n+1}$.
    Then \eqref{induction_H_1} is granted if
    \begin{align*}
        \frac{\varepsilon_0}{1-\varepsilon_0} - d < 0.
    \end{align*}
    To satisfy \eqref{induction_H_3}, we need to estimate $\norm{\mathcal{B}_{n+1}}_{n+1}$. Let $\rho_n$ be the analytic solution of the equation
    \begin{align*}
        Dh(\varphi_{n,x}(\theta))\rho_n(\theta) = \lambda\rho_n(\theta+\omega),
    \end{align*}
    where $\varphi_{n,x}$ is the $x$ component of $\varphi_{n}$.
    Let $\lambda_+^{(n)},\lambda_-^{(n)}$ be the eigenvalues of the matrix
    \begin{align*}
        D_n =
        \begin{pmatrix}
            \lambda_n & 1\\
            b_1\mu_n &0
        \end{pmatrix}
    \end{align*}
    with
    \begin{align*}
        \lambda_n &= \exp\int_{\T}\log Dh(\varphi_n(\theta)) d\theta,\\
        \mu_n &= \int_{\T}\rho_n(\theta)\rho_n(\theta+2\omega)^{-1}d\theta.
    \end{align*}
    Define 
    \begin{align*}
        d^*_n &= \left[\min\{\lambda_+^{(n)},\lambda_-^{(n)}\}\right]^{-1},\\
        \mathbf{K}_n&=32\left(\frac{5}{3}\right)^{2(\tau+1)}d^*_nc_0\norm{Q_{n}^{(0)}}_n,\\ 
        \alpha_n &= \abs*{\lambda_+^{(n)}-\lambda_-^{(n)}},\\
        Q_{n}^{(0)}(z) &= 
        \begin{pmatrix}
            0 & 0\\
            \rho_n(\theta)\rho_n(\theta+2\omega)^{-1}-\mu_n &0
        \end{pmatrix}
    \end{align*}
    If we use Lemma \ref{lemma_eq_cont} there exists a positive $\tilde{c}=\tilde{c}(\gamma,\tau,\tilde{\varrho}_0)$ such that
    \begin{align*}
        \norm{Q_{n}^{(0)}-Q_0^{(0)}}_n &\leq 2\norm{\rho_n(\cdot)\rho_n(\cdot+2\omega)^{-1}-\rho_0(\cdot)\rho_0(\cdot+2\omega)^{-1}}_n\\
        &\leq 2\sum_{j=1}^n\norm{\rho_j(\cdot)\rho_j(\cdot+2\omega)^{-1}-\rho_{j-1}(\cdot)\rho_{j-1}(\cdot+2\omega)^{-1}}_j\\
        &\leq 2\tilde{c}\sum_{j=1}^n j^{2(\tau+1)}\norm{\varphi_j-\varphi_{j-1}}_j \leq 2\tilde{c}\sum_{j=1}^n j^{2(\tau+1)}\varepsilon_j\\
        &\leq 2\tilde{c}\sum_{j=1}^\infty j^{2(\tau+1)}\varepsilon_0^{(\frac{3}{2})^j} \leq 2\tilde{c}\varepsilon_0^{(\frac{3}{2})}\sum_{j=1}^\infty j^{2(\tau+1)}\varepsilon_0^{(\frac{3}{2})^{j-1}}.
    \end{align*}
    Similarly, changing $\tilde{c}$ if needed, we can obtain the following estimate
    \begin{align*}
        \norm{D_{n}-D_0}_n &\leq 2\tilde{c}\varepsilon_0^{(\frac{3}{2})}\sum_{j=1}^\infty j^{2(\tau+1)}\varepsilon_0^{(\frac{3}{2})^{j-1}}.
    \end{align*}
    We can use Gershgorin Lemma and Lemma \ref{Lemma_cont_JS} to $Q_n^{(0)} = Q_0^{(0)} + (Q_n^{(0)}-Q_0^{(0)})$ and $D_n = D_0 + (D_n-D_0)$, to show that if $\varepsilon_0$ is sufficiently small then $\frac{1}{2}\alpha_0\leq\alpha_n\leq2\alpha_0$, $\frac{1}{2}d^*_0\leq d^*_n\leq2d^*_0$ and $\frac{1}{2}\mathbf{K}_0\leq \mathbf{K}_n\leq 2\mathbf{K}_0$. From \eqref{estimate_norm_B} we have that
    \begin{align*}
        \norm{\mathcal{B}_{n}}_{n} &\leq \exp\sum_{j=0}^\infty\left[\frac{\frac{1}{4d^*_nc_0}(b_1\mathbf{K}_n)^{2^{j}}}{\frac{4}{5}\alpha_n - \frac{1}{4d^*_nc_0}(b_1\mathbf{K}_n)^{2^{j}}} + \frac{j^{(\tau+1)}}{4}(b_1\mathbf{K}_n)^{2^{j-1}}\right]\\
        &\leq \exp\sum_{j=0}^\infty\left[\frac{\frac{1}{2d^*_0c_0}(2b_1\mathbf{K}_0)^{2^{j}}}{\frac{4}{10}\alpha_0 - \frac{1}{2d^*_0c_0}(2b_1\mathbf{K}_0)^{2^{j}}} + \frac{j^{(\tau+1)}}{4}(2b_1\mathbf{K}_0)^{2^{j-1}}\right]=:\mathbf{M}_0.
    \end{align*}
    Similarly, if $b_1$ and $b_0$ are sufficiently small, from \eqref{estimate_norm_B_inv} we obtain that 
    \begin{align*}
        \norm{\mathcal{B}_{n}^{-1}}_{n} &\leq \exp\sum_{j=0}^\infty\left[\frac{\frac{\frac{1}{2d^*_0c_0}(2b_1\mathbf{K}_0)^{2^{j}}}{\frac{4}{10}\alpha_0 - \frac{1}{2d^*_0c_0}(2b_1\mathbf{K}_0)^{2^{j}}}}{1-\frac{\frac{1}{2d^*_0c_0}(2b_1\mathbf{K}_0)^{2^{j}}}{\frac{4}{10}\alpha_0 - \frac{1}{2d^*_0c_0}(2b_1\mathbf{K}_0)^{2^{j}}}} + \frac{\frac{j^{(\tau+1)}}{4}(2b_1\mathbf{K}_0)^{2^{j-1}}}{1-\frac{j^{(\tau+1)}}{4}(2b_1\mathbf{K}_0)^{2^{j-1}}}\right]=:\mathbf{M}_1.
    \end{align*}
    Therefore, if $\mathbf{M}=\max\{\mathbf{M}_0,\mathbf{M}_1\}$ then \eqref{induction_H_3} is true.
    In this case, for all $n\geq m\geq0$ we have that
    \begin{align*}
        \norm{\varphi_n-\varphi_m}_{n} \leq \sum_{k=m}^{n-1} \norm{\varphi_{k+1}-\varphi_{k}}_{k+1} \leq \sum_{k=m}^{n-1} \varepsilon_{k+1} \leq \sum_{k=m}^{\infty} \varepsilon_{k+1}\xrightarrow[]{m\to\infty}0.
    \end{align*}
    Therefore, since the series $\sum_{k=0}^{\infty}\varepsilon_{k+1}$ is convergent, the sequence $\{\varphi_n\}_n$ is Cauchy. Let $\varphi_\infty$ be the continuous curve that is the uniform limit of $\{\varphi_n\}_n$ on $\mathbf{K}_{\varrho_*}$. As $\varphi_n$ converges uniformly to $\varphi_\infty$ in every compact set of $\mathbf{K}_{\varrho_*}$, the curve $\varphi_\infty$ is analytic on the interior of $\mathbf{K}_{\varrho_*}$. Since the set of analytic $\pi$-antisymmetric curves is closed, the curve $\varphi_\infty\mathbf{H}_{\varrho_*}$ is $\pi$-antisymmetric. Since the convergence of $\{\varphi_n\}_{n\in\N}$ holds uniformly on a compact neighbourhood of $(b_0,b_1)=(0,0)\in\C^2$, this proves that $\varphi_\infty$ depends analytically on the parameters $(b_0,b_1)$ in a neighbourhood of the complex origin. If $\abs{b_0}$ and $\abs{b_1}$ are sufficiently small we can apply Theorem \ref{Theorem_sequence_chaofvar} and Theorem \ref{theorem_convergenceCheofv} to construct a change of coordinates that proves the analytic reducibility of $\varphi_\infty$.
\end{proof}
If $\abs{b_0}$ and $\abs{b_1}$ are sufficiently small, we are able to prove that the standard condition of a generic bifurcation of fixed points implies the existence of an analytic invariant curve with a zero normal Lyapunov exponent.
\begin{corollary}\label{corollary_zeroLyap}
    Let $I$ be an open interval and $h=h_a\colon\R\to\R$ be an analytic diffeomorphism such that $h_a(-x)=-h_a(x)$ for all $(x,a)\in\R\times I$ and $g\colon\T\to\R$ be a $\pi$-antisymmetric analytic function. If the system \eqref{ds_system}, at the parameters $(a,b_0,b_1)=(a_*,0,0)$, has a fixed point $x_*$ such that $Dh(x_*,a_*,0,0)=1$ and $\partial_a Dh(x_*,a_*,0,0)\neq0$, then there is a function $a(b_0,b_1)$ in a small neighbourhood of $(b_0,b_1)=(0,0)$ such that $a(0,0)=a_*$ and for the parameters $(a(b_0,b_1),b_0,b_1)$ the system \eqref{ds_system} has an analytic curve $\varphi$ with one zero Lyapunov exponent.
\end{corollary}
\begin{proof}
    By hypothesis at $(a,b_0,b_1)=(a_*,0,0)$ the system \eqref{ds_system} has a constant invariant curve $\varphi$ which is a fixed point $x_0\in\R$ of $h_{a_*}$ with $Dh_{a_*}(x_0)=1$. If $\abs{b_0}$ and $\abs{b_1}$ are small enough, the Lyapunov of an analytic invariant curve $\varphi(\theta,a,b_0,b_1)=(\varphi_x(\theta,a,b_0,b_1),\varphi_y(\theta,a,b_0,b_1))$ is given by the matrix
    \begin{align*}
        D_\infty(a,b_0,b_1) &=
        \begin{pmatrix}
            \lambda_+(a,b_0,b_1) & 0\\
            0 & \lambda_-(a,b_0,b_1)
        \end{pmatrix}
        ,
    \end{align*}
    where $\lambda_+$ and $\lambda_-$ depend analytically on the parameters $(a,b_0,b_1)$.
    We are interested in $\lambda_+$ which is the eigenvalue that is $1$ when $(a,b_0,b_1)=(a_*,0,0)$.
    Given $(a,b_0,b_1)$ with $\abs{b_0}$ and $\abs{b_1}$ small enough, from Theorem \ref{theorem_continuation} there exists an invariant curve $\varphi(\theta,a,b_0,b_1)$. If $\abs{b_0}$ and $\abs{b_1}$ are small enough, then 
    \begin{align*}
        \lambda_+(a,b_0,b_1) =\lambda(a,b_0,b_1) + \frac{\mu(a,b_0,b_1)}{\lambda(a,b_0,b_1)}b_1 + O(b_1^2),
    \end{align*}
    where
    \begin{align*}
        \lambda(a,b_0,b_1) &= \exp\int_{\T}\log Dh_a(\varphi_x(\theta,a,b_0,b_1))d\theta,\\
        \mu(a,b_0,b_1) &= \int_\T \rho(\theta,a,b_0,b_1)(\rho(\theta+2\omega,a,b_0,b_1))^{-1}d\theta,
    \end{align*}
    and $\rho$ is the unique real analytic solution with zero average of
    \begin{align*}
        Dh_a(\varphi_x(\theta,a,b_0,b_1))\rho(\theta,a,b_0,b_1) = \lambda(a,b_0,b_1)\rho(\theta+\omega,a,b_0,b_1).
    \end{align*}
    From Theorem \ref{theorem_convergenceCheofv} we have that $\lambda_+$ is analytic on the parameters $(a,b_0,b_1)$.
    Then, the partial derivative of $\lambda_+$ with respect to $a$ is
    \begin{align*}
        \partial_a\lambda_+(a,b_0,b_1) = \partial_a\lambda(a,b_0,b_1) + \partial_a\left[\frac{\mu(a,b_0,b_1)}{\lambda(a,b_0,b_1)}\right]b_1 + O(b_1^2).
    \end{align*}
    Since the pitchfork bifurcation is assumed to be generic $\partial_a\lambda(a_*,0,0)=\partial_a Dh(x_*,a_*,0,0)\neq0$. Moreover, $\lambda(a_*,0,0)=1$ and $\mu(a_*,0,0)=1$. Hence, we get that $\partial_a\lambda_+(a_*,0,0)=\partial_a\lambda(a_*,0,0)\neq0$. Therefore, by the Implicit Function Theorem there exists a smooth function $a=a(b_0,b_1)$ defined in a neighbourhood $N$ of $(b_0,b_1)=(0,0)$ such that $a(0,0)=a_*$ and $\lambda_+(a(b_0,b_1),b_0,b_1)=1$ for all $(b_0,b_1)\in N$.
\end{proof}

Under some suitable conditions we are able to find reducible analytic invariant curves with well defined stable and unstable manifolds.
\begin{theorem}\label{theorem_manifolds_hps}
    Let $I$ be an open interval and $h=h_a\colon\R\to\R$ be an analytic diffeomorphism such that $h_a(-x)=-h_a(x)$ for all $(x,a)\in\R\times I$ and $g\colon\T\to\R$ be a $\pi$-antisymmetric analytic function. If $\abs{b_0}$ and $\abs{b_1}$ are small enough and there exists a $\pi$-antisymmetric analytic $\varphi=(\varphi_x,\varphi_y)\colon\T\to\R^2$ such that 
    \begin{enumerate}
        \item $\norm{\mathcal{J}(\varphi)}_\infty$ is small enough,
        \item $\lambda=\exp\int\log Dh(\varphi_x(\theta)) d\theta > 1$,
    \end{enumerate}
    then there exists a $\pi$-antisymmetric analytic invariant curve $\varphi_*\colon\T\to\R^2$ of the system \eqref{ds_system} and there exists a $C^r$ (locally unique) stable manifold $W^s\colon\R\times\T\to\R^2\times\T$ and a (locally unique) $C^r$ unstable manifold $W^u\colon\R\times\T\to\R^2\times\T$ of the curve $\varphi_*$.
\end{theorem}
\begin{proof}
    If $\abs{b_0}$ and $\abs{b_1}$ are small enough, Theorem \ref{theorem_continuation} and Theorem \ref{Theorem_sequence_chaofvar} provide an analytic invariant curve $\varphi_*\colon\T\to\R^2$ of the system \eqref{ds_system} and an analytic change of coordinates $\mathcal{B}_{(a,b_0,b_1)}$ that conjugates $J(\varphi_*(\theta))$ to a diagonal constant matrix $B\in GL(2,\R)$. From the proof of Theorem \ref{Theorem_sequence_chaofvar}, the eigenvalues $\lambda_+$ and $\lambda_-$ of $B$ satisfy the following asymptotic expression
    \begin{align*}
        &\lambda_- = -\frac{\mu b_1}{\lambda} + o(b_1),\\
        &\lambda_+ = \lambda + \frac{\mu b_1}{\lambda} + o(b_1).
    \end{align*}
    If $\abs{b_0}$ and $\abs{b_1}$ are small enough, we have that $\abs{\lambda_+}>1>\abs{\lambda_-}$. Hence, $B$ is a hyperbolic matrix. From \cite[Theorem 4.1]{HPS1977IM} we have the existence of a unique $C^r$ stable manifold $W^s$ and a unique $C^r$ unstable manifold $W^u$ in a tubular neighbourhood $V$ of the graph of $\varphi$. In order to globalize this manifolds we can define $W^s(x,\theta):=F^{-1}(W^s(\lambda_-x,\theta))$ and $W^u(x,\theta):=F(W^u(\lambda_+^{-1}x,\theta))$.
\end{proof}

\section{A normally hyperbolic invariant manifold}\label{section_nhim}
In this section we want to show that, under some suitable hypothesis, for some parameter values there is a locally defined normally hyperbolic invariant manifold, reminiscent of the super-attracting plane $\{y=0\}$ when $b_1=0$.

Given an invariant curve $\varphi\colon\T\to\R^2$ of the system \eqref{ds_system}, we look for a parametrization $K\colon\R\times\T\to\R^2$ of an invariant manifold such that $K(0,\theta)=\varphi(\theta)$ for all $\theta\in\T$ and 
\begin{align}\label{eq_cohomological}
    F_{1,2}(K(s,\theta)) = K(f(s,\theta))
\end{align}
for all $s\in\R$ and $\theta\in\T$, where $f\colon\R\times\T\to\R\times\T$ represents the inner dynamics on the manifold. Note that $f(s,\theta)=(f_1(s,\theta),\theta+\omega)$ represents the inner dynamics on the invariant manifold and $f_1(0,\theta)=0$. If we consider a perturbation of the manifold by $\delta$, we can compute the approximate normal behaviour using the Taylor expansion and the cohomological equation \eqref{eq_cohomological}:
\begin{align*}
    F_{1,2}(K(s,\theta)+\delta,\theta) &= F_{1,2}(K(s,\theta),\theta) + DF_{1,2}(K(s,\theta),\theta)\delta + O(\norm{\delta}^2)\\
    &= K(f(s,\theta)) + DF_{1,2}(K(s,\theta),\theta)\delta + O(\norm{\delta}^2).
\end{align*}

Let $\mathcal{M}(\R\times\T,\R)$ and $\text{Lip}(\R\times\T,\R)$ denote, respectively, the set of measurable parametrizations and bounded Lipschitz parametrizations $K\colon\R\times\T\to\R$. We will denote by $L(K)$ the Lipschitz constant of $K\in\text{Lip}(\R\times\T,\R)$. The space $\text{Lip}(\R\times\T,\R)$ endowed with the norm $\norm{\cdot}_L=\norm{\cdot}_\infty+L(\cdot)$ is a Banach space, see \cite{Lip2019}.
To find such a parametrization $K$ we will use the Hadamard's Graph Transform method, see \cite{HPS1977IM} for a reference. We want to search for a graph parametrization $y=K(x,\theta)$. In this case, the invariance equation is expressed as
\begin{align*}
    F(x,K(x,\theta),\theta)=(\bar{x},K(\bar{x},\bar{\theta}),\bar{\theta}).
\end{align*}
We want that $\bar{y}=K(\bar{x},\bar{\theta})$. Then,
\begin{align*}
    b_1x=\bar{y}=K(\bar{x},\bar{\theta})=K(h(x)+b_0g(\theta)+K(x,\theta),\theta+\omega)
\end{align*}
If 
\begin{align}\label{change_cord_man}
    \tilde{x}=h(x)+b_0g(\theta)+K(x,\theta),
\end{align}
then
\begin{align}\label{inv_eq_graph_man}
    b_1h^{-1}(\tilde{x}-b_0g(\theta)-K(x,\theta))=K(\tilde{x},\theta+\omega).
\end{align}
Now we will change the notation to $x=\eta$ and $\tilde{x}=x$.
If there exists a unique $\eta$ solving the equation
\begin{align}\label{eq_implicit_graph_trans}
    h(\eta)=x-b_0g(\theta-\omega)-K(\eta, \theta-\omega),
\end{align}
we define the \textbf{Graph Transform operator} $\mathcal{G}\colon\mathcal{M}(\R\times\T,\R)\to\mathcal{M}(\R\times\T,\R)$ as
\begin{align*}
    \mathcal{G}(K)(x,\theta):= b_1 h^{-1}(x-b_0g(\theta-\omega)-K(\eta, \theta-\omega)).
\end{align*}
Notice that we have to check that the operator $\mathcal{G}$ is well defined.
If $I\subset\R$ is a compact interval then the space of Lipschitz parametrizations $K\colon I\times\T\to I$ denoted by $\text{Lip}(I\times\T,I)$ with the induced norm $\norm{\cdot}_L$ is a complete metric space, see \cite{Lip2019}. First we show that the image of the Graph Transform operator is a bounded function.
\begin{lemma}\label{Lemma_bounded_graph_transform}
    Let $I\subset\R$ be a compact interval and $h\colon\R\to\R$ be a continuous bijective function such that there exists a unique solution $\eta$ of equation \eqref{eq_implicit_graph_trans}. Then $\mathcal{G}(K)$ is bounded for all $K\in\text{Lip}(I\times\T,I)$. 
\end{lemma}
\begin{proof}
    If $(x,\theta,K)\in I\times\T\times\text{Lip}(I\times\T,I)$ then
    \begin{align*}
        \mathcal{G}(K)(x,\theta) = b_1 h^{-1}(x-b_0g(\theta-\omega)-K(\eta, \theta-\omega))
    \end{align*}
    is bounded.
\end{proof}
An example of a monotone analytic $h\colon\R\to\R$ that is antisymmetric, unbounded and that verifies Assumption \ref{Assumption_h_1} is $h(x)=\arctan(ax)+\varepsilon x$ with $(a,\varepsilon)\in(1,\infty)\times(0,1)$. We will say that a set $O\subset\R$ is \textbf{symmetric} if $x\in O$ then $-x\in O$. Given an interval $I\subset\R$, we say that a continuous function $f\colon I\to\R$ is \textbf{bi-Lipschitz} if and only if there exists $M>0$ such that
\begin{align*}
    \frac{1}{M}\abs{x-y}\leq \abs{f(x)-f(y)}\leq M\abs{x-y}.
\end{align*}
\begin{lemma}\label{lemma_changeofcoordinates_graphtransform}
    Let $I\subset\R$ be a compact interval and $h\colon\R\to\R$ be a bi-Lipschitz bijective function. Define the set
    \begin{align*}
        \mathcal{O}_0:=\left\{K\in\text{Lip}(I\times\T,I)\bigg| L(K)L(h^{-1})\leq \frac{1}{2}\right\}.
    \end{align*}
    Then \eqref{change_cord_man} defines a change of coordinates for all $K\in\mathcal{O}_0$.    
\end{lemma}
\begin{proof}
    Let $\mathcal{C}(x,\theta,K)=h(x)+b_0g(\theta)+K(x,\theta)$. We will prove that for fixed $(\theta,K)\in\T\times\mathcal{O}_0$ and for every $y\in\R$ there exists a unique $x\in\R$ such that $y=\mathcal{C}(x,\theta,K)$.
    Let us define $T_y\colon\R\to\R$ given by $T_y(x)=h^{-1}(y-b_0g(\theta)-K(x,\theta))$. Then we have that
    \begin{align*}
        \abs{T_y(x)-T_y(x')}\leq L(h^{-1})\abs{K(x',\theta)-K(x,\theta)}\leq L(h^{-1})L(K) \abs{x-x'} \leq \frac{1}{2}\abs{x-x'}.
    \end{align*}
    We define $\mathcal{C}^{-1}(y,\theta,K)$ to be equal to the unique fixed point of $T_y$.
    Hence, for fixed $(\theta,K)\in\T\times\mathcal{O}_0$ the function $\mathcal{C}(\cdot,\theta,K)$ is bijective.
\end{proof}
Now we can give the first result showing that the Graph Transform is a contraction on a suitable subset of $\text{Lip}(I\times\T,I)$, for some compact interval $I\subset\R$.
\begin{theorem}\label{theorem_contracting_parametrization}
    Assume the following hypotheses:
    \begin{enumerate}
        \item The map $h\colon\R\to\R$ is a surjective bi-Lipschitz function such that $h(0)=0$.
        \item There exists some positive constants $\alpha$ and $\delta$ such that $h\in C^1(-\alpha,\alpha)$ and $\abs{h'(0)}\geq1+2\delta$.
    \end{enumerate}
    If $\abs{b_0}$ and $\abs{b_1}$ are sufficiently small then there exists a symmetric compact interval $I\subset\R$ such that the Graph Transform operator $\mathcal{G}$ is well defined and is a contraction on the set
    \begin{align*}
        \mathcal{O} = \{K\in\text{Lip}(I\times\T,I)\mid L(h^{-1})L(K)\leq 1/2\}.
    \end{align*}
\end{theorem}
\begin{proof}
    Let $I_0\subset\R$ be some symmetric interval.
    Fix some $K\in \text{Lip}(I_0\times\T,I_0)$, $x\in I_0$ and $\theta\in\T$.
    Let the function $s\colon I_0\to\R$ be given by
    \begin{align*}
        s(\eta)=h^{-1}(x-b_0g(\theta-\omega)-K(\eta, \theta-\omega)).
    \end{align*}
    Then $\eta$ is solution to \eqref{eq_implicit_graph_trans} if and only if $s(\eta)=\eta$.
    Since $h^{-1}$ is Lipschitz,
    \begin{align*}
        \abs{s(\eta)-s(\eta')} &\leq L(h^{-1}) \abs{K(\eta, \theta-\omega)-K(\eta', \theta-\omega)} \leq L(h^{-1}) L(K) \abs{\eta-\eta'}.
    \end{align*}
    If $\abs{b_0}$ is small enough, since $|h'(0)|\geq1+2\delta$, by continuity there exists a compact symmetric interval $I\subset I_0$ such that
    \begin{align*}
        \abs{s(\eta)} &\leq \frac{1}{\abs{h'(h^{-1}(\xi))}}\abs{x-b_0g(\theta-\omega)-K(\eta, \theta-\omega)}\leq \frac{1}{1+\delta}\abs{x-b_0g(\theta-\omega)-K(\eta, \theta-\omega)},
    \end{align*}
    for $(\eta,x,\theta,K)\in I\times I\times\T\times\text{Lip}(I\times\T,I)$ and $0\leq \xi\leq |x-b_0g(\theta-\omega)-K(\eta, \theta-\omega)|$. Then $s(I)\subset I$.
    Hence, since $L(h^{-1}) L(K) \leq \frac{1}{2}<1$, we can use the Banach Fixed Point Theorem to show that there is a unique $\eta\in I$ such that $s(\eta)=\eta$. Hence, Lemma \ref{Lemma_bounded_graph_transform} shows that $\mathcal{G}(K)(x,\theta)$ is bounded for all $(x,\theta)\in I\times\T$. Hence, if we denote $s(\eta)=s(\eta(x,\theta),x,\theta)$ the operator $\mathcal{G}:\mathcal{O}\to \text{Lip}(I\times\T,I)$ given by $\mathcal{G}(K)(x,\theta)=b_1 s(\eta(x,\theta),x,\theta)$ is well defined.
    Now, in order to study $\mathcal{G}$, we have to address the regularity of $\eta$. We can compute that
    \begin{align*}
        \abs{\eta(x,\theta)-\eta(x',\theta')} &= \abs{s(\eta(x,\theta),x,\theta)-s(\eta(x',\theta'),x',\theta')}\\
        &\leq \abs{s(\eta(x,\theta),x,\theta) - s(\eta(x,\theta),x',\theta')} + \abs{s(\eta(x,\theta),x',\theta')-s(\eta(x',\theta'),x',\theta')}\\
        &\leq L(h^{-1})(\abs{x-x'} + \abs{b_0}L(g)\abs{\theta-\theta'} + L(K)\abs{\theta-\theta'})\\
        &+ L(h^{-1})L(K)\abs{\eta(x,\theta)-\eta(x',\theta')}.
    \end{align*}
    Hence, $\eta$ is Lipschitz with respect to $(x,\theta)$,
    \begin{align*}
        \abs{\eta(x,\theta)-\eta(x',\theta')} \leq \frac{L(h^{-1})}{1-L(h^{-1})L(K)}(1 + \abs{b_0}L(g) + L(K))\norm{(x,\theta)-(x',\theta')}_\infty.
    \end{align*}
    It remains to show that $\mathcal{G}(\mathcal{O})\subset\mathcal{O}$ and that $\mathcal{G}$ is a contraction in $\mathcal{O}$.
    Knowing that $\eta$ is Lipschitz, if $K\in \mathcal{O}$ we can compute the following estimate for the Lipschitz constant $L(\mathcal{G}(K))$,
    \begin{align*}
        \abs{\mathcal{G}(K)(x,\theta)-\mathcal{G}(K)(x',\theta')} &\leq \abs{b_1} L(h^{-1})(\abs{x-x'}+\abs{b_0}L(g)\abs{\theta-\theta'}+L(K)\norm{(\eta(x,\theta),\theta)-(\eta(x',\theta'),\theta')}_\infty)\\
        &\leq \abs{b_1}L(h^{-1})[1+\abs{b_0}L(g)\\
        &+L(K)\frac{L(h^{-1})}{1-L(h^{-1})L(K)}(1 + \abs{b_0}L(g) + L(K))+1]\norm{(x,\theta)-(x',\theta')}_\infty.
    \end{align*}
    Note that, since $K\in\mathcal{O}$, $L(K)\leq \frac{1}{2}L(h^{-1})^{-1}$. We can use this inequality to obtain that
    \begin{align*}
        L(\mathcal{G}(K))\leq \abs{b_1}L(h^{-1})\left[3+2\abs{b_0}L(g)+\frac{1}{2}L(h^{-1})^{-1}\right].
    \end{align*}
    If we assume
    \begin{align}\label{eq_b_1_smallenough_lip}
        \abs{b_1}L(h^{-1})\left[3+2\abs{b_0}L(g)+\frac{1}{2}L(h^{-1})^{-1}\right]\leq \frac{1}{2}L(h^{-1})^{-1},
    \end{align} 
    then $\mathcal{G}(\mathcal{O})\subset\mathcal{O}$.
    Inequality $\eqref{eq_b_1_smallenough_lip}$ is fulfilled if $\abs{b_1}$ is small enough.
    To finish, we show that $\mathcal{G}\colon\mathcal{O}\to\mathcal{O}$ is a contraction. First, we will prove that $\eta=\eta(x,\theta,K)$ is a Lipschitz function with respect to $K$. If we fix $(x,\theta)\in I\times\T$ and $K_1,K_2\in\mathcal{O}$, we have that
    \begin{align*}
        \abs{\eta(x,\theta,K_1)-\eta(x,\theta,K_2)} &= \abs{s(\eta(x,\theta,K_1),x,\theta,K_1)-s(\eta(x,\theta,K_2),x,\theta,K_2)}\\
        &\leq  \abs{s(\eta(x,\theta,K_1),x,\theta,K_1)-s(\eta(x,\theta,K_2),x,\theta,K_1)}\\ &+ \abs{s(\eta(x,\theta,K_2),x,\theta,K_1)-s(\eta(x,\theta,K_2),x,\theta,K_2)}\\
        &\leq L(h^{-1})L(K_1)\abs{\eta(x,\theta,K_1)-\eta(x,\theta,K_2)}\\
        &+ L(h^{-1})\abs{K_1(\eta(x,\theta,K_2),\theta-\omega)-K_2(\eta(x,\theta,K_2),\theta-\omega)}.
    \end{align*}
    Since $L(h^{-1})L(K_1)\leq \frac{1}{2}$, we obtain that
    \begin{align*}
        \abs{\eta(x,\theta,K_1)-\eta(x,\theta,K_2)} &\leq 2L(h^{-1})\norm{K_1-K_2}_L.
    \end{align*}
    Hence, we have the following estimate,
    \begin{align*}
        \abs{\mathcal{G}(K_1)(x,\theta)-\mathcal{G}(K_2)(x,\theta)} &\leq \abs{b_1} L(h^{-1})\abs{K_1(\eta(x,\theta,K_1),\theta)-K_2(\eta(x,\theta,K_2),\theta)}\\
        &\leq \abs{b_1} L(h^{-1})\abs{K_1(\eta(x,\theta,K_1),\theta)-K_1(\eta(x,\theta,K_2),\theta)}\\
        &+ \abs{b_1} L(h^{-1})\abs{K_1(\eta(x,\theta,K_2),\theta)-K_2(\eta(x,\theta,K_2),\theta)}\\
        &\leq \abs{b_1} L(h^{-1})L(K_1)\abs{\eta(x,\theta,K_1)-\eta(x,\theta,K_2)}\\
        &+ \abs{b_1} L(h^{-1})\abs{K_1(\eta(x,\theta,K_2),\theta)-K_2(\eta(x,\theta,K_2),\theta)}\\
        &\leq \frac{\abs{b_1}}{2}\abs{\eta(x,\theta,K_1)-\eta(x,\theta,K_2)}\\
        &+ \abs{b_1} L(h^{-1})\abs{K_1(\eta(x,\theta,K_2),\theta)-K_2(\eta(x,\theta,K_2),\theta)}
    \end{align*}
    Therefore, we obtain that
    \begin{align*}
        \norm{\mathcal{G}(K_1)-\mathcal{G}(K_2)}_L \leq 2\abs{b_1}L(h^{-1})\norm{K_1-K_2}_L.
    \end{align*}
    If $\abs{b_1}<\frac{1}{2L(h^{-1})}$ then $\mathcal{G}$ is a contraction.
\end{proof}
For a given compact interval $I\subset\R$, let $C^r(I\times\T,I)$ be the Banach space of $C^r$ parametrizations $K\colon I\times\T\to I$ endowed with the norm $\norm{K}_{C^r(I\times\T,I)}=\max_{m+n\leq r}\norm{\partial^m_x\partial^n_\theta K}_\infty$.
The following corollary shows that we can obtain a subset of $C^r(I\times\T,I)$ where the Graph Transform is a contraction.
\begin{corollary}\label{corollary_smooth_manifold}
    Let $r>0$. Assume the following hypothesis:
    \begin{enumerate}
        \item $h\colon\R\to\R$ is a monotone $C^r$ surjective function such that $h(0)=0$.
        \item $\abs{h'(0)}\geq1+2\delta$ for some positive constant $\delta$.
    \end{enumerate}
    If $\abs{b_0}$ and $\abs{b_1}$ are sufficiently small then there exists a symmetric compact interval $I\subset\R$ such that the Graph Transform operator $\mathcal{G}$ is well defined and is a contraction on the set
    \begin{align*}
        \mathcal{O} = \{K\in C^r(I\times\T,I)\mid \norm{h^{-1}}_{C^r(I)}\norm{K}_{C^r}\leq 1/2\}.
    \end{align*}
\end{corollary}
\begin{proof}
    We define the function $s=s(\eta,x,\theta)$ given by
    \begin{align*}
        s(\eta,x,\theta)=h^{-1}(x-b_0g(\theta-\omega)-K(\eta, \theta-\omega)).
    \end{align*}
    by the Mean Value Theorem, we have that
    \begin{align*}
        \abs{s(\eta,x,\theta)}=\abs{h^{-1}(x-b_0g(\theta-\omega)-K(\eta, \theta-\omega))}\leq\frac{1}{1+\delta}\abs{x-b_0g(\theta-\omega)-K(\eta, \theta-\omega)}.
    \end{align*}
    Similarly to the proof of Theorem \ref{theorem_contracting_parametrization} we have that, for $\abs{b_0}$ small enough, there exists some symmetric interval $I\subset\R$ such that, if we consider $s$ as a function of $\eta$, $s\in C^r(I)$, $s(I)\subset I$ and $s$ is a contraction on $I$ for all $(x,\theta,K)\in I\times\T\times C^r(I\times\T,I)$. 
    From \cite[Theorem 2.2]{Shui1982MethBif}, the fixed point $\eta=\eta(x,\theta)$ of $s$ inherits the regularity of $s$ with respect to $x$ and $\theta$.
    With an argument similar to the one in the proof of Theorem \ref{theorem_contracting_parametrization} we can see that, for $\abs{b_1}$ small enough, $\mathcal{G}(\mathcal{O})\subset\mathcal{O}$ and that $\mathcal{G}$ is a contraction in $\mathcal{O}$.
\end{proof}
We can obtain a result for maps $h$ with an inverse that is not defined in the whole $\R$, for example the map $h\colon\R\to (-\frac{\pi}{2},\frac{\pi}{2})$ defined by $h(x)=\arctan(ax)$ with $a\in\R$.
\begin{theorem}\label{theorem_gt_arctan}
    Consider a symmetric interval $(-\alpha,\alpha)\subset\R$ for some $\alpha>0$.
    Assume the following hypothesis:
    \begin{enumerate}
        \item The map $h\colon\R\to (-\alpha,\alpha)$ is antisymmetric and $C^1$.
        \item $\abs{h'(0)}\geq1+2\delta$ for some positive constant $\delta$.
    \end{enumerate}
    If $|b_0|$ and $|b_1|$ are sufficiently small then there exists a compact symmetric interval $I\subset (-\alpha,\alpha)$ such that the Graph Transform operator $\mathcal{G}$ is well defined and is a contraction on the set
    \begin{align*}
        \mathcal{O} = \left\{K\in\text{Lip}(I\times\T,I)\text{ s.t. } \abs*{\frac{L(K)}{h'(0)}}\leq 1/2\right\}.
    \end{align*}
\end{theorem}
\begin{proof}
    Let $I_0$ be a bounded symmetric interval neighbourhood of zero, $I_0,I\subset(-\alpha,\alpha)$ be compact symmetric intervals, $K\in\text{Lip}(I\times\T,I)$ and $M=\max_{\theta\in\T}\abs{g(\theta)}$. If we let $\eta,x\in I_0=I\subset\left[-\frac{1}{3}\alpha+b_0M,\frac{1}{3}\alpha-b_0M\right]\subset(-\alpha,\alpha)$ and $\theta\in\T$, with small enough $\abs{b_0}$, then we have that
    \begin{align*}
        x-b_0g(\theta-\omega)-K(\eta, \theta-\omega)\in \left(-\frac{2}{3}\alpha,\frac{2}{3}\alpha\right)\subset(-\alpha,\alpha).
    \end{align*}
    Let $s\colon I \to\R$ be given by
    \begin{align*}
        s(\eta)=s(\eta,x,\theta)=h^{-1}(x-b_0g(\theta-\omega)-K(\eta, \theta-\omega)),
    \end{align*}
    for fixed $(x,\theta)\in I\times\T$. 
    The fact that $h^{-1}(0)=0$ and the Mean Value Theorem give us that
    \begin{align*}
        s(\eta) = h^{-1}(x-b_0g(\theta-\omega)-K(\eta, \theta-\omega)) - h^{-1}(0) = \frac{1}{h'(h^{-1}(\xi))}\abs{x-b_0g(\theta-\omega)-K(\eta, \theta-\omega)},
    \end{align*}
    where $\xi\in I$.
    Since $h'(0)>1$, there exists $I=I_0\subset\left[-\frac{1}{3}\alpha+b_0M,\frac{1}{3}\alpha-b_0M\right]\subset\left[-\frac{1}{3}\alpha,\frac{1}{3}\alpha\right]$ such that $s(I)\subset I$ for all $(x,\theta,K)\in I\times\T\times\text{Lip}(I\times\T,I)$. Moreover, by continuity there exists a $I\subset\left[-\frac{1}{3}\alpha+b_0M,\frac{1}{3}\alpha-b_0M\right]$ such that
    \begin{align*}
        \abs{s(\eta_0)-s(\eta_1)}\leq \abs*{\frac{L(K)}{h'(h^{-1}(\eta_2))}}\abs{\eta_0-\eta_1}\leq \frac{2}{3}\abs{\eta_0-\eta_1},
    \end{align*}
    where $\eta_0,\eta_1,\eta_2\in I$ and $\eta_0\leq\eta_2\leq\eta_1$. Therefore, $s$ is a contraction in $I$.    
    The image of the Graph Transform is given by
    \begin{align*}
        \mathcal{G}(K)(x,\theta)= b_1 h^{-1}(x-b_0g(\theta-\omega)-K(\eta, \theta-\omega)).
    \end{align*}
    Since $h'(x)>0$, the Inverse Function Theorem shows that the map $h^{-1}$ has the Lipschitz constant $L(h^{-1})=\sup_{x\in I}\frac{1}{h'(h^{-1}(x))}$. Moreover, if $\abs{b_0}$ is sufficiently small then $\mathcal{G}(K)(x,\theta)=b_1s(\eta,x,\theta)\in I$ for all $(x,\theta)\in I\times\T$.
    Similarly to Theorem \ref{theorem_contracting_parametrization}, we can obtain that $\mathcal{G}$ is a contraction in $\mathcal{O}$ for sufficiently small $\abs{b_1}$.
\end{proof}
\begin{remark}
    Note that the oscillation of the graph parametrization $K$ is closely related to the contraction of $s$ through $\eta$. Indeed, we can obtain a system of partial differential equations that relates the partial derivatives of $K$ with partial derivatives of $\eta$, if both exist or in some weak sense. From equation \eqref{eq_implicit_graph_trans}, if we differentiate we obtain the following system of partial differential equations
    \begin{align*}
        \begin{cases}
            \partial_x\eta(x,\theta) &= \partial_xh^{-1}(x-b_0g(\theta-\omega)-K(\eta(x,\theta), \theta-\omega)[1 - \partial_xK(\eta(x,\theta),\theta-\omega)\partial_x\eta(x,\theta)],\\
            \partial_\theta\eta(x,\theta) &= -\partial_xh^{-1}(x-b_0g(\theta-\omega)-K(\eta(x,\theta), \theta-\omega)\\
            &[b_0\partial_\theta g(\theta-\omega) + \partial_x K(\eta(x,\theta),\theta-\omega)\partial_\theta\eta(x,\theta) + \partial_\theta K(\eta(x,\theta),\theta-\omega)].
        \end{cases}
    \end{align*}
    If the two boundaries of this system are invariant curves of the system \eqref{ds_system}, then our problem can be interpreted as how these boundaries evolve with the parameters.
\end{remark}
Let $\pi_x$ and $\pi_y$ be the projection map to the $x$-component and $y$-component respectively. Given two separated smooth invariant curves $\varphi_{0,1}$, we need to introduce some way of generating a smooth parametrization $K_0$ such that, 
\begin{align}\label{cond_parametrization}
    \begin{cases}
        K_0(\pi_x\circ\varphi_0(\theta),\theta) = \pi_y\circ\varphi_0(\theta) &\text{ for all }\theta\in\T,\\
        K_0(\pi_x\circ\varphi_1(\theta),\theta) = \pi_y\circ\varphi_1(\theta) &\text{ for all } \theta\in\T.
    \end{cases}
\end{align}
\begin{lemma}\label{lemma_parametrization}
    Assume that there exist only two smooth invariant curves $\varphi_i\colon\T\to\R^2$, $i=0,1$, such that 
    $\abs{\pi_x(\varphi_0(\theta) - \varphi_1(\theta))}>0$ for all $\theta\in\T$.
    Define $$D=\{((x,\theta)\in\R\times\T\mid\pi_x\circ\varphi_0(\theta)\leq x\leq \pi_x\circ\varphi_1(\theta)\}.$$
    Then there exists a smooth graph parametrization $K_0\colon D\to\R$ of a manifold (with boundary) $M$ such that \eqref{cond_parametrization} holds and $K_0(x,\theta)\in[\pi_y\circ\varphi_0(\theta), \pi_y\circ\varphi_1(\theta)]$ for all $(x,\theta)\in D$.
\end{lemma}
\begin{proof}
    Given a monotone increasing $C^\infty([0,1])$ function $\chi_0\colon[0,1]\to[0,1]$ such that $\chi_0(0)=0$ and $\chi_0(1)=1$, we define the following auxiliary function $\chi\colon[0,1]\times\T\to\R^2$ given by
    \begin{align*}
        \chi(s,\theta)=\chi_0(s)\varphi_0(\theta) + (1-\chi_0(s))\varphi_1(\theta).
    \end{align*}
    Consider the parametrization $\Gamma\colon[0,1]\times\T\to\R^3$ of manifold $M$ defined by
    \begin{align*}
        \Gamma(s,\theta) &=
        \begin{pmatrix}
            \pi_x\circ\chi(s,\theta)\\
            \pi_y\circ\chi(s,\theta)\\
            \theta
        \end{pmatrix}
    \end{align*}
    We can consider the tangent vectors of this parametrization given by
    \begin{align*}
        \partial_s\Gamma(s,\theta) &=
        \begin{pmatrix}
            \chi_0'(s)\pi_x(\varphi_0(\theta) - \varphi_1(\theta))\\
            \chi_0'(s)\pi_y(\varphi_0(\theta) - \varphi_1(\theta))\\
            0
        \end{pmatrix}\\
        \partial_\theta\Gamma(s,\theta) &=
        \begin{pmatrix}
            \\
            \chi_0(s)\pi_x\circ\varphi_0'(\theta) + (1-\chi_0(s))\pi_x\circ\varphi_1'(\theta)\\ \chi_0(s)\pi_y\circ\varphi_0'(\theta) + (1-\chi_0(s))\pi_y\circ\varphi_1'(\theta)\\
            1
        \end{pmatrix}.
    \end{align*}
    Note that $\partial_s\Gamma(s,\theta)$ and $\partial_\theta\Gamma(s,\theta)$ are always linearly independent. Then the parametrization $\Gamma$ is regular, so the manifold $M$ is regular.
    This parametrization defines the region given by
    \begin{align*}
        \begin{cases}
            x = \pi_x\circ\chi(s,\theta),\\
            y = \pi_y\circ\chi(s,\theta),\\
            \theta = \theta.
        \end{cases}
    \end{align*}
    Since we have $D_s(\pi_x\circ\chi)(s,\theta) = \chi_0'(s)\pi_x(\varphi_0(\theta) - \varphi_1(\theta)) > 0$, we can use the Implicit Function Theorem to show that for every $(x,\theta)\in\R\times\T$ there exists $s=s(x,\theta)$ defined on a neighbourhood of $(x,\theta)$ such that $y=\pi_y\circ\chi(s(x,\theta),\theta)$. Let $\theta$ be fixed. Since $\chi_0$ is monotone increasing we have that 
    \begin{align*}
        s(x,\theta)=\chi_0^{-1}\left(\frac{x-\pi_x(\varphi_1(\theta))}{\pi_x(\varphi_0(\theta) - \varphi_1(\theta))}\right).
    \end{align*}
    Therefore, we have $s=s(x,\theta)$ globally defined. We define $K_0(x,\theta)=\pi_y\circ\chi(s(x,\theta),\theta)$. Note that $K_0(x,\theta)\in[\pi_y\circ\varphi_0(\theta), \pi_y\circ\varphi_1(\theta)]$ for all $(x,\theta)\in D$.
\end{proof}
Under some hypothesis, we can use the Graph Transform to obtain an invariant manifold (locally defined) with boundary that contains the two invariant curves.
\begin{lemma}\label{lemma_parametrization_inv}
    Let $r>0$. Assume the following hypothesis:
    \begin{enumerate}
        \item The map $h\colon\R\to\R$ is an monotone surjective $C^r$ diffeomorphism.
        \item $\abs{h'(0)}\geq1+2\delta$ for some positive constant $\delta$.
        \item There exists two $C^r$ invariant curves $\varphi_0,\varphi_1\colon\T\to\R^2$ of the system \eqref{ds_system}.
        \item For all $\theta\in\T$ we have that $\pi_x\circ\varphi_1(\theta)-\pi_x\circ\varphi_0(\theta)>0$.
    \end{enumerate}
    Define
    \begin{align*}
        D &= \{(x,\theta)\in\R\times\T\mid\pi_x\circ\varphi_0(\theta)\leq x\leq \pi_x\circ\varphi_1(\theta)\},\\
        I_\theta &= \{x\in\R\mid\pi_x\circ\varphi_0(\theta)\leq x\leq \pi_x\circ\varphi_1(\theta)\}.
    \end{align*}
    If $\abs{b_0}$, $\abs{b_1}$, $\norm{\pi_x\circ\varphi_1-\pi_x\circ\varphi_0}_\infty$, $\norm{\pi_y\circ\varphi_0}_\infty$ and $\norm{\pi_y\circ\varphi_1}_\infty$ are small enough then there exists a smooth graph parametrization $K_\infty\colon I\times\T\to I$ of an invariant manifold (with boundary) $M_\infty$ such that \eqref{cond_parametrization} holds.
\end{lemma}
\begin{proof}
    Without loss of generality, Theorem \ref{lemma_parametrization} give us a graph parametrization $K_0$ such that $K_0(x,\theta)\in[\pi_y\circ\varphi_0(\theta), \pi_y\circ\varphi_1(\theta)]$ for all $(x,\theta)\in D$. Otherwise, we interchange $[\pi_y\circ\varphi_0(\theta), \pi_y\circ\varphi_1(\theta)]$ by $[\pi_y\circ\varphi_1(\theta), \pi_y\circ\varphi_0(\theta)]$. Let us define a change of coordinates $R_\theta\colon I_\theta\to [-\varepsilon,\varepsilon]$, for some $\varepsilon>0$ small enough, given by
    \begin{align*}
        R_\theta(x)=-\varepsilon+2\varepsilon\frac{x-\pi_x\circ\varphi_0(\theta)}{\pi_x(\varphi_1(\theta)-\varphi_0(\theta))}.
    \end{align*}
    Then, we can consider $\tilde{K}_0\colon[-\varepsilon,\varepsilon]\times\T\to\R$ given by $\tilde{K}_0(x,\theta)=K_0(R_\theta^{-1}(x),\theta)$.
    If $\abs{b_0}$ and $\abs{b_1}$ are small enough then Corollary \ref{corollary_smooth_manifold} shows that there exists a symmetric interval $I\in\R$ such that the Graph Transform $\mathcal{G}$ is a contraction in
    \begin{align*}
        \mathcal{O}=\{K\in C^r(I\times\T,I)\mid \norm{h^{-1}}_{C^r(I)}\norm{K}_{C^r}\leq 1/2\}.
    \end{align*}
    In this case we have that
    \begin{align}\label{eq_above_in}
        \norm{h^{-1}}_{C^r}\norm{\tilde{K}_0}_{C^r}\leq \norm{h^{-1}}_{C^r}\norm{K_0}_{C^r}\norm{R_\theta^{-1}}_{C^r} = \norm{h^{-1}}_{C^r}\norm{K_0}_{C^r}\abs*{\frac{\pi_x(\varphi_1(\theta)-\varphi_0(\theta))}{\varepsilon}}
    \end{align}
    If $\varepsilon$, $\norm{\pi_y\circ\varphi_0}_\infty$ and $\norm{\pi_y\circ\varphi_1}_\infty$ are small enough then the domain of $\tilde{K}_0(\cdot,\theta)$ is $[-\varepsilon,\varepsilon]\subset I$ and the image is $[\pi_y\circ\varphi_0(\theta), \pi_y\circ\varphi_1(\theta)]\subset I$ for all $\theta\in\T$. Moreover, if $\norm{\pi_x\circ\varphi_1-\pi_x\circ\varphi_0}_\infty$ is small enough equation \eqref{eq_above_in} shows that $\tilde{K}_0\in\mathcal{O}$. Note that the Graph Transform sends graphs with an invariant curve to graphs with the same invariant curve. Hence, $K_\infty=\lim_{n\to\infty}\mathcal{G}(\tilde{K}_0)$.
\end{proof}
Finally, under some hypothesis we can show that two analytic hyperbolic invariant curves from system \eqref{one_d_ds_system} that are close enough give rise to two analytic hyperbolic invariant system \eqref{ds_system} which are connected through an attracting invariant surface.
\begin{theorem}\label{theroem_inv_man_curv_connect}
    Assume the following hypothesis: 
    \begin{enumerate}[label=\alph*)]
        \item The map $h\colon\R\to\R$ is an analytic diffeomorphism on $\R$ such that $h(0)=0$.
        \item $\abs{h'(0)}\geq1+2\delta$ for some positive constant $\delta$.
        \item There two analytic invariant curves $\psi_0,\psi_1\colon\T\to\R$ of the system \eqref{one_d_ds_system}.
        \item $\psi_0(\theta)<\psi_1(\theta)$ for all $\theta\in\T$.
        \item The Lyapunov exponents of $\psi_0$ and $\psi_1$ satisfy that $\lyap(\psi_0)\neq0$ and $\lyap(\psi_1)\neq0$.
    \end{enumerate}
    If $\abs{b_0}$, $\abs{b_1}$ and $\norm{\pi_x\circ\psi_1-\pi_x\circ\psi_0}_\infty$ are small enough then: 
    \begin{enumerate}
        \item There exists two analytic invariant curves $\varphi_0,\varphi_1\colon\T\to\R^2$.
        \item $\varphi_0$ and $\varphi_1$ are analytically reducible.
        \item There exists an invariant surface $M_\infty$ that connects $\varphi_0$ with $\varphi_1$
    \end{enumerate}
    Moreover, if $\lyap(\psi_0)>0>\lyap(\psi_1)$ and the invariant surface $M_\infty$ without the boundary is minimal then the unstable manifold $W^u(\varphi_0)$ connects $\varphi_0$ with $\varphi_1$. 
\end{theorem}
\begin{proof}
    We can consider the analytic curve $\tilde{\psi}_i\colon\T\to\R^2$ given by
    \begin{align*}
        \tilde{\psi}_i(\theta) &= 
        \begin{pmatrix}
            \psi_i(\theta)\\
            0
        \end{pmatrix},
    \end{align*}
    for $i=0,1$. Using $\psi_i\colon\T\to\R$ is an analytic invariant curve of the system \eqref{one_d_ds_system}, we obtain that
    \begin{align*}
        \norm{\mathcal{J}(\tilde{\psi}_i)}_{\varrho_i} = \abs{b_1}\norm{\psi_i(\theta)}_{\varrho_i}.
    \end{align*}
    If $\abs{b_0}$ and $\abs{b_1}$ are small enough, then the Theorem \ref{Theorem_sequence_chaofvar} and the Implicit Function Theorem (see \cite[Theorem 3.1]{Haro2006RR}) provide the existence of analytic invariant curves $\varphi_i\colon\T\to\R^2$ of the system \eqref{ds_system} in a neighbourhood of $\tilde{\psi}_i$ and an analytic change of coordinates $\mathcal{B}_{(a,b_0,b_1)}$ that conjugates $J(\varphi_i(\theta))$ to a diagonal constant matrix $B\in GL(2,\R)$, for $i=0,1$. Moreover, if $\lyap(\psi_0)>0$ then Theorem \ref{theorem_manifolds_hps} shows that $\varphi_0$ has a stable and unstable invariant manifolds $W^s(\varphi_0)$ and $W^u(\varphi_0)$ respectively. We can use Lemma \ref{lemma_parametrization_inv} to obtain a smooth parametrization $K_\infty$ of a smooth invariant manifold $M_\infty$ that connects $\varphi_0$ with $\varphi_1$. It remains to show that $W^u(\varphi_0)$ connects $\varphi_0$ with $\varphi_1$. From \cite[Theorem 4.1 (b)]{HPS1977IM} we obtain that locally around $\varphi_0$ we have that $M_\infty\subset W^u(\varphi_0)\cup W^s(\varphi_0)$. Then, either $W^u(\varphi_0)$ or $W^s(\varphi_0)$ connects $\varphi_0$ with $\varphi_1$. Since $\varphi_1$ has a negative maximal Lyapunov exponent and by minimality on $M_\infty$ there is no other invariant curve, necessarily $W^u(\varphi_0)$ connects $\varphi_0$ with $\varphi_1$.
\end{proof}

\section*{Acknowledgements}
\thanks{
This work has been supported by the Spanish grant PID2025-174015NB-I00 funded by\\
MICIU/AEI/10.13039/501100011033 and by ESF+. 
J.C.T. acknowledge the Catalan, Spain grant 2025-SGR-00322.
}

\section*{ORCID}
Rafael Martinez-Vergara ORCID: \href{https://orcid.org/0009-0006-8350-589X}{0009-0006-8350-589X}.\\
Joan Carles Tatjer ORCID: \href{https://orcid.org/0000-0001-8309-3940}{0000-0001-8309-3940}.

\newpage
\appendix
\section{The Multiplicative Ergodic Theorem}\label{append_MET}
Following \cite{Arnold1998RDS}, we introduce the Lyapunov exponents of a $d$-dimensional cocycle $M\colon\T\to GL(d,\R)$ under suitable mild assumptions. Let $M_n(\theta)=\prod_{k=0}^{n-1}M(\theta+k\omega)$ and recall that $T_\omega(\theta)=\theta+\omega$ is ergodic on $\T$. The Multiplicative Ergodic Theorem \cite[Theorem 3.4.1 and Theorem 3.4.11]{Arnold1998RDS} shows that, for a given cocycle $M\colon\T\to GL(d,\R)$ such that 
\begin{align*}
    \log^+\norm{M(\cdot)}\in L^1(\T),
\end{align*}
there exists a forward invariant set of full Lebesgue measure $\Theta\subset\T$ such that for all $\theta\in\Theta$ we have
\begin{enumerate}
    \item The following limit exists, $$\lim_{n\to\infty}(M_n(\theta)^TM_n(\theta))^{\frac{1}{2n}}=:\Psi(\theta).$$
    \item Assume $e^{\lambda_{p(\theta)}(\theta)}<\dots<e^{\lambda_{1}(\theta)}$ are the different eigenvalues of $\Psi(\theta)$ (possibly $\lambda_{p(\theta)}(\theta)=-\infty$) and $U_{p(\theta)}(\theta),\dots,U_1(\theta)$ the corresponding eigenspaces with multiplicities $d_i(\theta)=\dim U_i(\theta)$. Then the functions $p(\cdot)$, $\lambda_i(\cdot)$ and $d_i(\cdot)$ are constant on $\Theta$. Then we can remove the dependence on $\theta$ of the functions $\lambda_i$, $d_i$ and $p$ if $\theta\in\Theta$.
    \item Let $V_{p+1}=\{0\}$ and $V_i(\theta):= U_{p}\oplus\dots\oplus U_i(\theta)$ for $i=1,\dots,p$. Then $V_{p}(\theta)\subset\dots\subset V_i(\theta)\subset\dots\subset V_1(\theta) = \R^d$. Moreover, if $x\in V_i(\theta)\smallsetminus V_{i+1}(\theta)$, 
    \begin{align*}
        \lambda_i= \lim_{n\to\infty}\frac{1}{n}\log\norm{M_n(\theta)x}.
    \end{align*}
    \item If $M(\cdot)$ is invertible and $\log^+\norm{M^{-1}(\cdot)}\in L^1(\T)$, then $\lambda_{p}>-\infty$ and
    \begin{align*}
        A(\theta)V_i(\theta)=V_i(\theta+\omega),
    \end{align*}
    for all $i=1,\dots,p$.
    \item If $M(\cdot)$ is invertible, $\log^+\norm{M^{-1}(\cdot)}\in L^1(\T)$ and we consider $M(\cdot)$ as a two-sided cocycle, then there exists a splitting
    \begin{align*}
        \R^d = E_1(\theta)\oplus\dots\oplus E_p(\theta)
    \end{align*}
    of $\R^d$ into closed sets $E_i$, that depend measurably on $\theta$, with $\dim E_i(\theta)=d_i$ and with the following properties: For $i=1,\dots,p$, we have that:
    \begin{enumerate}
        \item If $\mathbf{P}_i(\theta)\colon\R^d\to E_i(\theta)$ denotes the projection onto $E_i(\theta)$, then 
        \begin{align*}
            A(\theta)\mathbf{P}_i(\theta)=\mathbf{P}_i(\theta+\omega)A(\theta),
        \end{align*}
        equivalently
        \begin{align*}
            A(\theta)E_i(\theta)=E_i(\theta+\omega).
        \end{align*}
        \item $x\in E_i(\theta)\smallsetminus\{0\}$ if and only if
        \begin{align}\label{limit_lyapunov}
            \lim_{n\to\pm\infty}\frac{1}{n}\log\norm{M_n(\theta)x} = \lambda_i.
        \end{align}
        \item The convergence in \eqref{limit_lyapunov} is uniform with respect to $x\in E_i(\theta)\cap\mathbb{S}^{d-1}$ for each fixed $\theta\in\Theta$.
    \end{enumerate}
\end{enumerate}
The collection of real numbers $\{\lambda_i\}_{i=1}^{p}$ are called \textbf{Lyapunov exponents} of the cocycle $M$.

\printbibliography

\end{document}